\documentclass{article}
\usepackage{amssymb,graphicx,enumitem}
\usepackage[utf8]{inputenc}
\usepackage{color}
\usepackage{amsmath,amsthm}
\usepackage[hidelinks]{hyperref}
\usepackage{mathrsfs}
\RequirePackage[left=0.9in,right=0.9in,top=1in,bottom=1in]{geometry}
\usepackage{titlesec}
\usepackage{fancyhdr}
\usepackage{cite}
\usepackage[title]{appendix}
\numberwithin{equation}{section}

\theoremstyle{plain}
\newtheorem{thm}{Theorem}[section]

\newtheorem{lem}{Lemma}[section]
\newtheorem{prop}{Proposition}[section]

\newtheorem{defs}{Definition}[section]
\theoremstyle{definition}
\newtheorem{rmk}{Remark}[section]

\usepackage{bm}         

\usepackage{mathtools}  
\usepackage{xparse}     

\NewDocumentCommand{\mybar}{ O{0.60} O{3pt} m }{
    \mathrlap{\hspace{#2}\overline{\scalebox{#1}[1]{\phantom{\ensuremath{#3}}}}}\ensuremath{#3}
}

\newcommand{\rd}{\mathbb{R}^d}
\newcommand{\rone}{\mathbb{R}}

\newcommand{\intrd}{\int_{\mathbb{R}^d}}
\newcommand{\cv}{\mathcal{V}}
\newcommand{\cd}{\mathcal{D}}
\newcommand{\cw}{\mathcal{W}}
\newcommand{\ca}{\mathcal{A}}
\newcommand{\cu}{\mathcal{U}}
\newcommand{\cb}{\mathcal{B}}
\newcommand{\ce}{\mathcal{E}}
\newcommand{\ct}{\mathcal{T}}
\newcommand{\cl}{\mathcal{L}}

\newcommand{\cq}{\mathcal{Q}}

\newcommand{\cc}{\mathcal{C}}
\newcommand{\cf}{\mathcal{F}}
\newcommand{\cp}{\mathcal{P}}

\newcommand{\cm}{\mathcal{M}}
\newcommand{\cn}{\mathcal{N}}
\newcommand{\ci}{\mathcal{I}}
\newcommand{\cj}{\mathcal{J}}
\newcommand{\crr}{\mathcal{R}}
\newcommand{\co}{\mathcal{O}}
\newcommand{\ck}{\mathcal{K}}

\newcommand{\mpp}{\mathbb{P}}

\newcommand{\ml}{\mathbb{L}}

\newcommand{\divv}{\text{\bf{div}}}
\newcommand{\bu}{\bold{u}}
\newcommand{\bv}{\bold{v}}
\newcommand{\bw}{\bold{w}}
\newcommand{\bmm}{\bold{m}}
\newcommand{\ba}{\bold{a}}
\newcommand{\bb}{\bold{b}}
\newcommand{\bff}{\bold{f}}

\begin{document}

\title{Fundamental solutions to drift-diffusion models with a pressure term and supercritical smoothing effects}
\date{\today}
\author{Hussain Ibdah\footnote{University of California, Riverside, CA 92521, USA (hussain.ibdah@ucr.edu)}}
{\let\newpage\relax\maketitle}
\abstract{We construct a fundamental solution to a drift-diffusion equation with incompressibility constraints. Under the assumption that the drift term is in the classical, subcritical Lady\v{z}\'enskaja-Prodi-Serrin class, we show that such fundamental solution exist, with H\"older continuous derivatives that obey the same algebraic upper bound as the first derivatives of the Oseen kernel, and satisfies the associated Kolmogorov forward and backward equations. Furthermore, we derive a priori H\"older bounds on the fundamental solutions, in the ``weak'' sense of duality, when the drift is in a supercritical class that is barely above the well-known Leray-Hopf regularity space. For the classical drift-diffusion equation without pressure, we obtain H\"older bounds in the solution variable after taking a Lebesgue norm in the adjoint variable, under more general supercritical assumptions on the drift. Rather surprisingly, we show that solutions to supercritical drift-diffusion problems (without pressure) gain H\"older regularity in a subcritical fashion under certain circumstances.}\\



\section{Introduction and main results}\label{sec:intro}
Taking advantage of the scale invariance of a partial differential equation in order to predict qualitative and quantitative behavior of the solution is a common theme in the analysis of PDEs. Take, for example, the classical drift-diffusion problem:
\begin{align}\label{eq:ddintro}
&\partial_t\bu(t,x) -\nu\Delta \bu(t,x)+(\bb(t,x)\cdot\nabla)\bu(t,x)=\bff(t,x),\\
&\bu (0,x)=\bu_0(x),
\end{align}
or the related, more sophisticated related parabolic-elliptic system of equations 
\begin{align}
	&\partial_t\bu(t,x)-\nu\Delta\bu(t,x)+(\bb(t,x)\cdot\nabla)\bu(t,x)+\nabla p(t,x)=\bff(t,x),\label{eq:ddwpintro}\\
	&-\Delta p(t,x)=\text{div} ((\bb(t,x)\cdot\nabla)\bu(t,x))-\text{div}(\bff(t,x))\label{eq:peqintro},\\
	&\lim_{t\rightarrow 0^+}\bu(t,x)=\bu_0(x)\label{eq:icintro},
\end{align}
which can be thought of as a ``linearized'' version of the incompressible Navier-Stokes system. Here, $\bb:[0,T]\times\rd\rightarrow\rd$ is a given (incompressible) drift velocity, and we assume the right-hand side of \eqref{eq:peqintro} decays sufficiently rapidly for us to select the solution $p$ given by convolution against the Newtonian kernel. An interesting question is the following: when should we expect solutions of this PDE to ``behave'' like solutions of the heat equation? Recall that solutions of the heat equation
\begin{enumerate}
\item are unique in the class of functions that do not grow too fast
\item exist for all time
\item are much smoother than their initial data for positive times: they experience the so-called \emph{parabolic regularity} phenomenon, in which positive-time solutions have greater spatial regularity than their initial data. Indeed, the solution is given by
\[
\bu(t,x):=\intrd \Psi(t,x-y)\bu_0(y)dy,\quad \Psi(t,\lambda):=\frac{1}{(4\pi\nu t)^{d/2}}\exp\left(\frac{-|\lambda|^2}{4\nu t}\right), \quad (t,\lambda)\in(0,\infty)\times\rd,
\]
from which the higher regularity of the solution for positive time becomes clear. 
\end{enumerate}
Notice that both PDEs have the same scale invariance: for $\epsilon>0$, define $\bb_\epsilon(t,x):=\epsilon\bb(\epsilon^2t,\epsilon x)$ and $\bu_\epsilon(t,x):=\epsilon\bu(\epsilon^2t,\epsilon x)$ (making $p_\epsilon(t,x)=\epsilon^2p(\epsilon^2 t,\epsilon x)$). Then $(\bu_\epsilon,p_\epsilon)$ is also a solution with drift $\bb_\epsilon$ (assume $\bff=0$ for simplicity). A Banach space $X$ is said to be subcritical with respect to the scaling if there exists $r>0$ such that $\|\bb_\epsilon\|_{X}=\epsilon^r\|\bb\|_{X}$, critical if $\|\bb_\epsilon\|_{X}=\|\bb\|_{X}$, and supercritical if $\|\bb_\epsilon\|_{X}=\epsilon^{-r}\|\bb\|_{X}$. The general rule of thumb is:
\begin{enumerate}
	\item \textbf{\underline{If the drift velocity is in a subcritical class:}} in this case, one can recover almost all qualitative properties and some quantitative properties of the heat equation. In particular, standard analytical tools apply: one can, for instance, close energy estimates or use Duhamel's principle and close fixed-point arguments. In particular, the solution will more than likely experience parabolic regularity, and furthermore, control of subcritical quantities of the solution should be possible. Over the years this has been demonstrated by many authors and in various settings when studying \eqref{eq:ddintro}; the list is far too long to present here, but we highlight a few important remarks. For instance, the solvability of the Cauchy problem \eqref{eq:ddintro} and the associated Dirichlet and Neumann problems has been extensively studied when the drift is smooth (and is well controlled as $|x|\rightarrow\infty$). See, for instance, \cite{Friedmanbook1964, IKO1962, LSUbook1968}. Furthermore, fundamental solutions have also been proven to exist and obey Gaussian bounds under such assumptions on the drift. Most notable is the case when the drift is in the so-called subcritical Lady\v{z}\'enskaja-Prodi-Serrin (LPS) class: $\bb\in L_t^pL_x^q$ where
	\begin{equation}\label{eq:LPS}
	\frac{d}{q}+\frac{2}{p}<1.
	\end{equation}
	Under such assumptions, Aronson \cite{Aronson1967,Aronson1968} proved the existence of a fundamental solution to \eqref{eq:ddintro} that obeys Gaussian bounds. Analogously, the system of equations \eqref{eq:ddwpintro}-\eqref{eq:icintro} with $\bb=\bu$ and incompressible $\bu_0$ (the incompressible Navier-Stokes system) has been extensively studied in subcritical spaces. A prominent example is the LPS class \eqref{eq:LPS} \cite{Ladyzhenskaya1967,Prodi1959, Serrin1963} (see also \cite{ Giga1986,Serrin1962}). 
	\item \textbf{\underline{The drift velocity is in a critical class:}} This is a borderline case as some standard analytical tools may fail (while others might still work). For instance, it was shown in \cite{SSSZ2012} that when $\bb\in L_t^{\infty}BMO_x^{-1}$ and is divergence-free, then one can construct a fundamental solution to \eqref{eq:ddintro} that satisfies two-sided Gaussian bounds. The authors of \cite{SSSZ2012} also showed that solutions to \eqref{eq:ddintro} under such hypothesis have a Harnack inequality and consequently experience parabolic regularity in the form of jumping from $L^{\infty}_x$ to $C_x^{0,\alpha}$, which when coupled with the Gaussian bounds, means data in $L^q$ immediately become H\"older continuous. For example, regularity of solutions to the incompressible Navier-Stokes equations in the critical LPS class, \eqref{eq:LPS} with an equality when $d=q=3$ and $p=\infty$, is far from trivial and was obtained in the celebrated work \cite{ESS2003}. Another example is global existence and uniqueness for sufficiently small data in the critical space $\dot{H}^{d/2-1}$ \cite{FK1964}, $L^d$ \cite{Kato1984, SS2017}, $BMO^{-1}$ \cite{KT2001}, and Besov spaces \cite{Cannone1997, Planchon1998}, to name but a few. On the ill-posed side of things, it was proven in \cite{BP2008} that solutions starting from data in the critical Besov space $\dot{B}_{\infty}^{-1,\infty}$ experience norm inflation, meaning the solution map has a discontinuity at the origin. On the other hand, it was also very recently proven in \cite{CP2026} that one loses uniqueness in $BMO^{-1}$. This shows that at the critical level, care must be taken, as some properties of the heat equation may be retained, while others may be lost.
	\item \textbf{\underline{The drift velocity is in a supercritical class:}} This regime is the mathematical analogue of a post-apocalyptic wasteland: it becomes very hard to predict what will happen. The solution may not be unique and regularity may be lost in certain situations, but also sometimes one can still experience parabolic regularity and still have some control over certain norms of the solution. Generally speaking the classical analysis tools (such as fixed point arguments and energy estimates, amongst others) fail in this regime, and one should not in general expect to be able to control critical or subcritical norms of the solution if the drift is assumed to be in a supercritical class. This is not a theorem, and in certain cases, one can break this rule. Whenever this is possible, the proofs are generally subtle, involved, and include ideas that take advantage of certain hidden structures in the underlying model. For instance, the celebrated results of Nash \cite{Nash1958}, De Giorgi \cite{DeGiorgi1957}, and Moser \cite{Moser1960} tell us that if instead of \eqref{eq:ddintro} we solve a parabolic problem in divergence form, then under mere uniform ellipticity conditions, solutions do experience parabolic regularity and immediately become H\"older in space. It was also shown in \cite{SVZ2013} that for two-dimensional, incompressible, time-independent $L^1_{loc}$ drifts, solutions to \eqref{eq:ddintro} gain a logarithmic H\"older modulus of continuity for positive time. while in other situations, the solution may develop a discontinuity in finite time, see also \cite{Wu2024}. Moreover, \cite{Ibdah2022} shows that one can propagate Lipschitz spatial norms, $L^1$ in time, even when the drift is in a supercritical H\"older class. That is, a critical quantity of the solution may be controlled by a supercritical entity of the drift. In Theorem \ref{mainthmdd}, below, we show that subcritical H\"older norms may be controlled by supercritical Lebesgue norms, via a surprisingly simple argument. On the other hand, it was also shown in \cite{SVZ2013} that when diffusion is fractional and the drift is supercritical, then solutions to \eqref{eq:ddintro} may lose regularity. As for the incompressible NSE, non-uniqueness of weak solutions from data belonging to $L^2$ was proven in \cite{BV2019}, while it was strongly suggested that even Leray-Hopf solutions could be non-unique \cite{JS2015}. In fact, one can cherry pick a singular forcing term that makes the incompressible Navier-Stokes equations ill-posed even in the class of Leray-Hopf solutions \cite{ABC2022}. It is worth noting that when studying axisymmetric solutions to the incompressible Navier-Stokes equations, certain Type I blowup scenarios are ruled out, see for instance \cite{KNSS2009, SS2009, Zhang2026}.
	\end{enumerate} 
In this work, we will explore such phenomena in a little more depth by looking at \eqref{eq:ddintro}-\eqref{eq:icintro} and proving three main items. The first result concerns the elliptic-parabolic system when the drift $\bb$ is assumed to be in the subcritical Lady\v{z}\'enskaja-Prodi-Serrin (LPS) class: $\bb\in L_t^pL_x^q$ with $p,q$ satisfying \eqref{eq:LPS}. Our first result established the existence of a fundamental solution associated with \eqref{eq:ddwpintro} under such an assumption on the drift velocity:
\begin{thm}\label{thm:statementmainthm}
	Assume $\bb\in L_t^pL_x^q$ is incompressible, with $p,q$ satisfying \eqref{eq:LPS}. Then there exists a fundamental solution matrix $\cm$, taking the form $\cm(t,x;s,y)=\Psi(t-s,x-y)\ci+\cv(t,x;s,y)$, where $\Psi$ is the heat kernel, $\ci$ is the identity matrix, and $\cv$ is a matrix that has H\"older-continuous first-order derivatives in $x$ and $y$, with $D^2_x\cv$, $D^2_y\cv$, $\partial_t\cv$, and $\partial_s\cv$ living in appropriate mixed-norm Lebesgue spaces. Moreover, if $\mpp:=\ci+\nabla(-\Delta)^{-1}\text{div}$ is the standard Leray projection (see \S \ref{sec:notation}) and we define
	\[
	\bu(t,x):=\intrd \cm(t,x;0,y)\bu_0(y)dy+\int_0^t\intrd \cm(t,x;s,y)\mpp_y[\bff(s,y)]dyds,
	\]
	and let $p$ be the solution to \eqref{eq:peqintro} given by convolution against the Newtonian kernel, then the pair $(\bu,p)$ solves \eqref{eq:ddwpintro} with \eqref{eq:icintro} provided $\bu_0$ and $\bff$ have enough regularity (see Remark \ref{rmk:rmk1} below). Furthermore, $\cm$, $D_x\cm$, and $D_y\cm$ obey pointwise and H\"older bounds analogous to those for the time-dependent Oseen kernel, in the sense that $|\cm(t,x;s,y)|\lesssim\sqrt{\nu(t-s)}(\sqrt{\nu(t-s)}+|x-y|)^{-d-1}$, while its spatial derivatives are controlled by $(\sqrt{\nu(t-s)}+|x-y|)^{-d-1}$, with an implicit constant depending on the subcritical norm $\|\bb\|_{L_t^pL_x^q}$. Moreover, $\cm$ approximates a Dirac mass as $t\rightarrow s^+$ (or $s\rightarrow t^-$), satisfies a matrix version of \eqref{eq:ddwpintro} in the $(t,x)$ variables (Kolmogorov forward equation), and satisfies the adjoint equation in the $(s,y)$ variables (Kolmogorov backward equation). See equations \eqref{eq:FPDE} and \eqref{eq:BPDE} below.
	\end{thm}
	\begin{rmk}
		See Theorem \ref{thm:mainTHM}, below, for a more precise statement and explicit bounds.
	\end{rmk}
	\begin{rmk}
		Note carefully that we do not require the initial condition to be divergence free: the divergence of $\bu$ solves a heat equation, and  choosing $p$ to solve \eqref{eq:peqintro} then forces $(\bu,p)$ to solve \eqref{eq:ddwpintro}.
	\end{rmk}
	\begin{rmk}
		The norms $\|\cv(t,\cdot;s,\cdot)\|_{L_x^{\infty}L_y^q}$ and $\|\cv(t,\cdot;s,\cdot)\|_{L_y^{\infty}L_x^q}$ vanish as $t\rightarrow s^+$ or $s\rightarrow t^{-}$ for some $q\in[1,\infty)$.
	\end{rmk}
	\begin{rmk}
	We point out that the authors in \cite{CI2008} derived an analogue of the Feynman-Kac formula for \eqref{eq:ddwpintro}-\eqref{eq:icintro} in the nonlinear $\bb=\bu$ setting. 
	\end{rmk}
	To our knowledge, the analysis of these kernels was initiated in the work of Lorentz \cite{Lorentz1896}, where a Green's function associated with the stationary problem was constructed. Oseen \cite{Oseen1911,Oseen1927c} then constructed the fundamental solution to the time-dependent Stokes problem, the ``Oseen kernel'', given by a matrix $\co$ such that 
	\[
	\bu(t,x):=\intrd \co(t,x-y)\bu_0(y)dy+\int_0^t\intrd \co(t-s,x-y)\bff(s,y)dyds
	\]
	solves 
	\[
	\partial_t\bu(t,x)-\nu\Delta \bu(t,x)+\nabla p(t,x)=\bff(t,x),\quad \nabla\cdot\bu(t,x)=0,\quad \bu(0,x)=\mpp\bu_0(x),
	\]
	where $\mpp$ is the Leray projection $\mpp:=\ci+\nabla(-\Delta)^{-1}\text{div}$. In modern language, the matrix $\co$ can be constructed from the Fourier symbol
	\[
	\widehat{\co}_{ij}(t,\xi)=e^{-\nu t|\xi|^2}\left(\delta_{ij}-\frac{\xi_i\xi_j}{|\xi|^2}\right),\quad \co_{ij}(t,x)=\delta_{ij}\Psi(t,x)+R_iR_j[\Psi(t,x)],
	\] 
	where $\Psi$ is the heat kernel and $R_i$ is the standard Riesz transform (see \cite{FJR1972}). Ukai \cite{Ukai1987} derived an explicit formula in the half-space, and Lerner \cite{Lerner2009} derived an explicit representation by means of the incomplete Gamma and confluent hypergeometric functions. Such kernels were further developed and analyzed by Solonnikov \cite{Solonnikov1964,Solonnikov1973,Solonnikov1976,Solonnikov2003a,Solonnikov2003b}. Different authors also constructed and analyzed Oseen kernels in whole-space, half-space, and exterior-domain settings (see for instance \cite{AH2025,GT2007, KLLT2023, Deuring2009, Deuring2013, Deuring2010, Hishida2018, Hishida2020, HR2014}). In all of those cases, the drift is either assumed to be a constant or takes on a simple form. To our knowledge, the general case of spatially and temporally varying drifts was only considered by Zhang \cite{Zhang2004} when the drift is in certain Kato classes. However, the pointwise bounds on said fundamental solutions (and their derivatives) seem to hold for short times only and/or under a smallness assumption on the drift velocity depending only on the dimension $d$. An iteration of the aforementioned absolute bounds results in a loss of spatial decay. Here, we prove more under the assumption that the drift is in a subcritical LPS class: we derive explicit pointwise bounds that are valid for all time, without making any smallness assumptions, we derive the forward and backward PDEs satisfied by the fundamental solution, alongside deriving explicit bounds on H\"older norms (in both space and time) of the fundamental solution and its spatial derivative(s), on top of allowing the data and the forcing term to not necessarily be incompressible (our principal part is the heat kernel, as opposed to the Oseen kernel). To our knowledge, this has not been done before. 

The next main item we explore is whether solutions can experience some form of parabolic regularity when the drift term is in a supercritical LPS class. Let us consider \eqref{eq:ddintro} with an incompressible $\bb$ (and $\bff=0$ for simplicity). Duhamel's principle therefore says,
\begin{equation}\label{eq:neweqintro}
	\bu(t,x)=\intrd \Psi(t,x-y)\bu_0(y)dy+\underbrace{\int_0^t\intrd \bu(s,y)(\bb(s,y)\cdot\nabla_y)\Psi(t-s,x-y)dyds}_{=:\widetilde{\bu}(t,x)}.
\end{equation}
In this case, recall that for any $q_0\in[1,\infty]$ we have $\|\bu\|_{L_t^{\infty}L_x^{q_0}}\leq \|\bu_0\|_{L^{q_0}}$, and so by virtue of H\"older's inequality and standard heat kernel estimates we obtain for $\beta\in(0,1)$ sufficiently small and $q,q_0> d$ sufficiently large:
\[
[\widetilde{\bu}(t,\cdot)]_{C_x^{0,\beta}}\lesssim\|\bu_0\|_{L^{q_0}}\int_0^t(\nu(t-s))^{-\alpha}\|\bb(s,\cdot)\|_{L^{q}}\ ds,\quad \alpha:=\frac{d}{2q_0}+\frac{d}{2q}+\frac{\beta+1}{2}<1.
\] 
This tells us that even if the drift term is in a supercritical LPS class, solutions may experience some form of parabolic regularity, provided they begin their lives in a subcritical Lebesgue class. We state this result in terms of H\"older continuity of the associated fundamental solution:
 \begin{thm}\label{mainthmdd}
 Let $d\geq 2$ be given, and choose $q,q^*\geq1$ and $\beta\in[0,1)$ such that
 \[
 	\alpha:=\frac{d}{2}\left(1-\frac{1}{q^*}\right)+\frac{d}{2q}+\frac{\beta+1}{2}<1. 
 \]
 Let $T>0$, and let $\bb:[0,T]\times\rd\rightarrow\rd$ be a given smooth, bounded, divergence-free vector field with bounded H\"older norms, and satisfies $\bb(t,\cdot)\in L^q(\rd)$ for every $t\in[0,T]$. Let $V=V(t,x;s,y)$, where $0\leq s<t\leq T$ and $x,y\in\rd$, be such that $Z(t,x;s,y)=\Psi(t-s,x-y)+V(t,x;s,y)$ is the fundamental solution associated with the operator $\partial_t-\nu\Delta_x+(\bb(t,x)\cdot\nabla_x)$. It follows that there exists a positive constant $C=C(d,\beta,q^*,q)$ depending only on $d$, $\beta$, $q$, and $q^*$ such that for any $0\leq s<t\leq T$ and any $(x_0,x_1)\in\rd\times\rd$ we have 
\[
\|V(t,x_0;s,\cdot)-V(t,x_1;s,\cdot)\|_{L^{q^*}}\leq C|x_0-x_1|^{\beta}\int_s^t(\nu(t-r))^{-\alpha}\|\bb(r,\cdot)\|_{L^{q}}dr.
\]
\end{thm}
\begin{rmk}
We may allow the divergence of $\bb$ to be not necessarily zero, see Theorem \ref{thm:DDmainest}, below. 	The argument can be extended to the case $d=1$, but it requires slightly different estimates that we omit here and will present in a future work where they are more relevant.
\end{rmk}
\begin{rmk}\label{rmk:newrmk}
	Here, $q^*$ is the H\"older conjugate of $q_0$, where $L^{q_0}$ is understood as the regularity class of the data. See the discussion immediately after the following remark. 
\end{rmk}
\begin{rmk}
	In \cite{SVZ2013} and \cite{Wu2024}, the authors constructed incompressible drift velocities that result in loss of continuity of the solution at positive time. The drift velocities constructed belong to the class $L_t^\infty L^{q}_x$, with $q<d$, meaning they are excluded by the above Theorem \ref{mainthmdd}.
\end{rmk}
 \begin{rmk}
 Controlling the regularity of the solution $\bu$ boils down to controlling the regularity of the volume potential $V$: indeed, we have from \eqref{eq:neweqintro} that $\bu=\bu_h+\widetilde{\bu}$, with $\bu_h$ being a solution to the heat equation, so that since $Z=\Psi+V$, $\widetilde{\bu}$ is represented by integration of $\bu_0$ against $V$. Observe that the (homogeneous) space $L_t^{p'}\dot{C}_x^{0,\beta}$ is critical when $p'=2/(1+\beta)$. As explained previously, in general one should not expect to control the $L_t^{p'}\dot{C}_x^{0,\beta}$ seminorm of $\widetilde{\bu}$ (as defined in \eqref{eq:neweqintro}) when $p'\geq 2/(1+\beta)$ if $\bb$ is in a supercritical LPS class. Controlling critical or subcritical norms of the solution usually requires the drift to be at least in a critical class, or one has to take advantage of a very subtle feature of the underlying PDE: usually such arguments are involved and highly nontrivial, see for instance \cite{DeGiorgi1957,Ibdah2022,Moser1960,Nash1958,SVZ2013}. Nonetheless, upon asking the commercially available GPT-6.2 Astra software to audit and referee this manuscript (including Theorem \ref{mainthmdd} and its proof), it pointed out that Theorem \ref{mainthmdd} allows us to control subcritical norms of the solution under supercritical assumptions on the drift: take, for instance, $q_0=q=\infty$, let $\beta\in(0,1)$, and choose $p\in(2/(2-\beta),2)$. For an interval $A\subset \rone$, let $\mathbf{1}_{A}$ be the indicator function associated with $A$, and define $K_T,L_T, C_T:(-\infty,\infty)\rightarrow[0,\infty)$ by 
 \[
 K_T(r):=r^{-\alpha}\mathbf{1}_{(0,T]}(r),\quad L_T(r):=\|\bb(r,\cdot)\|_{L^\infty}\mathbf{1}_{[0,T]}(r),\quad C_T(t):= K_T*L_T(t)=\int_{-\infty}^{\infty}K_T(t-r)L_T(r)dr.
 \] 
 By our restriction on $p$, we may choose $p'\in[2,\infty)$ obeying
 \[
\alpha= \frac{\beta+1}{2}<1+\frac{1}{p'}-\frac{1}{p}\leq 1,
 \]
 so that if $p_1\geq 1$ is defined by $1/p_1:=1+1/p'-1/p$ then $\alpha p_1<1$, meaning we may apply Young's convolution inequality
 \[
  \|K_T*L_T\|_{L^{p'}}\leq \|K_T\|_{L^{p_1}}\|\bb\|_{L^p_tL_x^{\infty}}
 \] 
 to conclude that $\widetilde{\bu}\in L_t^{p'}\dot{C}_x^{0,\beta}$, where $2/(\beta+1)<2\leq p'<2/\beta$. Observe that this requires $\bb\in L_t^pL_x^{\infty}$, with $p\in(2/(2-\beta),2)$, meaning it is supercritical, while we get $\widetilde{\bu}\in L_t^{p'}\dot{C}_x^{0,\beta}$, with $p'\geq 2>2/(\beta+1)$: subcritical.
 \end{rmk}
As was pointed out earlier, one can show that solutions to \eqref{eq:ddintro} gain H\"older continuity simply by appealing to Duhamel's principle and the fact that Lebesgue norms of the solution cannot exceed those of the initial data. This approach, although simple, relies on a crucial fact: one has to know, a priori, that the evolution equation doesn't expand \emph{high enough Lebesgue norms}. In particular, it is very difficult to adapt such a proof to solutions of \eqref{eq:ddwpintro}-\eqref{eq:icintro}. The slightly more sophisticated route of controlling the fundamental solution, however, is a more useful approach that opens different avenues. It is based on a duality argument: for every fixed $(t,x)$, the associated fundamental solution $Z(t,x;\cdot,\cdot)=\Psi(t-\cdot,x-\cdot)+V(t,x;\cdot,\cdot)$ solves 
\[
-\partial_sZ(t,x;s,y)-\nu\Delta_yZ(t,x;s,y)-\bb(s,y)\cdot\nabla_yZ(t,x;s,y)=0.
\]
In particular, the finite difference $V(t,x+h;s,y)-V(t,x;s,y)$ solves a transport-diffusion equation in the $(s,y)$ variables with a forcing term involving the drift and finite differences of the heat kernel. Since we have 
\[
\bu(t,x+h)-\bu(t,x)=\intrd [Z(t,x+h;0,y)-Z(t,x;0,y)]\bu_0(y)dy,
\]
we note that by duality, and by requiring the initial data to have sufficiently high Lebesgue regularity, we need only to estimate the $L^{q^*}_y$ norm of the finite difference, \emph{where $q^*$ is now small}, as opposed to the previous strategy of Duhamel's principle, which requires control of \emph{a large $L^q$ norm} of the solution (in order to handle the singularity from finite differences of the heat kernel under the volume potential in the Duhamel formula). 

Our hope was for such a strategy to carry over to \eqref{eq:ddwpintro}. A fundamental solution in this case was constructed in Theorem \ref{thm:mainTHM}, below, and the backward (adjoint) equation was derived. Nonetheless, the forcing term in the backward equation for the volume potential $\cv$ involves (as was pointed out earlier) finite differences of gradients of heat potentials (Oseen kernels in this case), which are very singular. In particular, we would need to measure the evolution of $L^{q^*}_y$ norms, where $q^*$ is close to 1. This does not seem to be a trivial task, due to the presence of the Leray projection, which can be easily managed if $q^*=2$ but is otherwise troublesome. We do not believe this to be a trivial task, and as such, it will be the subject of an investigation in the near future. For now, we extend the first strategy, which uses Duhamel's principle and (Oseen) kernel estimates, to \eqref{eq:ddwpintro}. We show that in three dimensions, if the drift is in the supercritical class $L^\infty_tL^2_x\cap L^2_tL^{6+\epsilon}_x$ (which is just barely above the standard Leray-Hopf class), for some $\epsilon>0$, then the solution is in a supercritical $L_t^pC_x^{0,\beta}$ class.
\begin{thm}\label{secondthm}
Let $d\in\{2,3\}$, $\bb:[0,T]\times\rd\rightarrow\rd$ be a given vector field satisfying the hypotheses of Theorem \ref{thm:statementmainthm}, and let $\cm=\cm(t,x;s,y)$ be the fundamental solution associated with \eqref{eq:ddwpintro}-\eqref{eq:peqintro}, given by Theorem \ref{thm:statementmainthm} and decomposed as $\cm(t,x;s,y)=\Psi(t-s,x-y)\ci+\cv(t,x;s,y)$. Let $q_0\in(d,\infty)$, $q_1>2d/(4-d)$, and $\beta\in(0,1)$ be chosen such that 
\[
\alpha_0:=\frac{d}{2}\left(\frac{1}{q_0}+\frac{1}{q_1}\right)+\frac{\beta+1}{2}<1,\quad \alpha_1:=\frac{d}{2}\left(\frac{1}{2}+\frac{1}{q_1}\right)+\frac{\beta}{2}<1,
\]
and assume further that $\bb\in L_t^{\infty}L_x^2\cap L_t^2L_x^{q_1}$. It follows that there exists a constant $C>0$ depending only on $d$, $q_0$, $q_1$, and $\beta$ (but is otherwise independent of $\nu$, $\bb$, and $T$) such that for any fixed $s\in[0,T]$ and any vector field $\bw(s,\cdot)\in L^{q_0}(\mathbb{R}^d)\cap L^2(\rd)$, we may find a $\Gamma_\bw(\cdot,s):[s,T]\rightarrow [0,\infty)$ obeying the bound
\[
\int_s^r\Gamma_\bw^2(\tau,s)d\tau\leq C\nu^{-\frac{d}{q_0}-2}\|\bb\|_{L^{\infty}_tL_x^2}^2(r-s)^{1-\frac{d}{q_0}}\|\bw(s,\cdot)\|_{L^{q_0}}^2
\]
and for which the following bound holds true for every $0\leq s<t\leq T$ and every $h\in\mathbb{R}^d$
\begin{align*}
	&\sup_{x\in\rd}\left|\int_{\rd}\left[\cv(t,x+h;s,y)-\cv(t,x;s,y)\right]\bw(s,y)dy\right|\nonumber\\
	&\leq C|h|^\beta\int_s^t\left[\|\bw(s,\cdot)\|_{L^{q_0}}(\nu(t-r))^{-\alpha_0}+(\nu(t-r))^{-\alpha_1}\Gamma_{\bw}(r,s)\right]\|\bb(r,\cdot)\|_{L^{q_1}}dr.
\end{align*}
	
\end{thm}
\begin{rmk}
Standard density arguments allow us to remove the $L^2$ restriction on $\bw(s,\cdot)$.
\end{rmk}

\begin{rmk}
Note that the condition $q_1>2d/(4-d)$ makes no sense when $d\geq 4$. Thus, this is a result that is only applicable in two or three dimensions. In three dimensions, it reads as $q_1>6$, and so as long as $\bb\in L_t^\infty L_x^2\cap L^{2}_tL^{6+\epsilon}_x$, we get $\bu\in L^p_tC_x^{0,\beta}$ for some $p>1$ and $\beta\in(0,1)$ small enough. Since $H^1\hookrightarrow L^6$ in three dimensions, the above theorem says that if a solution to the incompressible Navier-Stokes equations arises from subcritical initial data and lies \emph{slightly} above the $L_t^2H_x^1$ energy class, then it gains H\"older continuity in space, in a supercritical fashion, even if it blows up in finite time. 
\end{rmk}
\begin{rmk}
It was shown in \cite{SV2012} that if the drift is in critical H\"older and/or Morrey spaces, then one may propagate H\"older regularity of the solution to \eqref{eq:ddwpintro} from the initial data, uniformly in time. On the other hand, it was shown in \cite{Ibdah2022} that Lipschitz regularity of the initial datum can be propagated $L^1$ in time under the assumption that the drift is in critical H\"older spaces. Theorem \ref{secondthm} is different: it gives an a priori smoothing estimate for the action of $\cv$ on subcritical Lebesgue data, with bounds depending only on supercritical entities of the drift. That is to say, the results in \cite{Ibdah2022, SV2012} \emph{propagate the regularity} under critical assumptions on the drift, while Theorem \ref{secondthm} shows that the solution experiences a smoothing effect under supercritical assumptions on the drift. Of course, here all this is listed in the sense of \emph{a priori} bounds that the reader can then use to construct solutions. 
\end{rmk}

This paper is organized as follows. In \S\ref{sec:background}, we provide some background information and briefly describe the heuristics involved in proving the main results. Section \ref{sec:notation} introduces some notation, derives some estimates on the Oseen kernel, and lists technical lemmas that we need before stating a more detailed version of Theorem \ref{thm:statementmainthm}. Section \ref{sec:mainsec} contains the rigorous proofs of all three main results. 
\subsection*{Acknowledgments} This work was initiated in the summer of 2023 but was put on hold until now. The fundamental ideas belong to the author, as do all the tricks, subtle observations, and technical details. Commercially available Google Gemini 3.1 ``Thinking'', 4 ``Hydrogen'', and GPT-6.2 Astra software were used for literature review, proofreading, and auditing the manuscript. The author performed the original calculations and wrote the original manuscript by hand, and the software verified the correctness of the results and suggested various edits to fix typos, minor grammatical errors, and minor calculation errors. Useful mathematical remarks made by the software are explicitly laid out.

\section{Preliminaries}\label{sec:prelimandnotation}
\subsection{Background and heuristics}\label{sec:background}
Let us briefly explain the idea behind the proof of Theorem \ref{thm:statementmainthm} (or rather, its more elaborate version, Theorem \ref{thm:mainTHM} stated below). It is based on the classical parametrix method of Levi \cite{Levi1969}, used to construct fundamental solutions for local parabolic operators of the form $\partial_t-a(t,x)\Delta+\bb(t,x)\cdot\nabla+c(t,x)$, see also \cite{Friedmanbook1964,IKO1962,LSUbook1968}. The main challenge in constructing such a fundamental solution is that the initial datum is a Dirac mass. When $a=\nu$ is constant and $b=c=0$, we have an explicit construction, the heat kernel, 
\[
	\Psi(\tau,\lambda):=\frac{1}{(4\pi\nu \tau)^{d/2}}\exp\left(\frac{-|\lambda|^2}{4\nu\tau}\right), \quad (\tau,\lambda)\in(0,\infty)\times\rd,
\]
which can be derived, for instance, via Fourier analysis, or by using scale invariance and seeking radial solutions. For the general case, the idea is to ``perturb'' the heat kernel, in one way or another, and seek a fundamental solution of the form 
\[
Z(t,x;s,y)=Z_0(t,x;s,y)+V(t,x;s,y),
\]
where $Z_0$ is the principal part and $V$ is the corrective term. $Z_0$ is chosen to evolve from a Dirac mass, experiencing parabolic regularity and becoming smooth for $t>s$. This makes it, however, have a singularity near $t=s$, making the construction of $V$ not a trivial matter. The trick, generally referred to as the ``parametrix method of Levi'', is to choose $Z_0$ to satisfy the heat diffusion equation with a ``frozen'' coefficient: $\partial_tZ_0(t,x;s,y)-a(s,y)\Delta_xZ_0(t,x;s,y)=0$, while $V$ is chosen to annihilate the remainder term. If the coefficients are H\"older continuous, then such a remainder becomes manageable owing to bounds of the form $|\lambda|^{\alpha}\Psi(\tau,\lambda)\lesssim (\nu\tau)^{\alpha/2}\Psi(2\tau,\lambda)$, which will help absorb the singularity near $\tau=0$ (or $t=s$) when constructing $V$. If the diffusion coefficient is just a constant $a(t,x)=\nu>0$, then we take $Z_0=\Psi$. 

For our purposes, diffusion is always taken to be a constant $a(t,x)=\nu>0$, and so the principal part will always be taken to be the heat kernel. The classical way of constructing $V$ is to choose it to be of the form
\[
V(t,x;s,y):=\int_s^t\intrd \Psi(t-r,x-\sigma)\cq(r,\sigma;s,y)d\sigma dr
\]
for some weight function $\cq$. The purpose of $V$ is to neutralize the remainder when the parabolic operator is applied to the principal part, in our case the heat kernel. Setting 
\[
\ck(t,x;s,y):=-c(t,x)\Psi(t-s,x-y)-(\bb(t,x)\cdot\nabla_x)\Psi(t-s,x-y),
\]
we see that if $\cq$ solves the integral equation
\[
\cq(t,x;s,y)=\ck(t,x;s,y)+\int_s^t\intrd \ck(t,x;r,\sigma)\cq(r,\sigma;s,y)d\sigma dr,
\]
then $Z$ will be a solution to the parabolic equation (with constant diffusion). Thus, the analysis boils down to writing down and bounding the solution to the above Volterra integral equation of the second kind. The resolvent operator involves iterated convolutions: for instance, substituting the solution into the integral equation, we see the need to bound the convolution (taking $c=0$ for simplicity)
\[
\int_s^t\intrd |\bb(r,\mu)||\nabla \Psi(t-r,x-\mu)||\nabla\Psi(r-s,\mu-\sigma)|d\mu dr,
\]
and it should be clear that requiring $\bb\in L_t^pL_x^q$ with $p,q$ being in the LPS subcritical regime $d/(2q)+1/p<1/2$ allows us to close the argument. 

Here, we will employ this technique to construct a fundamental solution matrix, $\cm$, associated with the drift-diffusion PDE with a pressure term \eqref{eq:ddwpintro}-\eqref{eq:icintro}. That is, we seek a matrix-valued function $\cm=\cm(t,x;s,y)$ such that if $\bu:[0,T]\times\rd\rightarrow\rd$ is defined by 
\begin{equation}\label{eq:defuheaur}
\bu(t,x):=\intrd \cm(t,x;0,y)\bu_0(y)dy+\int_0^t\intrd\cm(t,x;s,y)\mpp_y[\bff(s,y)]dyds
\end{equation}
and $p:[0,T]\times\rd\rightarrow\rone$ solves 
\[
-\Delta p(t,x)=\nabla\cdot((\bb(t,x)\cdot\nabla)\bu(t,x))-\nabla\cdot\bff(t,x)
\]
then the pair $(\bu,p)$ solves \eqref{eq:ddwpintro}. Notice that we impose no incompressibility constraint on the solution $\bu$, nor do we impose one on $\cm$. Nonetheless, by the way $p$ is defined, we have $(\bb(t,x)\cdot\nabla)\bu(t,x)+\nabla p(t,x)-\bff(t,x)=\mpp[(\bb(t,x)\cdot\nabla)\bu(t,x)-\bff(t,x)]$, where $\mpp$ is the well-known Leray projection, $\mpp:=\ci+\nabla(-\Delta)^{-1}\text{div}$, that acts on vector fields (see \eqref{eq:deflerayprojvect} and the discussion before and after it, below). It follows that if $\theta:=\text{div}(\bu)$ then $\bu$ and $\theta$ solve 
\begin{align}
	&\partial_t\bu(t,x)-\nu\Delta\bu(t,x)+\mpp_x[(\bb(t,x)\cdot\nabla)\bu(t,x)]=\mpp_x[\bff(t,x)],\label{eq:ddwpheur}\\
	&\partial_t\theta-\nu\Delta\theta=0.
\end{align}
The divergence of $\bu$ will therefore be zero provided it started off that way at $t=0$, and so when constructing the fundamental solution, we may consider the operator $\cl_{t,x}:=\partial_t-\nu\Delta+\mpp[\bb\cdot\nabla]$ and completely ignore the pressure/incompressibility constraints. In particular, we choose our principal part of the fundamental solution $\cm$ to be the heat kernel. We could also choose the principal part to be the Oseen kernel, and in this case, the difference will be 
\[
\lim_{t\rightarrow s^+}\intrd \cm(t,x;s,y)\bw(y)\ dy=\mpp_x[\bw(x)].
\] 

Thus, we see the need to properly extend the notion of Leray projection to matrices. Recall that a key property of the Leray projection is that it annihilates gradient fields: $\mpp[\nabla p]=0$ for any scalar $p$. If we want to preserve this property for matrices, that is, if we want $\mpp[\nabla \bu]=0$ whenever $\nabla \bu$ is the Jacobian of the vector field $\bu$, then we should define the divergence of a matrix as the operator that maps a matrix into a vector field whose entries are the divergences of the corresponding rows of the matrix. That is:
\begin{defs}\label{def:divv}
Let $M:\rd\rightarrow \mathbb{R}^{d\times d}$ be a smooth matrix-valued function. We define $\divv(M):\rd\rightarrow\rd$ to be the vector field whose $i$th entry is the divergence of the $i$th row vector of $M$: 
\[
	[\divv(M)]_i:=\sum_{k=1}^d\partial_k M_{ik},\quad i\in\{1,\cdots,d\}.
\]
\end{defs}
\begin{defs}\label{def:leraymat}
Let $M:\rd\rightarrow \mathbb{R}^{d\times d}$ be a smooth matrix-valued function. We define $\mpp(M):\rd\rightarrow\mathbb{R}^{d\times d}$ as the matrix-valued function given by 
\[
	\mpp(M):=M+\nabla(-\Delta)^{-1}\divv(M),
\]
where $\divv(M)$ is the vector field in Definition \ref{def:divv}, $(-\Delta)^{-1}$ is the nonlocal operator given by convolution against the Newtonian kernel, and $\nabla$ is the Jacobian of a vector field.
\end{defs} 
\begin{rmk}
Analogously, if $M^r_i$ is the $i$th row vector of $M$, then the $i$th row vector of the matrix $\mpp(M)$ is nothing but the vector $\mpp(M^r_i)$ where this latter $\mpp$ is the standard Leray projector for vector fields \eqref{eq:deflerayprojvect}.
\end{rmk}
\begin{rmk} 
We clearly see that $\mpp[\nabla \bu]=0$ whenever $\bu$ is a vector field and $\nabla\bu$ is its Jacobian. Consequently, $\mpp^2[M]=\mpp[M]$ for any matrix $M$. 	
\end{rmk}

\begin{rmk}
	 Whenever we have a matrix as a function of more than one variable, $M=M(x,y)$, we usually add a subscript to indicate the variable in which we take the projection: $\mpp_x$ means project in $x$ and treat the $y$ variable as a constant, $\mpp_x(M(x,y))=M(x,y)+\nabla_x(-\Delta)_x^{-1}\divv_x(M(x,y))$.
\end{rmk} 
With these definitions in mind, we may be tempted to construct the matrix $\cm$ that solves $\cl_{t,x}\cm(t,x;s,y)=0$, where $\cl_{t,x}$ is the operator associated with \eqref{eq:ddwpheur}. As it turns out, if we do that and define $\bu$ by \eqref{eq:defuheaur}, then $\bu$ would not solve \eqref{eq:ddwpheur}, not unless $\cm$ is a symmetric matrix. The reason is that whenever $\ba$ is a constant vector, then we may have $\mpp[M(x)\ba]\neq \mpp[M(x)]\ba$, and in particular, $\mpp_x[\cm(t,x;s,y)\bu_0(y)]\neq \mpp_x[\cm(t,x;s,y)]\bu_0(y)$ could be a true statement. Instead, we have $\mpp[M(x)\ba]=\mpp^*[M^*(x)]\ba$ where the asterisk denotes transpose (see Lemma \ref{lem:propleraymat} below). Thus, we must seek $\cm$ that solves
\begin{align*}
&\partial_t\cm(t,x;s,y)-\nu\Delta\cm (t,x;s,y)+\mpp_x^*[(\bb(t,x)\cdot\nabla )\cm^*(t,x;s,y)]=0, \quad (t,x)\in(s,T]\times\rd,\\
&\lim_{t\rightarrow s^+}\cm(t,x;s,y)=\delta(x-y)\ci,
\end{align*}
where $\ci$ is the identity matrix. It is clear that if $\cm=\cm^*$ then obviously $\cl_{t,x}\cm=0$, but this may not be the case. Inspired by the parametrix method of Levi, if we set $\ml_{t,x}:=\partial_t-\nu\Delta+\mpp_x^*[(\bb(t,x)\cdot\nabla)^*]$ then we seek $\cm(t,x;s,y)$ to be the sum of a principal operator and a corrective term: 
\[
\cm(t,x;s,y)=\Psi(t-s,x-y)\ci+\cv(t,x;s,y),
\]
such that $\ml_{t,x}\cm=0$. As in the classical parabolic problem, $\cv$ will be a volume potential consisting of a weight integrated against a kernel, where the weight solves an integral equation. If we work with this ansatz, we quickly realize that the kernel associated with the Volterra integral equation is $\ck(t,x;s,y):=-\mpp_x[(\bb(t,x)\cdot\nabla_x)\Psi(t-s,x-y)\ci ]$. Bounding the Leray projection of a product is cumbersome and makes it very hard to get a decent estimate on the convolution of the kernel with itself iteratively, which is needed to build the resolvent operator. Thus, we make a different ansatz based on Duhamel's principle: 
\[
\cm(t,x;s,y)=\Psi(t-s,x-y)\ci-\int_s^t\intrd [\Psi(t-r,x-\sigma)\ci ]\mpp_{\sigma}^*[(\bb(r,\sigma)\cdot\nabla_\sigma)\cm^*(r,\sigma;s,y)]d\sigma dr.
\]
Lemma \ref{lem:propleraymat} tells us that the integration-by-parts formula associated with the Leray projection of a matrix as defined by Definition \ref{def:leraymat} reads as 
\[
\intrd [\mpp M(x)]N(x)dx=\intrd M(x)[\mpp^*N^*(x)] dx
\]
so that upon applying this formula, using the divergence-free nature of $\bb$, and observing that the Oseen kernel $\co$ is given by $\co(\tau,\lambda):=\mpp_\lambda[\Psi(\tau,\lambda)\ci]$, we see that $\cm$ must solve the Volterra integral equation
\begin{equation}\label{eq:IEeqheur}
\cm(t,x;s,y)=\Psi(t-s,x-y)\ci+\int_s^t\intrd (\bb(r,\sigma)\cdot\nabla_\sigma)\co(t-r,x-\sigma)\cm(r,\sigma;s,y)d\sigma dr.
\end{equation}
Setting $\ck_0(t,x;r,\sigma):=(\bb(r,\sigma)\cdot\nabla_\sigma)\co(t-r,x-\sigma)$, we see that if we plug the solution into itself iteratively, we get the representation 
\[
		\cm(t,x;s,y)=\Psi(t-s,x-y)\ci+\sum_{n=0}^{\infty}\int_s^t\intrd \ck_n(t,x;r,\sigma)\Psi(r-s,\sigma-y) d\sigma dr,
\]
	where
	\[
	\ck_{n+1}(t,x;r,\sigma):=\int_r^t\intrd \ck_0(t,x;\tau,\mu)\ck_{n}(\tau,\mu;r,\sigma)d\mu d\tau,\quad n=0,1,2,\dots.
	\]
	Thus, it all boils down to bounding the iterated kernels and showing that the Neumann series converges, and consequently the resolvent operator is well defined. It should be clear that such a task is much easier to complete with the kernel $\ck_0$ as opposed to $\mpp_x[\bb\cdot\nabla_x\Psi]$: it is not too hard to obtain decay estimates on $\partial_x\co$ (Proposition \ref{prop:kernelbds}) and on convolutions of it with itself (Lemma \ref{lem:convitbd}), allowing us to obtain pointwise estimates on the volume potential $\cv$, and hence on $\cm$. This, of course, comes at a price: it makes showing differentiability of $\cv$ (and hence $\cm$) harder. Taking a derivative in $x$ in \eqref{eq:IEeqheur} results in two derivatives of the Oseen kernel, making the singularity as $r$ approaches $t$ non-integrable. There, however, is a workaround which we describe at the beginning of \S\ref{sec:mainsec}, below, before rigorously proving all of this. As for the proofs of Theorems \ref{mainthmdd} and \ref{secondthm}, those heuristics were described in the introduction. 
\subsection{Notation, Oseen kernel, and some technical lemmas}\label{sec:notation}
For the sake of clarity, we make precise definitions of various entities used in vector calculus, which the experienced reader may be well aware of. Let ${\bf{e}}\in\rd$ be a vector, and let $M\in\mathbb{R}^{d\times d}$ be a $d\times d$ matrix. We always think of vectors as column vectors, and by $M_{ij}$ we mean the entry in the $i$th row and $j$th column of the matrix $M$. This makes $M{\bf e}$ a column vector, with $(M{\bf e})_i=M_{ij}{\bf e}_j$, and we omitted a sum over the $j$ index. We define standard inner products on vectors and matrices: given $\bu,\bv\in\rd$ and $M,N\in \mathbb{R}^{d\times d}$ we have 
\[
\bu \cdot \bv=\sum_{i=1}^du_iv_i,\quad \langle M,N\rangle=\text{tr}(M^*N)=\sum_{i,j=1}^dM_{ij}N_{ij},
\]
where $M^*$ denotes the transpose. Those induce norms,
\begin{equation}\label{eq:defeucnorm}
	|\bu|^2:=\bu\cdot \bu=\sum_{i=1}^du_i^2,\quad |M|^2:=\sum_{i,j=1}^dM_{ij}^2=\text{tr}(M^*M),
\end{equation}
which in turn induce $L^p$ norms for vector fields and matrix-valued functions: for a vector field $\bu:\rd\rightarrow\rd$ and a matrix-valued function $M:\rd\rightarrow\mathbb{R}^{d\times d}$, we define their $L^p$ norms as 
\[
	\|\bu\|_{L^p}:=\left(\intrd |\bu(x)|^pdx\right)^{1/p},\quad \|M\|_{L^p}:=\left(\intrd|M(x)|^pdx\right)^{1/p},
\]
where $|u(x)|$ and $|M(x)|$ are the scalars defined in \eqref{eq:defeucnorm}. By duality, we have for $p\in(1,\infty)$,
\[
\|\bu\|_{L^p}=\sup_{\|\bv\|_{L^q}\leq 1}\intrd \bu\cdot \bv dx,\quad \|M\|_{L^p}=\sup_{\|N\|_{L^q}\leq 1}\intrd \text{tr}(M^*N)dx,\quad \frac{1}{p}+\frac{1}{q}=1.
\]
By a slight abuse of notation, we write $M\in L^p(\rd)$ to mean it has a finite $L^p$ norm regardless of whether the output of the mapping $M$ is a scalar, a vector, or a matrix (the distinction will be clear from context). At some point, we will be dealing with mixed $L^p$ norms of functions of more than one variable: 
\begin{defs}
	For a function $f:\mathbb{R}^m\times\rd\rightarrow \mathbb{R}$ (or into $\mathbb{R}^k$ or $\mathbb{R}^{k\times k}$), by $\|f\|_{L^p_xL^q_y}$ we mean 
	\[
	\left(\int_{\mathbb{R}^m}\left(\intrd |f(x,y)|^qdy\right)^{p/q}dx\right)^{1/p}.
	\]
\end{defs}	
For a vector field $\bu:\mathbb{R}^d\rightarrow\mathbb{R}^d$, we define $\nabla \bu$ as the matrix whose $j$th row vector is $\nabla u_j$ (the Jacobian), while the divergence of $\bu$ is defined as $\text{div} (\bu)=\nabla\cdot \bu=\partial_j u_j$, where summation over $j$ is understood. We also recall the classical Leray-Helmholtz decomposition of a vector field into a potential and a divergence-free vector field: $\bu=\bv-\nabla q$, where $\text{div}(\bv)=0$ and $-\Delta q=\text{div} (\bu)$. This makes $\bv=\bu+\nabla (-\Delta)^{-1}\text{div} (\bu)$; the operator $\mpp$ acting on smooth vector fields by
\begin{equation}\label{eq:deflerayprojvect}
	\mpp \bu:=\bu+\nabla(-\Delta)^{-1}\text{div}(\bu),
\end{equation}
is referred to as the Leray projection, an order zero operator that is a projection onto the space of divergence-free vector fields. In particular, it annihilates potentials, and consequently we have $\mpp^2=\mpp$ so that $\bu$ is divergence-free if and only if $\mpp \bu=\bu$. Furthermore, it is well known that $\mpp$ is a bounded linear operator on $L^p$ whenever $p\in (1,\infty)$: given any $p\in(1,\infty)$, there exists a constant $C_p>0$ (blowing up as $p$ goes to 1 or infinity) such that 

\[
	\|\mpp\bu\|_{L^p}\leq C_p\|\bu\|_{L^p},\quad \forall \bu\in L^p(\rd).
\]
Recall that such a projection was extended in \S\ref{sec:background} to matrix-valued functions according to Definition \ref{def:leraymat}. We will need to use the following properties of such an extension:

\begin{lem}\label{lem:propleraymat}
Let $M:\rd\rightarrow\mathbb{R}^{d\times d}$ and let $N:\rd\rightarrow\mathbb{R}^{d\times d}$. Let $\mpp^*[M]:=M^* +\nabla^* (-\Delta)^{-1}\divv(M)=[\mpp M]^*$, where the asterisk denotes the transpose and $\divv$ and $\mpp$ represent the divergence  and the Leray projection of a matrix as defined in Definitions \ref{def:divv} and \ref{def:leraymat}, respectively, and let $\ba\in\rd$ be a constant vector, and let $A$ be a constant matrix. It follows that
\begin{align}
	&\intrd [\mpp M(x)]N(x)dx=\intrd M(x)[\mpp^*N^*(x)] dx,\label{eq:leraymatrixibp}\\
	&\mpp(M(x)\ba)=[\mpp^*M^*(x)]\ba\label{eq:lerayproductvect}\\
	&\mpp(AM(x))=A[\mpp M(x)],\label{eq:lerayprodmat}
\end{align}
assuming the matrix-valued functions involved have sufficient regularity and belong to the appropriate Lebesgue spaces in order to make sense of the integrals.
\end{lem}
\begin{rmk}
It is not too hard to prove that 
\[
\intrd \langle\mpp M(x),N(x)\rangle dx=\intrd \langle M(x),\mpp N(x)\rangle dx,\quad \langle A,B\rangle=\text{tr}(A^*B)=\sum_{i,j=1}^dA_{ij}B_{ij}.
\]	
The identity \eqref{eq:leraymatrixibp} is different: the integral is a matrix and not a scalar. Moreover, it is important to point out that $\mpp^*M$ is exactly the transpose of the matrix $\mpp M$, and so generally speaking, $\mpp^*[M^*]=M+\nabla^*(-\Delta)^{-1}\divv (M^*)\neq \mpp M$.
\end{rmk}

\begin{rmk}
Even though \eqref{eq:lerayprodmat} is true, in general, $\mpp (M(x)A)\neq [\mpp M(x)]A$ whenever $A$ is a constant matrix.
\end{rmk}

\begin{proof}
Recall that for any vector field  $\bv:\rd\rightarrow\rd$, $\nabla \bv$ is the Jacobian: $(\nabla \bv)_{ik}=\partial_k v_i$. It follows that 
\[
(\nabla \bv N)_{ij}=\sum_{k=1}^d\partial_k v_iN_{kj}\implies\intrd (\nabla \bv N)_{ij}dx=-\intrd v_i\sum_{k=1}^d\partial_k N_{kj}dx.
\]
If $N^*$ is the transpose of $N$, then notice that $N_{kj}=N^*_{jk}$ so that 
\[
\intrd (\nabla \bv N)_{ij}dx=-\intrd v_i\sum_{k=1}^d\partial_k N^*_{jk}dx=-\int v_i\divv(N^*)_jdx.
\]
Next, if $\bv=(-\Delta)^{-1}\divv(M)$ then
\[
v_i=(-\Delta)^{-1}\sum_{k=1}^d\partial_k M_{ik}\implies \intrd (\nabla \bv N)_{ij}dx=\intrd\sum_{k=1}^dM_{ik}\partial_k(-\Delta)^{-1}\divv(N^*)_jdx,
\]
leading to the identity 
\[
\int_{\rd}[\nabla (-\Delta)^{-1}\divv(M)]N dx=\int_{\rd}M[\nabla^* (-\Delta)^{-1}\divv(N^*)]dx
\]
being true for any two matrices $M$ and $N$. It follows that
\begin{align*} 
\intrd [\mpp M]Ndx=&\intrd MN dx+\intrd\nabla(-\Delta)^{-1}\divv(M)Ndx=\intrd MN dx+\intrd M\nabla^*(-\Delta)^{-1}\divv(N^*)dx\\
=&\intrd M[N+\nabla^*(-\Delta)^{-1}\divv(N^*)]dx=\intrd M[N^*+\nabla(-\Delta)^{-1}\divv(N^*)]^*dx=\intrd M\mpp^*[N^*]dx,
\end{align*}
which is precisely \eqref{eq:leraymatrixibp}. As for \eqref{eq:lerayproductvect}, we start with
\[
\text{div}[M\ba]=\sum_{k=1}^d\sum_{i=1}^d\partial_k M_{ki}a_i=\sum_{i=1}^da_i\sum_{k=1}^d\partial_k M^*_{ik},
\]
which in turn gives 
\[
(\nabla (-\Delta)^{-1}\text{div}[M\ba])_j=\partial_j\left[\sum_{i=1}^d\sum_{k=1}^d(-\Delta)^{-1}\partial_k M^*_{ik}a_i\right]=\partial_j\left[\sum_{i=1}^d(-\Delta)^{-1}(\divv(M^*))_ia_i\right]=\partial_j(-\Delta)^{-1}\divv(M^*)\cdot \ba,
\]
whence the identity 
\[
\nabla (-\Delta)^{-1}\text{div}[M\ba]=[\nabla^*(-\Delta)^{-1}\divv(M^*)]\ba.
\]
Now \eqref{eq:lerayproductvect} follows through immediately:
\begin{align*}
\mpp[M\ba]=M\ba+\nabla(-\Delta)^{-1}\divv[M\ba]=&M\ba+\nabla^*(-\Delta)^{-1}\divv(M^*)\ba=\left[M+\nabla^*(-\Delta)^{-1}\divv(M^*)\right]\ba\\
=&\left[M^*+\nabla(-\Delta)^{-1}\divv(M^*)\right]^*\ba=\mpp^*(M^*)\ba.
\end{align*}
Finally, we calculate:
\[
(AM(x))_{ij}=\sum_{k=1}^dA_{ik}M_{kj}(x)\implies \divv(AM)_{i}(x)=\sum_{j=1}^d\partial_j\left(\sum_{k=1}^dA_{ik}M_{kj}(x)\right)=\sum_{k=1}^dA_{ik}\sum_{j=1}^d\partial_jM_{kj}(x),
\]
whence $\divv(AM)=A[\divv(M)]$ whenever $A$ is a constant matrix. It follows that $\nabla(-\Delta)^{-1}\divv(AM)=A\nabla (-\Delta)^{-1}\divv(M)$, from which \eqref{eq:lerayprodmat} follows.
\end{proof}
With that out of the way, we move on to describing the Oseen kernel. Let $d\in\mathbb{Z}^+$, let $\nu>0$, and let 
\[
	\Psi(\tau,\lambda):=\frac{1}{(4\pi\nu \tau)^{d/2}}\exp\left(\frac{-|\lambda|^2}{4\nu\tau}\right), \quad (\tau,\lambda)\in(0,\infty)\times\rd
\]
be the heat kernel, which solves $\partial_\tau\Psi-\nu\Delta_\lambda\Psi=0$. Notice that for any $\gamma>0$ and any $\tau>0$, we have $|x|^{\gamma}\leq (\gamma\tau)^{\gamma/2}e^{|x|^2/\tau}$, which allows us to show that for any multi-index $m\in\mathbb{N}^d$ and any integer $k\geq 0$, we have two constants $c_1$ and $c_2$, both positive such that 
\[
|\partial^m_x\partial^k_\tau\Psi(\tau,x)|\leq c_1\tau^{-k}(\nu\tau)^{-\frac{|m|}{2}}\Psi(c_2\tau,x).
\]
Now, let us denote by $\co$ the Oseen kernel: the matrix-valued function defined as $\co_{ij}=\delta_{ij}\Psi+R_iR_j[\Psi]$. Here, of course, $i,j=1,2,\dots,d$ with $d\geq2$ always. One can show that $\co(\tau,\lambda)=\mpp[\Psi(\tau,\lambda)\ci]$, where $\ci$ is the $d\times d$ identity matrix and $\mpp$ is, of course, the Leray projection with respect to the variable $\lambda$ as in Definition \ref{def:leraymat}. Boundedness of $\co$ and its derivatives in the $L^p$ sense, where $p\in(1,\infty)$, follows from the boundedness of Riesz transforms (classical Calder\'{o}n--Zygmund theory) and estimates on the heat kernel. Furthermore one should not, in theory, expect Gaussian decay bounds on $\co$ analogous to those for the heat kernel due to the nonlocal nature of the Leray projection. In particular, it is well known that $\co$ is not an $L^1$ kernel. Instead, we get algebraic decay estimates, see \eqref{eq:decayosn} below, that allow us to bypass Calder\'{o}n--Zygmund theory in the $p=\infty$ case. Such decay estimates also allow us to avoid using Calder\'{o}n--Zygmund theory and get $L^p$ bounds on spatial derivatives of $\co$ over the entire range $p\in[1,\infty]$. Nonetheless, a subtle and quite useful observation was made in \cite{Lerner2009}: 
\begin{equation}\label{eq:timdervoseenbase}
\partial_\tau\co_{ij}(\tau,x)=\nu\delta_{ij}\Delta\Psi(\tau,x)-\nu\partial_i\partial_j\Psi(\tau,x),\quad \forall i,j\in\{1,\dots,d\}.
\end{equation}
To see this, first observe that
\[
\partial_\tau\co-\nu\Delta\co=\mpp\left(\partial_\tau\Psi\ci-\nu\Delta\Psi\ci\right)=0.
\]
Since $\mpp(\Psi\ci)=\Psi\ci+\nabla(-\Delta)^{-1}\divv(\Psi\ci)$, we have $\partial_\tau\co=\nu\Delta\Psi\ci-\nu\nabla\divv(\Psi\ci)$, and as $\divv(\Psi\ci)=\nabla\Psi$ (recall Definition \ref{def:divv}), we arrive at $\partial_\tau\co=\nu \Delta\Psi\ci-\nu\nabla(\nabla\Psi)$, which is precisely \eqref{eq:timdervoseenbase}. This identity tells us that the moment we take one time derivative of the Oseen kernel, we recover Gaussian bounds on $\partial_\tau \co$ and any subsequent derivative of it in space or time. All of this is summarized in the following proposition: 
\begin{prop}\label{prop:kernelbds}
Let $d\in\mathbb{Z}^+$, let $\nu>0$, $\kappa>0$, and let 
\[
	\Psi(\tau,x):=\frac{1}{(4\pi\nu \tau)^{d/2}}\exp\left(\frac{-|x|^2}{4\nu\tau}\right),\ \cb_\kappa(\tau,x):=\frac{1}{\left(\sqrt{\nu\tau}+|x|\right)^\kappa},\quad \quad (\tau,x)\in(0,\infty)\times\rd.
\]
Let $\co(\tau,x):=\mpp_x(\Psi(\tau,x)\ci)$, where $\ci$ is the $d\times d$ identity matrix and $\mpp_x$ is as defined in Definition \ref{def:leraymat}, be the Oseen kernel. It follows that for every multi-index $m\in\mathbb{N}^d$, there exists a dimensionless constant $C_{d,m}\geq1$ depending only on $d$ and $|m|$ such that 
\begin{equation}\label{eq:decayosn}
|\partial_x^{m}\co (\tau,x)|\leq 	\frac{C_{d,m}}{\left(\sqrt{\nu \tau}+|x|\right)^{d+|m|}}=C_{d,m}\cb_{d+|m|}(\tau,x).
\end{equation}
Consequently, for every $m\in\mathbb{N}^d$ (including 0), every $\alpha\in(0,1]$, and every $\rho\in(0,1]$ there exist  constants $C_{m,\alpha}, C_{m,\rho}\geq 1$ such that for every $x_0,x_1\in\rd$ and any $0<\tau_1\leq \tau_2$:
\begin{align}
	&|\partial^m_x\co(\tau,x_0)-\partial^m_x\co(\tau,x_1)|\leq \frac{C_{m,\alpha}|x_0-x_1|^\alpha}{(\nu\tau)^{\alpha/2}}\left[\cb_{d+|m|}(\tau,x_0)+\cb_{d+|m|}(\tau,x_1)\right],\quad \forall\tau>0,\label{eq:holdxosn}\\
	&|\partial^m_x\co(\tau_2,x)-\partial^m_x\co(\tau_1,x)|\leq \frac{C_{m,\rho}|\tau_2-\tau_1|^\rho}{\tau_1^{\rho}}\cb_{d+|m|}(\tau_1,x),\quad \forall x\in\rd\label{eq:holdtosn}.
\end{align}
Furthermore, for every $k\geq 1$ there are constants $B>1$, $C_{d,m,k}>0$, and $C^{\prime}_{d,m,k}>0$ such that 
\begin{equation}\label{eq:gaussdecayosn}
|\partial^m_x\partial^k_\tau\co(\tau,x)|\leq C_{d,m,k}\tau^{-k}(\nu\tau)^{-\frac{|m|}{2}}\Psi(B\tau,x)\leq C_{d,m,k}'\tau^{-k}\cb_{d+|m|}(\tau,x).
\end{equation}
Consequently, for every $m\in\mathbb{N}^d$ (including 0), $\alpha\in(0,1]$, $\rho\in(0,1]$, and every integer $k\geq1$, there are a dilation $B>1$ and constants $C_{m,\alpha,k}$ and $C_{m,\rho,k}$ (with $d$ fixed) such that for every $x_0,x_1\in\rd$ and any $0<\tau_0\leq \tau_1$:
\begin{align}
	&|\partial^m_x\partial^k_\tau\co(\tau,x_0)-\partial^m_x\partial^k_\tau\co(\tau,x_1)|\leq \frac{C_{m,\alpha,k}|x_0-x_1|^\alpha}{\tau^k(\nu\tau)^{\frac{|m|+\alpha}{2}}}\left[\Psi(B\tau,x_0)+\Psi(B\tau,x_1)\right],\quad \forall\tau>0\label{eq:holdxosn2},\\
	&|\partial^m_x\partial^k_\tau\co(\tau_1,x)-\partial^m_x\partial^k_\tau\co(\tau_0,x)|\leq \frac{C_{m,\rho,k}|\tau_1-\tau_0|^\rho}{\tau_0^\rho }\frac{\cb_{d+|m|}(\tau_0,x)}{\tau_0^{k}},\quad \forall x\in\rd\label{eq:holdtosn2}.
\end{align}
\end{prop}
\begin{rmk}
In fact, one can obtain Gaussian decay, up to possibly different constants and timescales/dilations, in \eqref{eq:holdtosn} and \eqref{eq:holdtosn2}. However for our purposes, expressing those bounds in terms of the polynomially decaying function $\cb$ is more useful.	
\end{rmk}

\begin{proof}
In what follows, given $m\in\mathbb{N}^d$ we let $C_{d,m}$ be a positive, dimensionless constant depending on $d$ and $|m|$ whose value may change from line to line. The dominated convergence theorem together with $\co=\mpp(\Psi\ci)$ tells us $\displaystyle{\lim_{\tau\rightarrow\infty}\co(\tau,x)=0}$, so that from the representation \eqref{eq:timdervoseenbase} we get
\[
\co_{ij}(\tau,x)=-\nu\int_\tau^\infty[\delta_{ij}\Delta\Psi(s,x)-\partial_i\partial_j\Psi(s,x)]ds.
\]
Observe now that for any $a\in\mathbb{R}$ and $x\neq0$ the change of variable $r:=(4\nu s)^{-1}|x|^2$ gives us 
\[
\int_\tau^{\infty}s^{-a}\Psi(s,x)ds=\frac{|x|^{2(1-a)-d}}{\pi^{d/2}(4\nu)^{1-a}}\int_0^{(4\nu\tau)^{-1}|x|^2}r^{\frac{d}{2}+a-2}e^{-r}dr,
\]
provided $a+d/2>1$. Next, recall that for any multi-index $n$, we have $|\partial^{n}_x\Psi(\tau,x)|\leq C_{d,n}(\nu\tau)^{-|n|/2}\Psi(c\tau,x)$, and combining these two facts together we get 
\[
|\partial_x^m\co_{ij}(\tau,x)|\lesssim\nu\int_\tau^{\infty}|\partial^{m}_x D^2\Psi(s,x)|ds\lesssim \nu^{-\frac{|m|}{2}}\int_\tau^{\infty}s^{-\frac{|m|}{2}-1}\Psi(cs,x)ds\lesssim|x|^{-|m|-d}\int_0^{\frac{c|x|^2}{\nu\tau}}e^{-r}r^{\frac{d+|m|}{2}-1}dr.
\]
From here, it is clear that 
\[
|\partial_x^m\co_{ij}(\tau,x)|\leq C_{d,m}|x|^{-d-|m|},\quad |\partial_x^m\co_{ij}(\tau,x)|\leq C_{d,m}|x|^{-d-|m|}\left(\frac{|x|^2}{\nu\tau}\right)^{\frac{d+|m|}{2}}=C_{d,m}(\sqrt{\nu\tau})^{-d-|m|},
\]
hold true for every $(\tau,x)\in\mathbb{R}^+\times\rd$, $x\neq 0$. Now, if $|x|\leq\sqrt{\nu\tau}$, then clearly $|x|+\sqrt{\nu\tau}\leq 2\sqrt{\nu\tau}$, whence 
\[
\frac{C_{d,m}}{\left(|x|+\sqrt{\nu\tau}\right)^{d+|m|}}\geq C_{d,m}(\sqrt{\nu\tau})^{-d-|m|}\geq |\partial_x^m\co_{ij}(\tau,x)|,
\]
while if $\sqrt{\nu\tau}\leq|x|$, then we have $|x|+\sqrt{\nu\tau}\leq 2|x|$, which leads to the same conclusion 
\[
\frac{C_{d,m}}{\left(|x|+\sqrt{\nu\tau}\right)^{d+|m|}}\geq C_{d,m}|x|^{-d-|m|}\geq |\partial_x^m\co_{ij}(\tau,x)|.
\]
In all cases, we see that \eqref{eq:decayosn} holds true on all of $\mathbb{R}^+\times\rd$, $x\neq0$. Continuity gives the bound at $x=0$ as well. Next, observe that utilizing $a=a^{\alpha}a^{1-\alpha}$ together with \eqref{eq:decayosn} and the fundamental theorem of calculus: 
	\begin{align*}
	&|\partial_x^m\co_{ij}(\tau,x_0)-\partial_x^m\co_{ij}(\tau,x_1)|\\
	&\leq C_0|x_0-x_1|^{\alpha}\left[\cb_{d+|m|}(\tau,x_0)+\cb_{d+|m|}(\tau,x_1)\right]^{1-\alpha}\left(\int_0^1\cb_{d+|m|+1}(\tau,sx_0+(1-s)x_1)ds\right)^{\alpha}.
	\end{align*}
	If $2|x_0-x_1|\geq |x_1|+\sqrt{\nu\tau}$ then utilizing \eqref{eq:decayosn} directly we have
	\begin{align*}
	|\partial_x^m\co_{ij}(\tau,x_0)-\partial_x^m\co_{ij}(\tau,x_1)|\leq &C_{d,m}\left[\cb_{d+|m|}(\tau,x_0)+\cb_{d+|m|}(\tau,x_1)\right]\\
	&=C_{d,m}\frac{(\nu\tau)^{\alpha/2}}{(\nu\tau)^{\alpha/2}}\left[\cb_{d+|m|}(\tau,x_0)+\cb_{d+|m|}(\tau,x_1)\right],
	\end{align*}
	from which we get \eqref{eq:holdxosn} upon using $2|x_0-x_1|\geq \sqrt{\nu\tau}$. If, on the other hand, $2|x_0-x_1|\leq |x_1|+\sqrt{\nu\tau}$, we have 
	\[
	\sqrt{\nu\tau}+|sx_0+(1-s)x_1|\geq\frac{1}{2}|x_1|+\frac{1}{2}\sqrt{\nu\tau}\implies \cb_{d+|m|+1}(\tau,sx_0+(1-s)x_1) \leq C_{d,m}\cb_{d+|m|+1}(\tau,x_1),
	\]
	whence utilizing $\cb_{\kappa+1}(\tau,\lambda)\leq (\nu\tau)^{-1/2}\cb_{\kappa}(\tau,\lambda)$ together with Young's inequality we get 
	\begin{align*}
	|\partial_x^m\co_{ij}(\tau,x_0)-\partial_x^m\co_{ij}(\tau,x_1)|&\leq C_{d,m}\frac{|x_0-x_1|^{\alpha}}{(\nu\tau)^{\alpha/2}}\left[\cb_{d+|m|}(\tau,x_0)+\cb_{d+|m|}(\tau,x_1)\right]^{1-\alpha}\cb_{d+|m|}^{\alpha}(\tau,x_1)\\
	&\leq C_{d,m}\frac{|x_0-x_1|^{\alpha}}{(\nu\tau)^{\alpha/2}}\left[\cb_{d+|m|}^{1-\alpha}(\tau,x_0)\cb_{d+|m|}^{\alpha}(\tau,x_1)+\cb_{d+|m|}(\tau,x_1)\right]\\
	&\leq C_{d,m}\frac{|x_0-x_1|^{\alpha}}{(\nu\tau)^{\alpha/2}}\left[\cb_{d+|m|}(\tau,x_0)+\cb_{d+|m|}(\tau,x_1)\right],
	\end{align*}
	giving us precisely \eqref{eq:holdxosn} whenever $2|x_0-x_1|\leq |x_1|+\sqrt{\nu\tau}$. The first inequality in \eqref{eq:gaussdecayosn} follows from \eqref{eq:timdervoseenbase} and straightforward bounds on the heat kernel, while the second inequality follows from the observation that for any $\eta>0$, we have a positive constant $C_\eta>0$ such that $(1+|\lambda|)^\eta e^{-\lambda^2/4}\leq C_\eta$ for any $\lambda\in\mathbb{R}$. As for the H\"older in time estimate \eqref{eq:holdtosn}, we proceed analogously: notice that for any $0<\tau_1<\tau_2$ and $\rho\in(0,1]$, 
	\[
	|\partial_x^m\co_{ij}(\tau_2,\lambda)-\partial_x^m\co_{ij}(\tau_1,\lambda)|\leq \left(\int_{\tau_1}^{\tau_2}|\partial_s\partial_x^m\co_{ij}(s,\lambda)|ds\right)^{\rho}\left(|\partial_x^m\co_{ij}(\tau_1,\lambda)|+|\partial_x^m\co_{ij}(\tau_2,\lambda)|\right)^{1-\rho}.
	\]
	Note that even though a time derivative of the Oseen kernel obeys Gaussian bounds, for our purposes it is more convenient to use the polynomial bounds. Recalling $\partial_s\co_{ij}=\nu\Delta\co_{ij}$ and utilizing \eqref{eq:decayosn} we see $|\partial_s\partial_x^m\co_{ij}(s,\lambda)|\leq C_m\nu \cb_{d+|m|+2}(s,\lambda)$. Since $0<\tau_1\leq s\leq \tau_2$, we get $\cb_{d+|m|+2}(s,\lambda)\leq (\nu\tau_1)^{-1}\cb_{d+|m|}(\tau_1,\lambda)$, leading to \eqref{eq:holdtosn}. The H\"older bounds \eqref{eq:holdxosn2}-\eqref{eq:holdtosn2} follow by analogous arguments, except we use the Gaussian bound \eqref{eq:gaussdecayosn} when bounding the integrands. 
\end{proof}
Recall that the heat kernel satisfies the following self-generating (semigroup) property: for every $0\leq s<r<t\leq T$ and every $x,y\in\rd$ we have 
	\[
		\Psi(t-s,x-y)=\intrd \Psi(t-r,x-\sigma)\Psi(r-s,\sigma-y)d\sigma.
	\]
	The Oseen kernel obviously satisfies the same property. However, unlike the heat kernel, the Oseen kernel does not have a fixed sign. For our purposes, we need an analogous estimate for the convolution of derivatives of Oseen kernel against each other. This is where the following Lemma taken from \cite[Appendix K]{Grafakos2008} comes in:
	\begin{lem}\label{lem:convbd}
Let $p_1,p_2>d$, $a,b>0$, and $z_0,z_1\in\rd$. It follows that
\[
\int_{\rd}\frac{a^{d}}{\left(a|y-z_0|+1\right)^{p_1}}\frac{b^{ d}}{\left(b|y-z_1|+1\right)^{p_2}}dy\leq \frac{C_0 \min\{a^d,b^d\}}{(\min\{a,b\}|z_0-z_1|+1)^{\min\{p_1,p_2\}}},
\]
where $C_0>0$ is a constant depending only on $d$, $p_1$, and $p_2$.
\end{lem}
To conclude this section, we present a more elaborate version of the main Theorem \ref{thm:statementmainthm}:
\begin{thm}\label{thm:mainTHM}
	Let $d\geq 2$ be an integer, let $\nu>0$ and $T>0$ be given, let $p,q\in[1,\infty]$ be chosen such that 
	\[
		\gamma:=\frac{1}{2}-\left(\frac{1}{p}+\frac{d}{2q}\right)>0, 
	\]
	and let $\bb:[0,T]\times\rd\rightarrow\rd$ be a given divergence-free vector field that belongs to $L_t^pL_x^q$. Then there exists a dimensionless constant $C_0\geq1$ depending only on $d,p,q$ but is independent of $\bb$, $\nu$, and $T$,  and there exists a matrix-valued function $\cm=\cm(t,x;s,y)$ taking the form $\cm(t,x;s,y)=\Psi(t-s,x-y)\ci+\cv(t,x;s,y)$ such that if  
	\[
	C_{\nu,\bb}:=\|\bb\|_{L_t^pL_x^q}\nu^{-\left(\frac{d}{2q}+\frac{1}{2}\right)}, \quad \ce_\kappa(\tau,\mu):=\frac{C_0\exp\left(C_0C_{\nu,\bb}^{1/\gamma}\tau\right) }{\left(\sqrt{\nu\tau}+|\mu|\right)^\kappa},\ (\tau,\mu)\in(0,\infty)\times\rd,\ \kappa>0,
	\]
	then for every $0\leq s<t\leq T$ and every $x,y\in \rd$ we have 
	\begin{align}
	&|\cm(t,x;s,y)|\leq \sqrt{\nu(t-s)}\ce_{d+1}(t-s,x-y)\leq \ce_d(t-s,x-y),\label{eq:maincmbd}\\
	&|D_x\cm(t,x;s,y)|+|D_y\cm(t,x;s,y)|\leq \ce_{d+1}(t-s,x-y),\label{eq:maingradcmbd}
	\end{align}
	and for every $\alpha\in[0,2\gamma)$ there exists a dimensionless $C_\alpha>0$ (independent of $\bb$, $\nu$, $s$, $t$, $T$), blowing up as $\alpha\rightarrow (2\gamma)^{-}$, such that for every $x_0,x_1,y\in\rd$,
	\begin{align}
	&|D_x\cm(t,x_0;s,y)-D_x\cm(t,x_1;s,y)|+|D_y\cm(t,x_0;s,y)-D_y\cm(t,x_1;s,y)|\nonumber \\
	&\quad \quad \leq \frac{C_\alpha|x_0-x_1|^\alpha}{(\nu(t-s))^{\alpha/2}}\left[\ce_{d+1}(t-s,x_0-y)+\ce_{d+1}(t-s,x_1-y)\right],\label{eq:mainholdgradxcmbd}
	\end{align}
	and analogously for every $y_0,y_1,x\in\rd$
	\begin{align}
	&|D_x\cm(t,x;s,y_0)-D_x\cm(t,x;s,y_1)|+|D_y\cm(t,x;s,y_0)-D_y\cm(t,x;s,y_1)|\nonumber \\
	&\quad \quad\leq  \frac{C_\alpha |y_0-y_1|^\alpha}{(\nu(t-s))^{\alpha/2}}\left[\ce_{d+1}(t-s,x-y_0)+\ce_{d+1}(t-s,x-y_1)\right].\label{eq:mainholdgradycmbd}
	\end{align} 
	Furthermore, for every $\rho\in(0,\gamma)$ there exists a dimensionless $C_\rho>0$ (independent of $\bb$, $\nu$, $s$, $t$, $T$), blowing up as $\rho\rightarrow (\gamma)^{-}$, such that for every $0\leq s<t_1\leq t_2\leq T$ if we define 
	\[
	\widetilde{\ce}_\kappa(\tau,\mu):=\frac{C_0\exp\left(C_0C_{\nu,\bb}^{1/\gamma}(t_2-s)\right) }{\left(\sqrt{\nu\tau}+|\mu|\right)^\kappa},\ (\tau,\mu)\in(0,\infty)\times\rd,\ \kappa>0,
	\]
	then we have 
	\begin{align}
	&|\cm(t_2,x;s,y)-\cm(t_1,x;s,y)|\leq \frac{C_\rho(t_2-t_1)^\rho }{(t_1-s)^\rho } \left[\widetilde{\ce}_{d}(t_1-s,x-y)+\sqrt{\nu(t_2-s)}\widetilde{\ce}_{d+1}(t_1-s,x-y)\right],\label{eq:mainholdtcmbd}\\
	&|D_x\cm(t_2,x;s,y)-D_x\cm(t_1,x;s,y)|\leq  \frac{C_\rho(t_2-t_1)^\rho }{(t_1-s)^\rho }\widetilde{\ce}_{d+1}(t_1-s,x-y)\label{eq:mainholdgradtcmbd}.
	\end{align}
	Moreover, if $p'\in(1,p)$ and $q'\in(1,q)$ are chosen such that 
	\[
		\gamma':=1-\frac{1}{p'}+\frac{d}{2}\left(1-\frac{1}{q'}\right)<\gamma,
	\]
	then $\partial_t\cv(\cdot,\cdot;s,y),D^2_x\cv(\cdot,\cdot;s,y)\in L_t^{p'}L_x^{q'}((s,T]\times\rd)$ for every fixed $(s,y)\in[0,T)\times\rd$, and for almost every $(t,x)\in(s,T]\times\rd$, $\cm(\cdot,\cdot;s,y)$ solves 
	\begin{equation}\label{eq:FPDE}
	\begin{cases}
		\partial_t\cm(t,x;s,y)-\nu\Delta_x\cm(t,x;s,y)+\mpp^*_x[(\bb(t,x)\cdot\nabla_x)\cm^*(t,x;s,y)]=0,\\
	\lim_{t\rightarrow s^+}\cm(t,x;s,y)=\delta(x-y)\ci,
	\end{cases}
	\end{equation}	
	where $*$ denotes the transpose and $\mpp$ is the Leray projection extended to matrices according to Definition \ref{def:leraymat}. Analogously, for every fixed $(t,x)\in(0,T]\times\rd$, $\partial_s\cv(t,x;\cdot,\cdot)$, $D^2_y\cv(t,x;\cdot,\cdot)\in L_s^{p'}L_y^{q'}([0,t)\times\rd)$, and for almost every $(s,y)\in[0,t)\times\rd$, $\cm(t,x;\cdot,\cdot)$ solves 
	\begin{equation}\label{eq:BPDE}
	\begin{cases}
	-\partial_s\cm(t,x;s,y)-\nu\Delta_y\cm(t,x;s,y)-\left(\bb(s,y)\cdot\nabla_y\right)\mpp_y\cm(t,x;s,y)=0,\\
	\lim_{s\rightarrow t^{-}}\cm(t,x;s,y)=\delta(x-y)\ci,
	\end{cases}
	\end{equation}
	and we have the following self-generating (semigroup) property: for every $0\leq s<r<t\leq T$ and every $x,y\in\rd$ we have 
	\begin{equation}\label{eq:semigroup}
		\cm(t,x;s,y)=\intrd \cm(t,x;r,\sigma)\cm(r,\sigma;s,y)d\sigma.
	\end{equation}
	Consequently, given $\bu_0:\rd\rightarrow\rd$ and $\bff:[0,T]\times\rd\rightarrow\rd$, the vector field
	\begin{equation}\label{eq:defustatement}
	\bu(t,x):=\intrd\cm(t,x;0,y)\bu_0(y)dy+\int_0^t\intrd \cm(t,x;s,y)\mpp_y[\bff(s,y)]dyds
	\end{equation}
	and the scalar $p$ defined as the solution to
	\begin{equation}\label{eq:defpmainthm}
	-\Delta p(t,x)=\nabla\cdot((\bb(t,x)\cdot\nabla)\bu(t,x))-\nabla\cdot\bff(t,x),
	\end{equation}
	given by convolution against the Newtonian kernel, solve 
	\begin{align}
	&\partial_t\bu(t,x)-\nu\Delta\bu(t,x)+(\bb(t,x)\cdot\nabla)\bu(t,x)+\nabla p(t,x)=\bff(t,x),\label{eq:pdemainthm}\\
	&\lim_{t\rightarrow 0^+}\bu(t,x)=\bu_0(x)\label{eq:icdatamainthm}.
	\end{align}	
	provided the data $\bu_0$ and $\bff$ are smooth enough. 
\end{thm}
\begin{rmk}
Actually, we have $\cm(t,x;s,y)=\Psi(t-s,x-y)\ci+\cv(t,x;s,y)$ where $\cv$ is the matrix from Theorem \ref{thm:exisIE}. In particular, we have H\"older estimates in the $s$ time variable analogous to \eqref{eq:mainholdtcmbd}-\eqref{eq:mainholdgradtcmbd}, and if $\bb$ satisfies a H\"older estimate in the spatial variable in the spirit of \eqref{eq:extraregb}, then $D^2_x\cv$ and $D^2_y\cv$ are H\"older continuous in the sense of \eqref{eq:main2ndDhold}. H\"older continuity in the spatial variables of $\partial_t\cv$ and $\partial_s\cv$ is a little more delicate, as $\partial_t\cv$ involves the matrix $\mpp_x^*[(\bb(t,x)\cdot\nabla _x)\cm^*(t,x;s,y)]$. In particular, the estimate for the H\"older norm of $\partial_t\cv$ in the $x$ variable would involve the running H\"older norm of $\bb$, as opposed to \eqref{eq:main2ndDhold}.
\end{rmk}
\begin{rmk}\label{rmk:rmk1}
The existence of such a fundamental solution allows us to construct solutions to \eqref{eq:defpmainthm} and \eqref{eq:pdemainthm} under very low regularity assumptions on the data: we have $\cm=\Psi\ci+\cv$, where the potential $\cv$ constructed in Theorem \ref{thm:exisIE} below has H\"older-continuous derivatives in both spatial variables, is H\"older continuous in both temporal variables (with bounds on H\"older norms that decay), and is bounded from above by $|\cv(t,x;s,y)|\lesssim  C_{\nu,\bb}(t-s)^\gamma\sqrt{\nu(t-s)}\cb_{d+1}(t-s,x-y)$, with an implicit constant that grows exponentially with $(t-s)C_{\nu,\bb}^{1/\gamma}$. Thus, one merely needs to assume sufficient regularity to make sense of the integrals in \eqref{eq:defustatement} and assume $\bff$ has enough regularity to conclude 
\[
\lim_{s\rightarrow t^-}\intrd \Psi(t-s,x-y)\mpp_y[\bff(s,y)]dy=\mpp_x[\bff(t,x)],\quad \lim_{s\rightarrow t^-}\intrd \cv(t,x;s,y)\mpp_y[\bff(s,y)]dy=0.
\]
For example, smooth compactly supported data will do. As for \eqref{eq:icdatamainthm} and issues involving uniqueness,  we keep them ambiguous on purpose: the reader may treat uniqueness and convergence to the data as one does for the heat equation. We have 
	\[
	\|\cv(t,\cdot;s,\cdot)\|_{L^{\infty}_yL_x^{p^*}}+\|\cv(t,\cdot;s,\cdot)\|_{L^{\infty}_xL_y^{p^*}}\lesssim (t-s)^{\gamma-\frac{d}{2}\left(1-\frac{1}{p^*}\right)},
	\]
	so for example if $\bu_0\in L^{q_0}$ where $\gamma>d/(2q_0)$ then we get \eqref{eq:icdatamainthm}, understood as a limit in the $L^{q_0}$ norm, provided $q_0\in(d,\infty)$. We leave applications and such intricate details to the reader, as our main focus here is not to prove the most general result/statement. Our main purpose is to introduce the main ideas used in constructing the fundamental solution, derive its properties, and obtain optimal bounds analogous to those for the Oseen kernel.
	\end{rmk}
	\begin{rmk}\label{rmk:rmk2}
	More generally speaking, given two matrices $\cu_0:\rd\rightarrow\mathbb{R}^{d\times d}$ and $\cf:[0,T]\times\rd\rightarrow \mathbb{R}^{d\times d}$, the matrices $\cu:[s,T]\times\rd\rightarrow\mathbb{R}^{d\times d}$ and $\cw:[0,t)\times\rd\rightarrow\mathbb{R}^{d\times d}$ defined by
	\begin{align}	
	&\cu(t,x):=\intrd \cm(t,x;s,\sigma)\cu_0(\sigma)d\sigma+\int_s^t\intrd \cm(t,x;r,\sigma)\cf(r,\sigma)d\sigma dr,\label{eq:matrixusol}\\
	&\cw(s,y):=\intrd \cu_0(\sigma)\cm(t,\sigma;s,y)d\sigma+\int_s^t\intrd \cf(r,\sigma)\cm(r,\sigma;s,y)d\sigma dr\label{eq:matrixwsol},
	\end{align}
	solve
	\begin{align}
		&\partial_t\cu(t,x)-\nu\Delta \cu(t,x)+\mpp^*\left[(\bb(t,x)\cdot\nabla) \cu^*(t,x)\right]=\cf(t,x),\quad (t,x)\in(s,T]\times\rd,\label{eq:pdeusol}\\
		&\lim_{t\rightarrow s^+}\cu(t,x)=\cu_0(x)\label{eq:ICusol},
	\end{align}
	and 
	\begin{align}
		&-\partial_s\cw(s,y)-\nu\Delta \cw(s,y)-(\bb(s,y)\cdot\nabla) \mpp \cw(s,y)=\cf(s,y),\quad (s,y)\in[0,t)\times\rd,\label{eq:pdewsol}\\
		&\lim_{s\rightarrow t^-}\cw(s,y)=\cu_0(y)\label{eq:ICwsol},
	\end{align}
	respectively. This will be discussed as part of the proof of Theorem \ref{thm:mainTHM}. 	
\end{rmk}
\begin{rmk}
In fact, it is also possible to prove that $|D_y\cm(t_2,x;s,y)-D_y\cm(t_1,x;s,y)|$ obeys \eqref{eq:mainholdgradtcmbd}.	
\end{rmk}

\section{Proofs of main results}\label{sec:mainsec}
\subsection{Proof of Theorem \ref{thm:mainTHM}}
\textbf{\underline{Step 1 (Controlling the Neumann series):}} Our goal is to seek a matrix-valued function $\cm=\cm(t,x;s,y)$ associated with the nonlocal linear parabolic operator $\ml_{t,x}:=\partial_t-\nu\Delta_x+\mpp_x^*[(\bb(t,x)\cdot\nabla_x)^*]$, in the sense that for fixed $(s,y)\in[0,T)\times\rd$, we have 
\begin{align*}
	&\partial_t\cm(t,x;s,y)-\nu\Delta_x\cm(t,x;s,y)+\mpp_x^*[(\bb(t,x)\cdot\nabla_x)\cm^*(t,x;s,y)]=0,\quad (t,x)\in(s,T]\times\rd\\
	&\lim_{t\rightarrow s^+}\cm(t,x;s,y)=\delta(x-y)\ci.
\end{align*}
Using the integration-by-parts identity \eqref{eq:leraymatrixibp}, it is not too difficult to see that the adjoint operator is $\mathbb{A}_{s,y}:=-\partial_s-\nu\Delta_y -(\bb(s,y)\cdot\nabla_y)\mpp_y$, so that we expect for fixed $(t,x)\in(0,T]\times\rd$,  
\begin{align*}
	&-\partial_s\cm(t,x;s,y)-\nu\Delta_y\cm(t,x;s,y)-(\bb(s,y)\cdot\nabla_y)\mpp_y\cm(t,x;s,y)=0,\quad (s,y)\in[0,t)\times\rd\\
	&\lim_{s\rightarrow t^-}\cm(t,x;s,y)=\delta(x-y)\ci.
\end{align*}
As was demonstrated in \S\ref{sec:background}, we construct a solution by solving an integral equation that is derived from Duhamel's principle: setting $\ck_0(t,x;r,\sigma):=(\bb(r,\sigma)\cdot\nabla_\sigma)\co(t-r,x-\sigma)$, we see that $\cm$ solves $\ml_{t,x}\cm(\cdot,\cdot;s,y)=0$ with $\cm(s^+,x;s,y)=\delta(x-y)\ci$ if and only if it solves
\begin{equation}\label{eq:IEeqheur2}
\cm(t,x;s,y)=\Psi(t-s,x-y)\ci+\int_s^t\intrd \ck_0(t,x;r,\sigma)\cm(r,\sigma;s,y)d\sigma dr. 
\end{equation}
Thus, the first step is to show the existence of a solution to this Volterra integral equation of the second kind. This will be done by utilizing the classical Dirichlet transformation technique and a Neumann series: plugging the solution into itself iteratively leads to the representation:
\[
\cm(t,x;s,y)=\Psi(t-s,x-y)\ci+\sum_{n=0}^{\infty}\int_s^t\intrd \ck_n(t,x;r,\sigma)\Psi(r-s,\sigma-y) d\sigma dr,
\]
	where
	\begin{equation}\label{eq:defckmheur2}
	\ck_{n+1}(t,x;r,\sigma):=\int_r^t\intrd \ck_0(t,x;\tau,\mu)\ck_{n}(\tau,\mu;r,\sigma)d\mu d\tau,\quad n=0,1,\dots.
	\end{equation}
	To show convergence of the series, we need to bound the iterated kernels. Notice that $\ck_0$ behaves like a derivative of the Oseen kernel, which in turn behaves like 
	\[
	\cb_{d+1}(\tau,\lambda)=\frac{1}{(|\lambda|+\sqrt{\nu\tau})^{d+1}}
	\] 
	as was shown in \eqref{eq:decayosn}. To control $\ck_1$, for example, we quickly see the need to bound the convolution (ignoring $\bb$ for now):
	\[
	\int_r^t\intrd \cb_{d+1}(t-\tau,x-\mu)\cb_{d+1}(\tau-r,\mu-\sigma)d\mu d\tau.
	\]
	Here $\cb_{d+1}$ controls $D_x\co$, which plays the role $\nabla\Psi$ plays when constructing fundamental solutions to the classical drift-diffusion problem, and so if we pretend it is $\nabla \Psi$ for the moment,
	\[
	\intrd |\nabla \Psi(t-\tau,x-\mu)||\nabla\Psi(\tau-r,\mu-\sigma)|d\mu \lesssim \intrd \frac{\Psi(t-\tau,x-\mu)}{\sqrt{\nu(t-\tau)}}\frac{\Psi(\tau-r,\mu-\sigma)}{\sqrt{\nu(\tau-r)}}d\mu=\frac{\Psi(t-r,x-\sigma)}{\sqrt{\nu(t-\tau)}\sqrt{\nu(\tau-r)}},
	\]
	where we suppressed time dilations (for simplicity) and used the semigroup property of the heat kernel. It follows that 
	\[
	\int_r^t\intrd |\nabla \Psi(t-\tau,x-\mu)||\nabla\Psi(\tau-r,\mu-\sigma)|d\mu d\tau\lesssim \frac{1}{\nu}\Psi(t-r,x-\sigma).
	\]
	Notice that by utilizing the semigroup property of the heat kernel, not only did we get decay bounds on the convolution, but also we no longer have to worry about the highly singular behavior of the heat kernel near the endpoints of the time integral: even though the integrands over $\rd$ depend on $\tau$ in a highly singular fashion, the integral itself has singularities that are integrable in $\tau$, the time integration variable. Thus, in order to do something similar for $\cb_{d+1}$ we see the need for $\cb_{d+1}$ to have a property analogous to the semigroup property of the heat kernel; enter Lemma \ref{lem:convbd}. It is, however, easier to iterate directly on $\cb_{d+1}$, as opposed to bounding $\cb_{d+1}(\tau,\lambda)\lesssim (\nu\tau)^{-1/2}\cb_d(\tau,\lambda)$, with the reason being that $\cb_d$ barely fails to be integrable at infinity. Thus, the final bound is expected to decay like $\nu^{-1/2}\sqrt{(t-r)}\cb_{d+1}(t-r,x-\sigma)$. Of course, the order of the singularity is not going to change: $\sqrt{\nu\tau}\cb_{d+1}(\tau,0)=\cb_d(\tau,0)\approx\Psi(\tau,0)$. Taking into account the drift $\bb$, we have
	\[
	|\bb(r,\sigma)|\int_r^t\intrd |\bb(\tau,\mu)|\cb_{d+1}(t-\tau,x-\mu)\cb_{d+1}(\tau-r,\mu-\sigma)d\mu d\tau,
	\]
	and so we have to start with H\"older's inequality before bounding the convolution. Since the convolution will always produce mild, integrable singularities of orders $(t-\tau)^{-1/2-d/2q}$ and $(\tau-r)^{-1/2-d/2q}$ near the respective endpoints of the integral, we need to make sure that $\|\bb(\tau,\cdot)\|_{L^q}$ is actually integrable against those singularities. A straightforward calculation tells us that it is enough for $\bb$ to live in a subcritical $L_t^pL_x^q$ LPS class, where 
	\[
	\gamma:=\frac{1}{2}-\frac{d}{2q}-\frac{1}{p}>0.
	\]
	Finally, observe that (assuming $\bb$ is bounded uniformly) $\ck_0$ behaves like $\cb_{d+1}(t-r,\cdot)$, while the above calculation shows that $\ck_1$ behaves like $\nu^{-1/2}\sqrt{(t-r)}\cb_{d+1}(t-r,\cdot)$. Generally speaking, each iterate increases the power of the factor in front of the profile, simply because it is being integrated in time. More importantly, integrating a power function divides the result by the new power. Repeating this $n$ times results in a coefficient that decays like a factorial, thereby proving convergence of the series. The powers, however, turn out to be multiples of the LPS coefficient $\gamma$. This last procedure is the subject of Lemma \ref{lem:convitbd}, which we now state and prove before constructing $\cm$ and discussing its regularity.

\begin{lem}\label{lem:convitbd}
	Given $\kappa>d\geq 2$ and $\nu>0$, set 
	\[
	\cb_\kappa(t,x):=\frac{1}{\left(\sqrt{\nu t}+|x|\right)^{\kappa}},\quad (t,x)\in\mathbb{R}^+\times\rd.
	\] 
	Let $q\in[1,\infty]$, $p\in(1,\infty]$, and set 
	\[
	\gamma:=\frac{1}{2}-\left(\frac{d}{2q}+\frac{1}{p}\right).
	\]
	Assume that $\xi_0,\xi_1\in\mathbb{R}$ and suppose that $\gamma$, $\xi_0$, $\xi_1$, and $\kappa$ satisfy
	\[
		\gamma+\min\{\xi_0,\xi_1,0\}+\frac{d+1-\kappa}{2}>0,
	\]
	let ${p^*}$ be the H\"older conjugate of $p$, set 
	\[
	\varrho_j:=\gamma+\xi_j+\frac{d+1-\kappa}{2},\quad j\in\{0,1\},
	\]
	and define 
	\begin{equation}\label{eq:defLambda}
		\Lambda(\xi_0,\xi_1,\kappa):=
	\left(\frac{\Gamma(1+\xi_0 {p^*})\Gamma\left({p^*}\varrho_1\right)+\Gamma(1+\xi_1 {p^*})\Gamma\left({p^*}\varrho_0\right)}{\Gamma\left(1+{p^*}\left(\varrho_0+\xi_1\right)\right)}\right)^{\frac{1}{{p^*}}}
	\end{equation}
	It follows that there exists a dimensionless constant $C\geq 1$ depending only on $d$, $\kappa$, $p$, and $q$, but independent of $\xi_0,\xi_1$ such that for any given $r<t$, any vector field $\bb\in L^p_tL_x^q$, and any given $x,\sigma\in\rd$,
	\begin{align}
	I_{\xi_0,\xi_1,\kappa}(t,x;r,\sigma)&:=\int_r^t(\tau-r)^{\xi_0}(t-\tau)^{\xi_1}\intrd |\bb(\tau,\mu)|\cb_{\kappa}(t-\tau,x-\mu)\cb_{\kappa}(\tau-r,\mu-\sigma)d\mu d\tau\label{eq:defconvI}\\
	&\leq C\|\bb\|_{L_t^pL_x^q} \nu^{-\left(\frac{\kappa-d}{2}+\frac{d}{2q}\right)}(t-r)^{\varrho_0+\xi_1}\Lambda(\xi_0,\xi_1,\kappa)\cb_{\kappa}(t-r,x-\sigma)\label{eq:bdconvI}.
	\end{align}
\end{lem}
\begin{rmk}
	Observe that the hypotheses guarantee ${p^*}\xi_j>-1$ for $j=0,1$, so that all arguments of the $\Gamma$ function are positive.
\end{rmk}
\begin{rmk}
One can prove an analogous result if $d=1$. It requires separate estimates that we do not need need here.	
\end{rmk}

\begin{proof}
	In what follows $C\geq 1$ is a positive constant whose value may change from line to line and depends only on $\kappa$, $d$, $p$, and $q$ but is otherwise independent of $\xi_0$, $\xi_1$. First of all, given $\tau\in(r,t)$ if we set $a,b>0$ as
\[
\frac{1}{a}:=\sqrt{\nu(t-\tau)},\quad \frac{1}{b}:=\sqrt{\nu(\tau-r)},\quad \zeta:=\min\{a,b\}
\]
and utilize Lemma \ref{lem:convbd} we have for any $\eta> d$
\[
J_\eta:=\int_{\rd}\cb_{\eta}(t-\tau,x-\mu)\cb_\eta(\tau-r,\mu-\sigma)d\mu\leq \frac{C_0a^{\eta-d}b^{\eta-d}\zeta^{d-\eta}}{\left(\zeta^{-1}+|x-\sigma|\right)^\eta}=C_0\max\{a^{\eta-d},b^{\eta-d}\}\cb_{\eta}\left(\frac{1}{\nu\zeta^2},x-\sigma\right).
\]
Now, $a\leq b$ if and only if $2\tau\leq t+r$, so that whenever $2\tau\leq t+r$ we get 
\[
\cb_{\eta}\left(\frac{1}{\nu\zeta^2},x-\sigma\right)=\cb_{\eta}(t-\tau,x-\sigma)	\leq 2^\eta \cb_{\eta}(t-r,x-\sigma).
\]
Analogously, whenever $2\tau\geq t+r$ we get 
\[
\cb_{\eta}\left(\frac{1}{\nu\zeta^2},x-\sigma\right)=\cb_{\eta}(\tau-r,x-\sigma)	\leq 2^\eta \cb_{\eta}(t-r,x-\sigma)
\]
so we always have $J_\eta\leq C_0\max\{a^{\eta-d},b^{\eta-d}\}\cb_{\eta}(t-r,x-\sigma)$. It follows that
\begin{align}
&J_\eta\leq b^{\eta-d}C\cb_{\eta}(t-r,x-\sigma)=C\left(\nu(\tau-r)\right)^{-\left(\frac{\eta}{2}-\frac{d}{2}\right)}\cb_{\eta}(t-r,x-\sigma),\quad \forall \tau\in\left(r,\frac{t+r}{2}\right]\label{eq:bdconvJ1},\\
&J_\eta\leq a^{\eta-d}C\cb_{\eta}(t-r,x-\sigma)=C\left(\nu(t-\tau)\right)^{-\left(\frac{\eta}{2}-\frac{d}{2}\right)}\cb_{\eta}(t-r,x-\sigma),\quad \forall \tau\in\left(\frac{t+r}{2},t\right).\label{eq:bdconvJ2}
\end{align}
Next, if ${p^*}$ and ${q^*}$ are H\"older conjugates of $p$ and $q$ respectively, we apply H\"older's inequality twice:
\begin{align*}
&I_{\xi_0,\xi_1,\kappa}(t,x;r,\sigma)=\int_r^t(\tau-r)^{\xi_0}(t-\tau)^{\xi_1}\intrd |\bb(\tau,\mu)|\cb_{\kappa}(t-\tau,x-\mu)\cb_{\kappa}(\tau-r,\mu-\sigma)d\mu d\tau\\
&\leq \int_r^t\|\bb(\tau,\cdot)\|_{L^q}(\tau-r)^{\xi_0}(t-\tau)^{\xi_1} J_{\kappa {q^*}}^{1/{q^*}} d\tau\leq \|\bb\|_{L_t^pL_x^q}\left(\int_{r}^t(\tau-r)^{{p^*}\xi_0}(t-\tau)^{{p^*}\xi_1} J_{\kappa {q^*}}^{{p^*}/{q^*}} d\tau\right)^{1/{p^*}}.
\end{align*}
Splitting the domain of time integration and applying the bounds \eqref{eq:bdconvJ1}-\eqref{eq:bdconvJ2} on $J_{\kappa {q^*}}$:
\begin{align*}
&\left(\int_{r}^t(\tau-r)^{{p^*}\xi_0}(t-\tau)^{{p^*}\xi_1} J_{\kappa {q^*}}^{{p^*}/{q^*}} d\tau\right)^{1/{p^*}}\\
&\leq \frac{C\cb_{\kappa}(t-r,x-\sigma)}{\nu^{\left(\frac{\kappa-d}{2}+\frac{d}{2q}\right)}}\left(\int_{r}^{\frac{t+r}{2}}(\tau-r)^{{p^*}\left(\xi_0-\left(\frac{\kappa-d}{2}+\frac{d}{2q}\right)\right)}(t-\tau)^{{p^*}\xi_1}d\tau+\int_{\frac{t+r}{2}}^t(\tau-r)^{{p^*}\xi_0} (t-\tau)^{{p^*}\left(\xi_1-\left(\frac{\kappa-d}{2}+\frac{d}{2q}\right)\right)}d\tau\right)^{1/{p^*}}.
\end{align*}
Notice that since $1/{p^*}+1/p=1$, 
\begin{align*}
&{p^*}\left(\xi_i-\left(\frac{\kappa-d}{2}+\frac{d}{2q}\right)\right)>-1\iff \gamma+\xi_i+\frac{d+1-\kappa}{2}>0,
\end{align*}
By our assumption, both conditions are met, and so the singular integrals converge. Moreover, observe that the following identity is valid for any $\alpha_0,\alpha_1>0$
\[
\int_r^t(\tau-r)^{\alpha_0-1}(t-\tau)^{\alpha_1-1}d\tau=\frac{\Gamma(\alpha_0)\Gamma(\alpha_1)}{\Gamma(\alpha_0+\alpha_1)}(t-r)^{\alpha_0+\alpha_1-1},
\]
where $\Gamma$ is the special function, so that since the hypotheses imply ${p^*}\xi_1>-1$ we have:
\[
\int_{r}^{\frac{t+r}{2}}(\tau-r)^{{p^*}\left(\xi_0-\left(\frac{\kappa-d}{2}+\frac{d}{2q}\right)\right)}(t-\tau)^{{p^*}\xi_1}d\tau\leq \frac{(t-r)^{{p^*}\left(\gamma+\xi_0+\xi_1+\frac{d+1-\kappa}{2}\right)}\Gamma(1+\xi_1 {p^*})\Gamma\left({p^*}\left(\gamma+\xi_0+\frac{d+1-\kappa}{2}\right)\right)}{\Gamma\left(1+{p^*}\left(\gamma+\xi_0+\xi_1+\frac{d+1-\kappa}{2}\right)\right)}.
\]
Analogously, since the hypotheses imply ${p^*}\xi_0>-1$, we have 
\[
\int_{\frac{t+r}{2}}^{t}(\tau-r)^{{p^*}\xi_0} (t-\tau)^{{p^*}\left(\xi_1-\left(\frac{\kappa-d}{2}+\frac{d}{2q}\right)\right)}d\tau\leq \frac{(t-r)^{{p^*}\left(\gamma+\xi_0+\xi_1+\frac{d+1-\kappa}{2}\right)}\Gamma(1+\xi_0 {p^*})\Gamma\left({p^*}\left(\gamma+\xi_1+\frac{d+1-\kappa}{2}\right)\right)}{\Gamma\left(1+{p^*}\left(\gamma+\xi_0+\xi_1+\frac{d+1-\kappa}{2}\right)\right)}.
\]
Putting all this together allows us to conclude. 
\end{proof}
\textbf{\underline{Step 2 (Higher regularity):}} Applying Lemma \ref{lem:convitbd} to the iterated kernels \eqref{eq:defckmheur2} together with an inductive argument shows convergence of the series and proves existence of a solution to the integral equation. This will be done rigorously in Theorem \ref{thm:exisIE} below. The next step is to upgrade the regularity of the solution to the integral equation \eqref{eq:IEeqheur2}. Notice that since $\ck_0(t,x;r,\sigma)=(\bb(r,\sigma)\cdot\nabla_\sigma)\co(t-r,x-\sigma)$, differentiating \eqref{eq:IEeqheur2} with respect to $x$ would introduce a non-integrable singularity (two derivatives of $\co$). One could potentially appeal to parabolic Calder\'{o}n--Zygmund theory \cite{FR1966,Jones1964} and/or maximal heat regularity \cite{LSUbook1968} to show that a derivative in $x$ lies in some $L^{p'}_tL_x^{q'}$ space, but we can do better (without requiring more regularity from $\bb$). Assuming for the moment that $\cm$ is differentiable in $x$, we may integrate \eqref{eq:IEeqheur2} by parts and set $\cj(r,\sigma;s,y):=(\bb(r,\sigma)\cdot\nabla_\sigma) \cm(r,\sigma;s,y)$ to get 
\begin{equation}\label{eq:IBPIEeq}
\cm(t,x;s,y):=\Psi(t-s,x-y)\ci-\int_s^t\intrd \co(t-r,x-\sigma)\cj(r,\sigma;s,y)d\sigma dr.
\end{equation}
Applying the transport operator to the above integral equation while setting $\crr_0(t,x;r,\sigma)=-(\bb(t,x)\cdot\nabla_x)\co(t-r,x-\sigma)$ we see that $\cj$ solves the integral equation
\[
\cj(t,x;s,y):=(\bb(t,x)\cdot\nabla_x)\Psi(t-s,x-y)\ci+\int_s^t\intrd\crr_0(t,x;r,\sigma)\cj(r,\sigma;s,y)d\sigma dr.
\]
The kernel $\crr_0$ is very similar to $\ck_0$. The only difference is that the drift term is evaluated dynamically at $(t,x)$ as opposed to being frozen at $(r,\sigma)$. Nonetheless, the same strategy applies and we can show that $\cj$ obeys a bound of the type $|\bb(t,x)|\cb_{d+1}(t-s,x-y)$. This now allows us to differentiate \eqref{eq:IBPIEeq} and control $D_x\cm$ together with a small enough H\"older norm of it. We can then use those bounds together with H\"older in time estimates on $\co$ to get H\"older in time estimates on $\cm$ and $D_x\cm$, and since the drift coefficient is ``frozen'' in $\ck_0$, we do not need to make any H\"older assumption on the drift, neither in space, nor in time. Finally, observe that if we differentiate \eqref{eq:IBPIEeq} twice in $x$, there is no avoiding having to deal with the highly singular $D^2_x\co$. Labelling the volume potential in \eqref{eq:IBPIEeq} as $\cv$, parabolic Calder\'{o}n--Zygmund theory \cite{FR1966,Jones1964} and/or maximal heat regularity \cite{LSUbook1968, Krylov2001} allow us to show that $D^2_x\cv$ is in some $L_t^{p'}L_x^{q'}$ space. If we want decay or pointwise estimates, we would need to make H\"older assumptions on the drift, as is usually done in classical parabolic regularity. A similar strategy is used to construct a solution to the integral equation associated with the adjoint operator $\mathbb{A}_{s,y}:=-\partial_s-\nu\Delta_y-(\bb(s,y)\cdot\nabla_y)\mpp_y$, except now the roles of the variables $(t,x)$ and $(s,y)$ are interchanged. All this is made rigorous in the following Theorem:

\begin{thm}\label{thm:exisIE}
	Let $d\geq 2$ be an integer, let $\nu>0$ and $\kappa>0$ be given, and for $(\tau,\eta)\in(0,\infty)\times\rd$, let
	\begin{equation}
	\Psi(\tau,\eta):=\frac{\exp
	\left(-\frac{|\eta|^2}{4\nu\tau}\right)}{(4\pi\nu\tau)^{d/2}},\quad \cb_{\kappa}(\tau,\eta):=\frac{1}{\left(\sqrt{\nu\tau}+|\eta|\right)^{\kappa}}.	
	\end{equation}
Let $p,q\in[1,\infty]$ be chosen such that 
	\[
		\gamma:=\frac{1}{2}-\left(\frac{1}{p}+\frac{d}{2q}\right)>0, 
	\]
	let $T>0$, and let $\bb:[0,T]\times\rd\rightarrow\rd$ be a given divergence-free vector field that belongs to $L_t^pL_x^q((0,T)\times\rd)$.  Let $\co$ be the Oseen kernel, $\co:=\mpp[\Psi\ci]$. Let $0\leq r<t\leq T$, and let $\ck_0$ be the kernel:
	\begin{equation}\label{eq:ck0}
		\ck_0(t,x;r,\sigma):=(\bb(r,\sigma)\cdot\nabla_\sigma) \co(t-r,x-\sigma),\quad 0\leq r<t\leq T,\ (x,\sigma)\in\rd\times\rd.
	\end{equation}
	It follows that for each fixed $(s,y)\in[0,T)\times\rd$ there exists a matrix-valued function $\cm=\cm(\cdot,\cdot;s,y):(s,T]\times\rd\rightarrow\mathbb{R}^{d\times d}$ that solves 
	\begin{equation}\label{eq:IEeq}
	\cm(t,x;s,y)=\Psi(t-s,x-y)\ci+\int_s^t\intrd\ck_0(t,x;r,\sigma)\cm(r,\sigma;s,y)d\sigma dr,
	\end{equation}
	and a sequence of absolute (dimensionless) constants $\{a_n\}$, depending only on $d$, $\gamma$, and $p$, that decay like $A^{n}(n!)^{-\gamma}$ for some $A\geq1$ such that if we set 
	\begin{equation}\label{eq:defK}
	C_{\nu,\bb}:=\|\bb\|_{L_t^pL_x^q}\nu^{-\left(\frac{d}{2q}+\frac{1}{2}\right)},\quad K(\tau):=\sum_{n=0}^{\infty}a_n(C_{\nu,\bb}\tau^\gamma)^{n},
	\end{equation}
	and 
	\begin{equation}\label{eq:defQ}
	\cv(t,x;s,y):=\int_s^t\intrd\ck_0(t,x;r,\sigma)\cm(r,\sigma;s,y)d\sigma dr,
	\end{equation}
	we have for every $0\leq s<t\leq T$ and every $x,y\in\rd$:
	\begin{align}
	&|\cv(t,x;s,y)|\leq  C_{\nu,\bb}(t-s)^\gamma K(t-s)\sqrt{\nu(t-s)}\cb_{d+1}(t-s,x-y),\label{eq:mainQbd}\\
	&|D_x\cv(t,x;s,y)|\leq C_{\nu,\bb}(t-s)^{\gamma}K(t-s)\cb_{d+1}(t-s,x-y),\label{eq:maingradQbd}
	\end{align}
	where $D_x$ denotes a first-order derivative in the $x$ variable. Furthermore, for every $\alpha\in[0,2\gamma)$ and every $\rho\in(0,\gamma)$ we may find constants $C_\alpha,C_\rho\geq 1$, blowing up as $\alpha\rightarrow (2\gamma)^{-}$ and $\rho\rightarrow \gamma^-$, respectively, such that for every $x,x_0,x_1,y,y_0\in\rd$, $0\leq s<t\leq T$, and every $0\leq s<t_1\leq t_2\leq T$ we have 
	\begin{align}
	&|D_x\cv(t,x_0;s,y)-D_x\cv(t,x_1;s,y)| \nonumber\\
	&\quad \leq \frac{C_{\alpha}|x_0-x_1|^\alpha}{(\nu(t-s))^{\alpha/2}}C_{\nu,\bb} (t-s)^{\gamma}K(t-s)\left[\cb_{d+1}(t-s,x_0-y)+\cb_{d+1}(t-s,x_1-y)\right],\label{eq:maingradQholdxbd}\\
	&|D_x\cv(t,x;s,y)-D_x\cv(t,x;s,y_0)| \nonumber\\
		&\quad \leq \frac{C_{\alpha}|y-y_0|^\alpha}{(\nu(t-s))^{\alpha/2}}C_{\nu,\bb} (t-s)^{\gamma}K(t-s)\left[\cb_{d+1}(t-s,x-y)+\cb_{d+1}(t-s,x-y_0)\right],\label{eq:maingradQholdybd}\\
	&|D_x\cv(t_2,x;s,y)-D_x\cv(t_1,x;s,y)|\leq  C_\rho C_{\nu,\bb}(t_2-s)^{\gamma}\left(\frac{t_2-t_1}{t_2-s}\right)^{\rho}K(t_2-s)\cb_{d+1}(t_1-s,x-y)\label{eq:maingradQholdtbd}\\
	&|\cv(t_2,x;s,y)-\cv(t_1,x;s,y)|\nonumber \\
	&\quad \leq C_\rho C_{\nu,\bb}(t_2-s)^{\gamma}\left(\frac{t_2-t_1}{t_2-s}\right)^{\rho}K(t_2-s)\sqrt{\nu(t_2-s)}\cb_{d+1}(t_1-s,x-y)\label{eq:mainQholdtbd}.
	\end{align}
	Moreover, the singular volume potentials 
	\begin{align*}
	&\cd_\cm(t,x;s,y):=	\int_{s}^{t}\intrd \partial_i\partial_j\co(t-r,x-\sigma)(\bb(r,\sigma)\cdot\nabla_\sigma)\cm(r,\sigma;s,y)d\sigma dr,\\
	&\ct_\cm(t,x;s,y):= \int_{s}^{t}\intrd \partial_t\co(t-r,x-\sigma)(\bb(r,\sigma)\cdot\nabla_\sigma)\cm(r,\sigma;s,y)d\sigma dr,
	\end{align*}
	are well defined almost everywhere, and for any $p'\in(1,p)$ and any $q'\in(1,q)$ satisfying 
	\[
	\gamma':=1-\frac{1}{p'}+\frac{d}{2}\left(1-\frac{1}{q'}\right)<\gamma,
	\]
	we have 
	\begin{equation}\label{eq:weakbdsingpot}
		\|\ct_\cm(\cdot,\cdot;s,y)\|_{L_t^{p'}L_x^{q'}}+\nu\|\cd_\cm(\cdot,\cdot;s,y)\|_{L_t^{p'}L_x^{q'}}\leq \frac{C_{p',q'}\nu^{\frac{1}{p}-\frac{1}{p'}}}{(\gamma-\gamma')} K(t-s)\|\bb\|_{L_t^pL_x^q}(\nu(t-s))^{\gamma-\gamma'},
	\end{equation}
	where the time interval on the left-hand side is $(s,t)$. If we further assume the existence of a $p_0>4$, an $\alpha\in(0,1)$, and a $p_\alpha>2/\alpha$ such that $\bb\in X_\alpha$ where $X_\alpha:=L_t^{p_0}L_x^{\infty}\cap L_t^{p_\alpha}\dot{C}_x^{0,\alpha}$ with norm
	\begin{equation}\label{eq:extraregb}
	\|\bb\|_{X_\alpha}:=\|\bb\|_{L_t^{p_0}L_x^\infty}+\nu^{\frac{\alpha}{2}} T^{\frac{\alpha}{2}-\frac{1}{p_\alpha}+\frac{1}{p_0}}\|\bb\|_{L_t^{p_\alpha}\dot{C}_x^{0,\alpha}},
	\end{equation}
	then after redefining $K$ (and the sequence $\{a_n\}$) from \eqref{eq:defK} to now depend on the new set of parameters $p=p_0$, $q=\infty$, and $\gamma=1/2-1/p_0$, we guarantee the existence of a constant $C_{\alpha}\geq 1$, blowing up as $p_0\rightarrow 4^+$, $\alpha\rightarrow 0^+$, or $p_\alpha\rightarrow (2/\alpha)^+$ such that for every $(t,x)\in(s,T]\times\rd$
	\begin{equation}\label{eq:main2ndD}
	|\ct_\cm(t,x;s,y)|+\nu|\cd_\cm(t,x;s,y)|\leq C_{\alpha}\|\bb\|_{X_\alpha}K(t-s)\frac{\cb_{d+1}(t-s,x-y)}{(t-s)^{\frac{1}{p_0}}},
	\end{equation}
	and for every $\theta\in(0,\theta_\alpha)$, where $\theta_\alpha:=\min\{\alpha-2/p_\alpha,1-4/p_0\}$, we have a constant $C_{\alpha,\theta}\geq 1$ blowing up as $\theta\rightarrow \theta_\alpha^{-}$ such that 
	\begin{align}
	&|\ct_\cm(t,x_0;s,y)-\ct_\cm(t,x_1;s,y)|+\nu|\cd_\cm(t,x_0;s,y)-\cd_\cm(t,x_1;s,y)|\nonumber \\
	&\leq  \frac{C_{\alpha,\theta}\|\bb\|_{X_\alpha}}{(t-s)^{\frac{1}{p_0}}}\frac{|x_0-x_1|^\theta K(t-s)}{(\nu(t-s))^{\theta/2}}\left[\cb_{d+1}(t-s,x_0-y)+\cb_{d+1}(t-s,x_1-y)\right].\label{eq:main2ndDhold}
	\end{align} 
\end{thm}	
\begin{proof}
	 To construct a solution to \eqref{eq:IEeq}, we will employ the classical technique of Dirichlet transformations: if we define $\ck_n$ iteratively as 
	\begin{equation}\label{eq:defckm}
	\ck_{n+1}(t,x;r,\sigma):=\int_r^t\intrd \ck_0(t,x;\tau,\mu)\ck_{n}(\tau,\mu;r,\sigma)d\mu d\tau,\quad n=0,1,2,\dots,
	\end{equation}
	and set
	\begin{equation}\label{eq:defMseries}
		\cm(t,x;s,y):=\Psi(t-s,x-y)\ci+\sum_{n=0}^{\infty}\int_s^t\intrd \ck_n(t,x;r,\sigma)\Psi(r-s,\sigma-y)\ci d\sigma dr,
	\end{equation}
	then clearly $\cm$ solves the integral equation \eqref{eq:IEeq} provided the series converges. Thus, we start by bounding the sequence $\{\ck_n\}$: let $\Lambda$ be the function from \eqref{eq:defLambda} and observe that for $n\in\mathbb{N}$ we have, after utilizing $\Gamma(1+z)=z\Gamma(z)$,
	\begin{equation}\label{eq:symLambda}
		\Lambda(n\gamma,0,d+1)=\Lambda(0,n\gamma,d+1)=\left(\frac{1}{(1+n)\gamma {p^*}}+\frac{\Gamma(1+n\gamma {p^*})\Gamma\left(\gamma {p^*} \right)}{\Gamma\left(1+\gamma {p^*}\left(1+n\right)\right)}\right)^{1/{p^*}}.
	\end{equation}
	We claim that there exists a universal constant $C\geq 1$ depending only on $d$, $p$, and $q$ such that if we define the sequence $\{\lambda_n\}_{n=0}^\infty$ iteratively as 
	\[
	\lambda_0:=1,\quad \lambda_{n+1}:=\lambda_{n}\Lambda(n\gamma,0,d+1)
	\]
	and set 
	\begin{equation}\label{eq:defbn}
	B_n:=\lambda_n C^{2n+1}\|\bb\|_{L_t^pL_x^q}^n\nu^{-n\left(\frac{d}{2q}+\frac{1}{2}\right)},
	\end{equation}
	then
	\begin{equation}\label{eq:mainitbd}
		|\ck_n(t,x;r,\sigma)|\leq B_n(t-r)^{n\gamma}|\bb(r,\sigma)|\cb_{d+1}(t-r,x-\sigma),\quad \forall t\in(r,T],\quad \forall x,\sigma\in\rd.
	\end{equation}
	We proceed by induction: observe that \eqref{eq:mainitbd} for $n=0$ follows immediately from using \eqref{eq:decayosn} and the definition of $\ck_0$ \eqref{eq:ck0}. Assuming \eqref{eq:mainitbd} is true for some $n\in\mathbb{N}$, we observe that from the definition of $\ck_n$ \eqref{eq:defckm} and the inductive hypothesis we get 
	\[
	|\ck_{n+1}(t,x;r,\sigma)|\leq CB_n|\bb(r,\sigma)|\int_r^t(\tau-r)^{n\gamma }\intrd |\bb(\tau,\mu)|\cb_{d+1}(t-\tau,x-\mu)\cb_{d+1}(\tau-r,\mu-\sigma)d\mu d\tau.
	\]
	Notice that the integral is precisely $I_{n\gamma,0,d+1}$ from \eqref{eq:defconvI}, and so by the bound \eqref{eq:bdconvI} we have
	\[
	I_{n\gamma,0,d+1}(t,x;r,\sigma)\leq \|\bb\|_{L_t^pL_x^q} C\nu^{-\left(\frac{1}{2}+\frac{d}{2q}\right)}(t-r)^{(1+n)\gamma}\Lambda\left(n\gamma,0,d+1\right)\cb_{d+1}(t-r,x-\sigma).
	\]
	As $B_{n+1}=C^2\|\bb\|_{L_t^pL_x^q}\nu^{-\left(\frac{1}{2}+\frac{d}{2q}\right)}B_n\Lambda(n\gamma,0,d+1)$, we may close the inductive argument to get \eqref{eq:mainitbd}. In what follows, $C\geq1$ is a dimensionless constant whose value may change from line to line. To control each term in the series \eqref{eq:defMseries}, we would need to control the convolution of $\cb_{d+1}$ against the heat kernel. Since the heat kernel decays at an exponentially fast rate, we can bound it by any polynomial decay, and in particular, we may bound it by $\cb_{d+1}$ before applying Lemma \ref{lem:convitbd}. However, $\cb_{d+1}(\tau,\cdot)$ has a stronger time singularity than $\Psi(\tau,\cdot)$, and so we must gain a factor of $\sqrt{\nu\tau}$ if we proceed with this bound. To state this more explicitly, for any $\kappa\geq0$ the function $f(\lambda):=(1+\lambda)^{\kappa}e^{-\lambda^2/4}$ defined on $[0,\infty)$ is bounded from above by some constant depending only on $\kappa$. Thus, if $\Psi$ is the heat kernel and we choose $\lambda:=|x|/\sqrt{\nu\tau}$ and $\kappa=d+1$ then 
	\begin{equation}\label{eq:bdPsiBd}
	\Psi(\tau,x)=\frac{\exp \left(-\frac{|x|^2}{4\nu\tau}\right)}{(4\pi\nu\tau)^{d/2}}=\frac{\exp \left(-\frac{\lambda^2}{4}\right)}{(4\pi\nu\tau)^{d/2}}\leq \frac{C}{(\nu\tau)^{d/2}(1+\lambda)^{d+1}}=\frac{C\sqrt{\nu\tau }}{(\sqrt{\nu \tau}+|x|)^{d+1}}=C\sqrt{\nu \tau}\cb_{d+1}(\tau,x).
	\end{equation}
	Together with \eqref{eq:mainitbd}, \eqref{eq:bdconvI}, the symmetry of $\Lambda$ as described in \eqref{eq:symLambda}, and the definition of $B_n$ \eqref{eq:defbn}, we see that
	\begin{align}
		&\int_s^t\intrd \left|\ck_n(t,x;r,\sigma)\right|\Psi(r-s,\sigma-y)d\sigma dr\nonumber\\
		&\leq CB_n\int_s^t\sqrt{\nu(r-s)}(t-r)^{n\gamma}\intrd |\bb(r,\sigma)|\cb_{d+1}(t-r,x-\sigma)\cb_{d+1}(r-s,\sigma-y)d\sigma dr\nonumber \\
		&\leq CB_n\sqrt{\nu(t-s)}I_{0,n\gamma,d+1}(t,x;s,y)\nonumber\\
		&\leq C^2B_n\Lambda(0,n\gamma,d+1)\nu^{-\left(\frac{1}{2}+\frac{d}{2q}\right)}\|\bb\|_{L_t^pL_x^q}(t-s)^{\gamma+n\gamma}\left[\sqrt{\nu(t-s)}\cb_{d+1}(t-s,x-y)\right]\nonumber \\
		&=B_{n+1}(t-s)^{(n+1)\gamma}\left[\sqrt{\nu(t-s)}\cb_{d+1}(t-s,x-y)\right]\label{eq:mainseriesbd}.
	\end{align}
	To show convergence of the series, it is therefore clear that we need to control the decay rate of the coefficients $\lambda_n$: setting $z:=n\gamma {p^*}$, we arrive at
	\[
	\Lambda^{{p^*}}((n-1)\gamma,0,d+1)=\frac{\Gamma(1+(n-1)\gamma {p^*})\Gamma({p^*}\gamma)}{\Gamma(1+n\gamma {p^*})}+\frac{1}{n\gamma {p^*}}=\frac{\Gamma(1-\gamma {p^*}+z)\Gamma (\gamma {p^*})}{\Gamma(1+z)}+\frac{1}{n\gamma {p^*}}.
	\]
	Choose a sufficiently large integer $M_0$ such that for any $n\geq M_0$, $n\gamma p^*\geq 2$, and observe that since we always have $\gamma {p^*}<1$, we must have $1-\gamma {p^*}+z=1-\gamma {p^*}+n\gamma {p^*}\geq 2$. The monotonicity of the Gamma function on $[2,\infty)$ then forces $\Gamma(z)\leq \Gamma (1-\gamma {p^*}+z)$, and so  
	\[
	\frac{1}{n\gamma {p^*}}=\frac{\Gamma(n\gamma {p^*}) }{\Gamma(1+n\gamma {p^*})}\leq \frac{\Gamma(1-\gamma {p^*}+n\gamma {p^*}) }{\Gamma(1+n\gamma {p^*})}=\frac{\Gamma(1+(n-1)\gamma {p^*}) }{\Gamma(1+n\gamma {p^*})},\quad \forall n\geq M_0
	\]
	leading to
	\[
	\lambda_n^{{p^*}}\leq (1+\Gamma(\gamma {p^*}))\frac{\Gamma (1+(n-1)\gamma {p^*})}{\Gamma (1+n\gamma {p^*})}\lambda _{n-1}^{{p^*}},\quad \forall n\geq M_0,
	\]
	ergo 
	\[
	\lambda_n^{{p^*}}\leq \lambda _{M_0}^{{p^*}}\left(1+\Gamma(\gamma {p^*})\right)^{n-M_0}\frac{\Gamma(1+M_0\gamma {p^*})}{\Gamma(1+n\gamma {p^*})},\quad \forall n\geq M_0.
	\]
	Standard $\Gamma$ function properties then allow us to conclude that the coefficients $\lambda_n$ decay like $A^n(n!)^{-\gamma}$, and consequently for any $K_0\geq0$ the series 
	\begin{equation}\label{eq:defSer}
		K(\tau):=K_0\sum_{n=0}^{\infty}B_{n}\tau^{n\gamma},
	\end{equation}
	converges. From \eqref{eq:mainseriesbd}, we see that the series in \eqref{eq:defMseries} converges pointwise, and by comparing to \eqref{eq:IEeq}, we have 
	\[
	\cv(t,x;s,y)=\int_s^t\intrd \ck_0(t,x;r,\sigma)\cm(r,\sigma;s,y)d\sigma dr=\sum_{n=0}^{\infty}\int_s^t\intrd \ck_n(t,x;r,\sigma)\Psi(r-s,\sigma-y)\ci d\sigma dr,
	\]
	from which \eqref{eq:mainQbd} follows via \eqref{eq:mainseriesbd} and the definition of $K$ \eqref{eq:defSer} for an appropriately chosen $K_0$. From $\cm=\Psi\ci+\cv$, we therefore may utilize \eqref{eq:bdPsiBd} and \eqref{eq:mainQbd} to arrive at
	\begin{equation}\label{eq:bdcm}
		|\cm(t,x;s,y)|\leq K(t-s)\sqrt{\nu(t-s)}\cb_{d+1}(t-s,x-y).
	\end{equation}
	
	Before we discuss differentiability of $\cv$ and move on to proving \eqref{eq:maingradQbd}, we first deliberate the continuity in time estimate \eqref{eq:mainQholdtbd}: notice that
	\begin{align*}
	\cv(t_2,x;s,y)-\cv(t_1,x;s,y)=&\int_{s}^{t_1}\intrd\left[\ck_0(t_2,x;r,\sigma)-\ck_0(t_1,x;r,\sigma)\right]\cm(r,\sigma;s,y)d\sigma dr\\
	&+\int_{t_1}^{t_2}\intrd \ck_0(t_2,x;r,\sigma)\cm(r,\sigma;s,y)d\sigma dr,
	\end{align*}
	and so for $r<t_1\leq t_2$ we may apply \eqref{eq:holdtosn} with $|m|=1$ to get for any $\rho\in(0,1)$,
	\begin{align*}
	&|\ck_0(t_2,x;r,\sigma)-\ck_0(t_1,x;r,\sigma)|=|(\bb(r,\sigma)\cdot\nabla_\sigma)(\co(t_2-r,x-\sigma)-\co(t_1-r,x-\sigma))|\\
	&\leq \frac{C_{\rho}|t_2-t_1|^\rho|\bb(r,\sigma)|}{(t_1-r)^{\rho}}\cb_{d+1}(t_1-r,x-\sigma).
	\end{align*}
	Utilizing \eqref{eq:bdcm} and noting that the restriction $\rho\in(0,\gamma)$ permits the use of \eqref{eq:bdconvI} to get:
	\begin{align}
	&|\cv(t_2,x;s,y)-\cv(t_1,x;s,y)| \nonumber\\
	&\leq CK(t_1-s)\sqrt{\nu(t_1-s)}(t_2-t_1)^{\rho}I_{0,-\rho,d+1}(t_1,x;s,y)\nonumber\\
	&\quad +CK(t_2-s)\sqrt{\nu(t_2-s)}\int_{t_1}^{t_2}\intrd |\bb(r,\sigma)|\cb_{d+1}(t_2-r,x-\sigma)\cb_{d+1}(r-s,\sigma-y)d\sigma dr\nonumber\\
	&\leq  C_\rho C_{\nu,\bb}(t_1-s)^{\gamma-\rho}K(t_1-s)(t_2-t_1)^{\rho}\sqrt{\nu(t_1-s)}\cb_{d+1}(t_1-s,x-y)\nonumber \\
	&\quad +K(t_2-s)\sqrt{\nu(t_2-s)}\int_{t_1}^{t_2}\intrd |\bb(r,\sigma)|\cb_{d+1}(t_2-r,x-\sigma)\cb_{d+1}(r-s,\sigma-y)d\sigma dr.\label{eq:choldtime1}
	\end{align}
	By virtue of estimates \eqref{eq:bdconvJ1} and \eqref{eq:bdconvJ2}, with slightly different notation, for any $\eta>d$ we have:
	\begin{align}
	&\intrd \cb_{\eta}(t_2-r,x-\sigma)\cb_{\eta}(r-s,\sigma-y)d\sigma\leq \frac{C\cb_{\eta}(t_2-s,x-y)}{\left(\nu(r-s)\right)^{\frac{\eta-d}{2}}},\quad \forall r\in\left(s,\frac{t_2+s}{2}\right]\label{eq:bdI1},\\
	&\intrd \cb_{\eta}(t_2-r,x-\sigma)\cb_{\eta}(r-s,\sigma-y)d\sigma\leq \frac{C\cb_{\eta}(t_2-s,x-y)}{\left(\nu(t_2-r)\right)^{\frac{\eta-d}{2}}},\quad \forall r\in\left[\frac{t_2+s}{2},t_2\right)\label{eq:bdI2}. 
	\end{align}
	Applying H\"older's inequality in space, utilizing \eqref{eq:bdI2} with $\eta=q^*(d+1)$, with $q^*$ being the H\"older conjugate of $q$, followed by an application of H\"older's inequality in time tell us that for any $t'$ in the interval $[(t_2+s)/2,t_2]$:
	\begin{align}
	&\int_{t'}^{t_2}\intrd |\bb(r,\sigma)|\cb_{d+1}(t_2-r,x-\sigma)\cb_{d+1}(r-s,\sigma-y)d\sigma dr\nonumber\\
	&\leq C\cb_{d+1}(t_2-s,x-y)\int_{t'}^{t_2}(\nu(t_2-r))^{-\left(\frac{d}{2q}+\frac{1}{2}\right)}\|\bb(r,\cdot)\|_{L^q}dr\nonumber \\
	&\leq  CC_{\nu,\bb}\left(t_2-t'\right)^\gamma\cb_{d+1}(t_2-s,x-y)\label{eq:holdtc1}.
	\end{align}
	It follows that if $t_1\geq (t_2+s)/2$ then utilizing $\rho<\gamma$ we have 
	\begin{align}
	&\int_{t_1}^{t_2}\intrd |\bb(r,\sigma)|\cb_{d+1}(t_2-r,x-\sigma)\cb_{d+1}(r-s,\sigma-y)d\sigma dr\leq C C_{\nu,\bb}\left(t_2-t_1\right)^{\gamma}\cb_{d+1}(t_2-s,x-y)\label{eq:holdtc2}.
	\end{align}
	If, on the other hand, we have $t_1\leq (t_2+s)/2$ and $p^*$ is the (H\"older) conjugate of $p$ then utilizing H\"older's inequality together with \eqref{eq:bdI1}:
	\begin{align}
	&\int_{t_1}^{\frac{t_2+s}{2}}\intrd |\bb(r,\sigma)|\cb_{d+1}(t_2-r,x-\sigma)\cb_{d+1}(r-s,\sigma-y)d\sigma dr\nonumber \\
	&\leq C\cb_{d+1}(t_2-s,x-y)\int_{t_1}^{\frac{t_2+s}{2}}(\nu(r-s))^{-\left(\frac{d}{2q}+\frac{1}{2}\right)}\|\bb(r,\cdot)\|_{L^q}dr\nonumber \\
	&  \leq CC_{\nu,\bb}\left[(t_2-s)^{1-p^*\left(\frac{d}{2q}+\frac{1}{2}\right)}-(t_1-s)^{1-p^*\left(\frac{d}{2q}+\frac{1}{2}\right)}\right]^{\frac{1}{p^*}}\cb_{d+1}(t_2-s,x-y)\nonumber \\
	&\leq CC_{\nu,\bb}(t_2-t_1)^{\gamma}\cb_{d+1}(t_2-s,x-y)\label{eq:holdtc3},
	\end{align}
	where in the penultimate inequality we used $(t_2-s)/2\leq t_2-s$ and the condition $\gamma<1$. Combining \eqref{eq:holdtc1}-\eqref{eq:holdtc3} gives us 
	\begin{align*}
	&\int_{t_1}^{t_2}\intrd |\bb(r,\sigma)|\cb_{d+1}(t_2-r,x-\sigma)\cb_{d+1}(r-s,\sigma-y)d\sigma dr\leq C C_{\nu,\bb}(t_2-t_1)^{\gamma}\cb_{d+1}(t_2-s,x-y),
	\end{align*}
	and plugging this into \eqref{eq:choldtime1} yields \eqref{eq:mainQholdtbd} upon noting that $\rho<\gamma$, $t_1\leq t_2$, and $\cb_{d+1}$ is decreasing in the time variable.
	
	We move on to analyzing differentiability of $\cv$ in $x$ and proving the bounds \eqref{eq:maingradQbd}-\eqref{eq:maingradQholdtbd}. Recalling $\ck_0(t,x;r,\sigma)=(\bb(r,\sigma)\cdot\nabla_\sigma)\co(t-r,x-\sigma)$ and the fact that two derivatives of the Oseen kernel have non-integrable singularities, we are forced to perform an integration by parts in \eqref{eq:defQ} before taking derivatives in $x$. Thus, assuming for the moment that $\cm$ is differentiable, and since $\bb$ is divergence free, an integration by parts in \eqref{eq:IEeq} leads to:
	\begin{align}\label{eq:cmdiffie}
	\cm(t,x;s,y)=&\Psi(t-s,x-y)\ci+\cv(t,x;s,y)\nonumber \\
	=&\Psi(t-s,x-y)\ci-\int_s^t\intrd \co(t-r,x-\sigma)(\bb(r,\sigma)\cdot\nabla_\sigma)\cm(r,\sigma;s,y)d\sigma dr.
	\end{align}
	Defining 
	\[
	\crr_0(t,x;r,\sigma):=-(\bb(t,x)\cdot\nabla_x)\co(t-r,x-\sigma),\quad \cj(t,x;s,y):=(\bb(t,x)\cdot\nabla_x)\cm(t,x;s,y),
	\]
	we see that $\cj$ solves
	\begin{equation}\label{eq:IEJ}
	\cj(t,x;s,y)=(\bb(t,x)\cdot\nabla_x)\Psi(t-s,x-y)\ci+\int_s^t\intrd \crr_0(t,x;r,\sigma)\cj(r,\sigma;s,y)d\sigma dr,
	\end{equation}
	whence the representation 
	\begin{equation}\label{eq:repcv}
	\cv(t,x;s,y)=-\int_s^t\intrd \co(t-r,x-\sigma)\cj(r,\sigma;s,y)d\sigma dr.	
	\end{equation}
	Once we bound $\cj=(\bb\cdot\nabla_x)\cm$, we therefore can differentiate \eqref{eq:repcv} and control derivatives of $\cv$. We expect $\cj$ to be bounded because it solves a Volterra integral equation with kernel $\crr_0$ that is very similar to $\ck_0$, and so by the previous analysis, $\cj$ is expected to obey bounds analogous to \eqref{eq:bdcm}, except we lose the factor of $\sqrt{\nu(t-s)}$ since the right-hand side of \eqref{eq:IEJ} has a derivative of a heat kernel (as opposed to a heat kernel in \eqref{eq:IEeq}). Indeed, the difference between $\ck_0$ and $\crr_0$ is that the drift in $\ck_0$ is ``frozen'' at $(r,\sigma)$ while the drift in $\crr_0$ is evaluated at $(t,x)$. Thus, one can use induction in a manner similar to that used to prove \eqref{eq:mainitbd} to show that if 
	\[
	\crr_{n+1}(t,x;r,\sigma):=\int_r^t\intrd \crr_0(t,x;\tau,\mu)\crr_{n}(\tau,\mu;r,\sigma)d\mu d\tau,\quad n=0,1,2,\dots,
	\]
	then, as in \eqref{eq:mainitbd},
	\begin{equation}\label{eq:mainitbdJ}
		|\crr_n(t,x;r,\sigma)|\leq B_n(t-r)^{n\gamma}|\bb(t,x)|\cb_{d+1}(t-r,x-\sigma),\quad \forall t\in(r,T],\quad \forall x,\sigma\in\rd,
	\end{equation}
	with $B_n$ as defined in \eqref{eq:defbn}, so that 
	\begin{equation}\label{eq:defMtransportseries}
		\cj(t,x;s,y):=(\bb(t,x)\cdot\nabla_x)\Psi(t-s,x-y)\ci+\sum_{n=0}^{\infty}\int_s^t\intrd \crr_n(t,x;r,\sigma)(\bb(r,\sigma)\cdot\nabla_\sigma)\Psi(r-s,\sigma-y)\ci d\sigma dr,
	\end{equation}
	solves the integral equation \eqref{eq:IEJ}. Standard heat kernel estimates and \eqref{eq:bdPsiBd} tell us $|\nabla\Psi(t,x)|\leq C(\nu t)^{-1/2}\Psi( ct,x)\lesssim \cb_{d+1}(t,x)$. We therefore get from \eqref{eq:bdconvI} and the iterative relationship $B_{n+1}=C^2C_{\nu,\bb}\Lambda(n\gamma,0,d+1)B_n$,
	\begin{align}
	|\cj(t,x;s,y)|\leq &C|\bb(t,x)|\cb_{d+1}(t-s,x-y)+C\sum_{n=0}^{\infty}B_n|\bb(t,x)|I_{0,n\gamma,d+1}(t,x;s,y)\nonumber\\
	\leq &C|\bb(t,x)|\cb_{d+1}(t-s,x-y)+C|\bb(t,x)|\sum_{n=0}^{\infty}B_{n+1}(t-s)^{n\gamma+\gamma} \cb_{d+1}(t-s,x-y)\nonumber\\
	&=\frac{CK(t-s)}{K_0}|\bb(t,x)|\cb_{d+1}(t-s,x-y),\label{eq:bdcj}
	\end{align}
	where $K$ is the series \eqref{eq:defSer} and $K_0\geq1$ is to be determined. From \eqref{eq:repcv}, we see that 
	\begin{equation}\label{eq:intrmddxcq}
		D_x\cv(t,x;s,y)=-\int_s^t\intrd D_x\co(t-r,x-\sigma)\cj(r,\sigma;s,y)d\sigma dr,
	\end{equation}
	where $D_x$ is any first-order derivative in the $x$ variable, leading to
	\[
	|D_x \cv(t,x;s,y)|\leq \frac{CK(t-s)}{K_0}I_{0,0,d+1}(t,x;s,y)\leq C_{\nu,\bb}(t-s)^\gamma K(t-s)\cb_{d+1}(t-s,x-y),
	\]
	provided $K_0\geq1$ from \eqref{eq:defSer} was chosen large enough, giving us precisely \eqref{eq:maingradQbd} \emph{as an a priori bound under the assumption that we can rigorously pass from \eqref{eq:IEeq} to \eqref{eq:cmdiffie} by integration by parts}. As for the, once again \emph{a priori} bound on the H\"older norm \eqref{eq:maingradQholdxbd}, we note that using \eqref{eq:holdxosn} with $|m|=1$, utilizing \eqref{eq:bdcj}, and using the definitions of $I$ \eqref{eq:defconvI} and $K$ \eqref{eq:defSer} leads us to 
	\begin{align}
	&|D_x\cv(t,x_0;s,y)-D_x\cv(t,x_1;s,y)|\nonumber\\
	&\leq \frac{K(t-s)}{K_0}\int_s^t \frac{C_{\alpha}|x_0-x_1|^\alpha}{(\nu(t-r))^{\frac{\alpha}{2}}}\intrd |\bb(r,\sigma)|\cb_{d+1}(r-s,\sigma-y)\left[\cb_{d+1}(t-r,x_0-\sigma)+\cb_{d+1}(t-r,x_1-\sigma)\right]d\sigma dr\nonumber \\
	&\leq \frac{C_{\alpha}|x_0-x_1|^\alpha K(t-s)}{K_0\nu^{\frac{\alpha}{2}}} \left[I_{0,-\alpha/2,d+1}(t,x_0;s,y)+I_{0,-\alpha/2,d+1}(t,x_1;s,y)\right]\label{eq:extraeqlb}.
	\end{align}
	From here, we may employ \eqref{eq:bdconvI} to get for any $x\in\rd$ and any $\alpha\in[0,2\gamma)$
	\[
	I_{0,-\alpha/2,d+1}(t,x;s,y)\leq C_{\nu,\bb} C_\alpha(t-s)^{\gamma-\frac{\alpha}{2}} \cb_{d+1}(t-s,x-y),
	\]
	whence plugging into \eqref{eq:extraeqlb} and choosing $K_0\geq 1$ large enough gives \eqref{eq:maingradQholdxbd}. As for \eqref{eq:maingradQholdybd}, observe that the difference $\cj(t,x;s,y)-\cj(t,x;s,y_0)$ solves the same integral equation \eqref{eq:IEJ} except with right-hand side data given by transported derivatives $(\bb(t,x)\cdot\nabla_x)(\Psi(t-s,x-y)-\Psi(t-s,x-y_0))$. We may then utilize
	\[
	|\nabla\Psi(\tau,\lambda_0)-\nabla\Psi(\tau,\lambda_1)|\leq C\frac{|\lambda_0-\lambda_1|^\alpha}{(\nu\tau)^{\alpha/2}}\left[\cb_{d+1}(\tau,\lambda_0)+\cb_{d+1}(\tau,\lambda_1)\right]
	\]
	together with the series \eqref{eq:defMtransportseries} and the kernel bound \eqref{eq:mainitbdJ} to estimate the difference $|\cj(t,x;s,y)-\cj(t,x;s,y_0)|$ via the convolution bound from Lemma \ref{lem:convitbd} as was done before. Plugging the resultant bound on $|\cj(t,x;s,y)-\cj(t,x;s,y_0)|$ into \eqref{eq:intrmddxcq} and utilizing \eqref{eq:decayosn} together with Lemma \ref{lem:convitbd} once more yields \eqref{eq:maingradQholdybd}. The continuity in time estimate \eqref{eq:maingradQholdtbd} follows using an analogous argument to the one used to prove \eqref{eq:mainQholdtbd}, except we utilize \eqref{eq:bdcj}, ``losing a derivative'' along the way, which translates to the loss in the factor $\sqrt{\nu(t-s)}$ present in \eqref{eq:mainQholdtbd}. To do all this rigorously, recall that we need to justify the integration by parts that takes \eqref{eq:IEeq} to \eqref{eq:cmdiffie} to begin with. This can be circumvented by approximating the kernel $\ck_0$ by a smoother one at a small scale $\epsilon>0$ and obtain uniform in $\epsilon$ bounds before passing to the zero $\epsilon$ limit via a standard application of Arzel\`{a}--Ascoli. To be precise, we let $\epsilon>0$ be very small, and let $\cm_\epsilon$ solve 
	\begin{equation}\label{eq:cmeps}
	\cm_\epsilon(t,x;s,y)=\Psi(t-s,x-y)\ci+\int_s^t\intrd\ck_0(t+\epsilon,x;r,\sigma)\cm_\epsilon(r,\sigma;s,y)d\sigma dr,
	\end{equation}
	and notice now that the new kernel $\ck_0(t+\epsilon,x;r,\sigma)=(\bb(r,\sigma)\cdot\nabla_\sigma)\co(t+\epsilon-r,x-\sigma)$ obeys the same bounds as $\ck_0(t,x;r,\sigma)$, which are uniform in $\epsilon$. Thus $\cm_\epsilon$ obeys the exact same bound \eqref{eq:bdcm}, uniformly in $\epsilon$. Moreover, the new kernel is differentiable, and thus so is $\cm_\epsilon$, meaning integration by parts is justifiable and we get \eqref{eq:IEJ}, with $\cj$ being replaced by $\cj_\epsilon=(\bb\cdot\nabla_x)\cm_\epsilon$ and $\crr_0(t,x;r,\sigma)$ being replaced by $\crr_0(t,x;r-\epsilon,\sigma)$. It follows that $\cj_\epsilon$ obeys the bound \eqref{eq:bdcj}, whence $\cv_\epsilon$ obeys \eqref{eq:maingradQbd} and \eqref{eq:maingradQholdxbd}. All of those bounds are uniform in $\epsilon$, hence by a straightforward application of Arzel\`{a}--Ascoli we can rigorously justify differentiability of $\cm$ in the $x$ variable leading to bounds \eqref{eq:maingradQbd}-\eqref{eq:maingradQholdtbd}. To address uniqueness issues, it is not too hard to show solutions to the associated integral equation with kernel $\ck_0$ are unique in the class of functions obeying the bound $\sqrt{\nu(t-s)}\cb_{d+1}(t-s,x-y)$. Nonetheless, one could have used $\ck_0(t+\epsilon,x;r,\sigma)$ from the beginning of the proof to avoid this issue. Even that is not necessary: we can directly show that the entire sequence $\cm_\epsilon$ converges to $\cm$ in some mixed $L_x^{n}L_y^{n'}$ norm (for instance, one can choose $n'=1$, $n=\infty$). Observe that using \eqref{eq:holdtosn} with $|m|=1$ and $0<\rho\leq1$ we have
	\[
	\left|\ck_0(t+\epsilon,x;r,\sigma)-\ck_0(t,x;r,\sigma)\right|\leq C_0|\bb(r,\sigma)|\epsilon^\rho (t-r)^{-\rho}\cb_{d+1}(t-r,x-\sigma),
	\]
	which when combined with \eqref{eq:bdcm} and \eqref{eq:bdconvI}, yields
	\[
	\left|\int_s^t\intrd [\ck_0(t,x;r,\sigma)-\ck_0(t+\epsilon,x;r,\sigma)]\cm(r,\sigma;s,y)d\sigma dr\right|\lesssim \epsilon^\rho\sqrt{\nu(t-s)}\cb_{d+1}(t-s,x-y),
	\]
	where the implicit constant is NOT dimensionless, but does not blow up near $t=s$ provided $\rho$ is small enough. From here, setting $E_\epsilon:=\cm-\cm_\epsilon$ we see that 
	\[
	|E_\epsilon(t,x;s,y)|\leq R\epsilon^{\rho}\sqrt{\nu(t-s)}\cb_{d+1}(t-s,x-y)+\int_s^t\intrd |\ck_0(t+\epsilon,x;r,\sigma)||E_\epsilon(r,\sigma;s,y)|d\sigma dr,
	\]
	for some $R>0$. We may now take mixed $L^n_xL^{n'}_y$ Lebesgue norms for appropriately chosen $n$ and $n'$ then apply Gronwall's inequality to conclude that $E_\epsilon$ converges strongly to zero in the mixed $L^n_xL^{n'}_y$ Lebesgue norm. For example, choosing $n=\infty$ and $n'=1$ would work.
	
	Let us now analyze the singular volume potentials $\cd_\cm$ and $\ct_\cm$ and discuss their bound \eqref{eq:weakbdsingpot}: observe that utilizing \eqref{eq:leraymatrixibp} we have 
	\begin{align*}
	&\cd_\cm(t,x;s,y)=	\int_{s}^{t}\intrd \partial_i\partial_j\co(t-r,x-\sigma)\cj(r,\sigma;s,y)d\sigma dr=\int_{s}^{t}\intrd \partial_i\partial_j\Psi(t-r,x-\sigma)\mpp^*_\sigma[\cj^*(r,\sigma;s,y)]d\sigma dr,\\
	&\ct_\cm(t,x;s,y)= \int_{s}^{t}\intrd \partial_t\co(t-r,x-\sigma)\cj(r,\sigma;s,y)d\sigma dr=\int_{s}^{t}\intrd \partial_t\Psi(t-r,x-\sigma)\mpp^*_\sigma[\cj^*(r,\sigma;s,y)]d\sigma dr.
	\end{align*}
	From here, we apply known maximal heat regularity results \cite{Krylov2001,LSUbook1968} and/or parabolic Calder\'{o}n--Zygmund theory \cite{FR1966,Jones1964} to argue that the integrals are well defined as functions in $L_{t}^{p'}L_x^{q'}$ provided $\mpp^*[\cj^*(\cdot,\cdot;s,y)]$ belongs to such a space. To be specific, such theory would give us a dimensionless constant $C_{d,p',q'}$ such that $\|\ct_\cm(\cdot,\cdot;s,y)\|_{L_t^{p'}L_x^{q'}}+\nu \|\cd_\cm(\cdot,\cdot;s,y)\|_{L_t^{p'}L_x^{q'}}\leq C_{p',q'}\|\mpp_x^*[(\bb\cdot\nabla)\cm^*(\cdot,\cdot;s,y)]\|_{L_t^{p'}L_x^{q'}}$. Finiteness of the right-hand side whenever $p'\in(1,p)$ and $q'\in(1,q)$ satisfy 
	\[
	1-\frac{1}{p'}+\frac{d}{2}\left(1-\frac{1}{q'}\right)<\gamma.
	\]
	follows from the fact that the norm of a matrix is equivalent to the norm of its adjoint, from the boundedness of Riesz transforms on $L^{q'}$, and from utilizing $|D_x \cm(t,x;s,y)|\leq K(t-s)\cb_{d+1}(t-s,x-y)$ together with a straightforward application of H\"older's inequality first in space and then in time. This can be done rigorously by defining, say $\cd_\cm$, as a principal value:
	\[
	\cd_\cm(t,x;s,y):=\lim_{\epsilon\rightarrow 0^+}\int_s^{t-\epsilon}\intrd\partial_i\partial_j\Psi(t-r,x-\sigma)\mpp^*_\sigma[\cj^*(r,\sigma;s,y)]d\sigma dr,
	\]
	and proving the limit exists in $L_t^{p'}L_x^{q'}$. Such standard details are omitted. 
	
	Next, observe that the singularity in two derivatives of $\co$ is concentrated around $t=r$, and so using 
	\[
	\intrd \partial_i\partial_j\co(t-r,x-\sigma)d\sigma=0=\frac{1}{\nu}\intrd\partial_t\co(t-r,x-\sigma)d\sigma,
	\]
	together with the extra regularity assumption $\bb\in L_t^{p_0}L_x^{\infty}\cap L_t^{p_\alpha}\dot{C}_x^{0,\alpha}$, $p_0>4$, $\alpha\in(0,1)$, and $p_\alpha>2/\alpha$ allows us to split the volume potential $\cd_\cm$ into $\cd_\cm=\cd_1+\cd_2$ where 
	\begin{align*}
	&\cd_1(t,x;s,y)=\int_s^{\frac{s+t}{2}}	\intrd \partial_i\partial_j\co(t-r,x-\sigma)\cj(r,\sigma;s,y)d\sigma dr,\\
	&\cd_2(t,x;s,y):=\int_{\frac{s+t}{2}}^{t}	\intrd \partial_i\partial_j\co(t-r,x-\sigma)\left[\cj(r,\sigma;s,y)-\cj(r,x;s,y)\right]d\sigma dr.
	\end{align*}
	For $\cd_1$, we use \eqref{eq:decayosn} together with \eqref{eq:bdcj}:
	\[
	|\cd_1(t,x;s,y)|\leq \frac{C}{K_0}K(t-s)\int_s^{\frac{s+t}{2}}\intrd |\bb(r,\sigma)|\cb_{d+2}(t-r,x-\sigma)\cb_{d+1}(r-s,\sigma-y)d\sigma dr,
	\]
	where $K_0\geq1$ is to be determined and $K$ is the series \eqref{eq:defSer}, where $\gamma$ is now $1/2-1/p_0$ and the constants $B_n$ from \eqref{eq:defbn} now depend on $p=p_0$, $q=\infty$, $\|\bb\|_{L_t^{p_0}L_x^{\infty}}$, and $\gamma=1/2-1/p_0$ (with $p^*$ in \eqref{eq:symLambda} now being thought of as the H\"older conjugate to $p_0$). From $\cb_{d+2}(\tau,\lambda)\leq (\nu\tau)^{-1/2}\cb_{d+1}(\tau,\lambda)$ we get (after utilizing $r\leq (s+t)/2$)
	\[
	\int_{s}^{\frac{s+t}{2}}\intrd |\bb(r,\sigma)|\cb_{d+2}(t-r,x-\sigma)\cb_{d+1}(r-s,\sigma-y)d\sigma dr\leq \sqrt{2}(\nu(t-s))^{-1/2}I_{0,0,d+1}(t,x;s,y),
	\]
	from which an application of \eqref{eq:bdconvI}, together with the fact that now we assume $q=\infty$ so that $\gamma=1/2-1/p_0$, gives us 
	\begin{equation}\label{eq:bdcp1}
		|\cd_1(t,x;s,y)|\leq \frac{K(t-s)\|\bb\|_{L_t^{p_0}L_x^{\infty}}}{\nu(t-s)^{\frac{1}{p_0}}}\cb_{d+1}(t-s,x-y),
	\end{equation}
	provided $K_0\geq 1$ from \eqref{eq:defSer} was chosen large enough. As for $\cd_2$, observe that 
	\begin{align*}
	|\cj(r,\sigma;s,y)-\cj(r,x;s,y)|\leq& |\bb(r,\sigma)-\bb(r,x)||D_x\cm(r,\sigma;s,y)|\\
	&\quad +|\bb(r,x)||D_x\cm(r,\sigma;s,y)-D_x\cm(r,x;s,y)|\\
	\leq &|x-\sigma|^\alpha[\bb(r,\cdot)]_{\dot{C}_x^{0,\alpha}}|D_x\cm(r,\sigma;s,y)|\\
	&\quad +\|\bb(r,\cdot)\|_{L^{\infty}}|D_x\cm(r,\sigma;s,y)-D_x\cm(r,x;s,y)|,
	\end{align*}
	and utilizing \eqref{eq:decayosn} together with $\cb_{d+2}(\tau,\lambda)\leq (\nu\tau)^{-1/2}\cb_{d+1}(\tau,\lambda)$ we see that $|\cd_2|\leq \cd_{2,1}+\cd_{2,2}$ where
	\begin{align*}
	&\cd_{2,1}(t,x;s,y)=C\int_{\frac{s+t}{2}}^{t}	[\bb(r,\cdot)]_{\dot{C}_x^{0,\alpha}}\intrd |x-\sigma|^\alpha\cb_{d+2}(t-r,x-\sigma)|D_x\cm(r,\sigma;s,y)|d\sigma dr,\\
	&\cd_{2,2}(t,x;s,y)= C	\int_{\frac{s+t}{2}}^{t}	\|\bb(r,\cdot)\|_{L^{\infty}}\intrd |D_x\cm(r,\sigma;s,y)-D_x\cm(r,x;s,y)|\cb_{d+2}(t-r,x-\sigma)d\sigma dr.
	\end{align*}
	It is easy to see that $\Psi$ obeys \eqref{eq:holdxosn} (use \eqref{eq:bdPsiBd} if necessary), and since $\cm=\Psi\ci+\cv$ we may utilize bounds \eqref{eq:maingradQbd} and \eqref{eq:maingradQholdxbd} (with a slight abuse of the function $K$ from \eqref{eq:defSer}) to get for any $\delta\in[0,2\gamma)$
	\begin{align}
	&|D _x\cm(r,\sigma;s,y)|\leq K(r-s)\cb_{d+1}(r-s,\sigma-y),\label{eq:bdgradcm}\\
	&|D_x\cm(r,\sigma;s,y)-D_x\cm(r,x;s,y)|\leq \frac{C_\delta|x-\sigma|^{\delta}K(r-s)}{(\nu(r-s))^{\frac{\delta}{2}}}\left[\cb_{d+1}(r-s,\sigma-y)+\cb_{d+1}(r-s,x-y)\right]\label{eq:holdbdgradcm},
	\end{align}
	giving us (absorbing absolute constants into $K$)
	\begin{equation}
	\cd_{2,1}(t,x;s,y)\leq K(t-s)\int_{\frac{s+t}{2}}^{t}[\bb(r,\cdot)]_{C_x^{0,\alpha}}	\intrd |x-\sigma|^{\alpha}\cb_{d+2}(t-r,x-\sigma)\cb_{d+1}(r-s,\sigma-y)d\sigma dr
	\end{equation}
	and (absorbing $C_\delta$ into $K$)
	\begin{align*}
	\cd_{2,2}(t,x;s,y)\leq &K(t-s)\int_{\frac{s+t}{2}}^{t}\|\bb(r,\cdot)\|_{L^{\infty}}\intrd \frac{|x-\sigma|^{\delta}}{(\nu(r-s))^{\frac{\delta}{2}}}\cb_{d+2}(t-r,x-\sigma)\cb_{d+1}(r-s,\sigma-y)d\sigma dr\nonumber\\
	&+K(t-s)\int_{\frac{s+t}{2}}^{t}\|\bb(r,\cdot)\|_{L^{\infty}}\intrd \frac{|x-\sigma|^{\delta}}{(\nu(r-s))^{\frac{\delta}{2}}}\cb_{d+2}(t-r,x-\sigma)\cb_{d+1}(r-s,x-y)d\sigma dr.
	\end{align*}
	Now notice that for any $\eta\in[0,1)$ and $a>0$, the function $f(\lambda):=\lambda^{\eta}/(\lambda+a)$ defined on $[0,\infty)$ achieves its maximum at $\lambda=\eta a/(1-\eta)$. It follows that $|\mu|^{\eta}\cb_{d+2}(\tau,\mu)\leq C_\eta (\nu\tau)^{(\eta-1)/2}\cb_{d+1}(\tau,\mu)$ and so since we assumed $\bb\in L_t^{p_\alpha}\dot{C}_x^{0,\alpha}$ with $p_\alpha>2/\alpha$, we may utilize \eqref{eq:bdconvJ2}: 
	\begin{align}
		\cd_{2,1}(t,x;s,y)&\leq K(t-s)\int_{\frac{s+t}{2}}^{t}\frac{[\bb(r,\cdot)]_{\dot{C}_x^{0,\alpha}}}{(\nu(t-r))^{\frac{1-\alpha}{2}}}	\intrd \cb_{d+1}(t-r,x-\sigma)\cb_{d+1}(r-s,\sigma-y)d\sigma dr\nonumber\\
		&\leq \nu^{\frac{\alpha-2}{2}}K(t-s)\cb_{d+1}(t-s,x-y)\int_{\frac{s+t}{2}}^{t}(t-r)^{\frac{\alpha-2}{2}}[\bb(r,\cdot)]_{\dot{C}_x^{0,\alpha}}dr	\nonumber\\
	&\leq C_\alpha\nu^{\frac{\alpha-2}{2}}\|\bb\|_{L_t^{p_{\alpha}}\dot{C}_x^{0,\alpha}}(t-s)^{\frac{\alpha}{2}-\frac{1}{p_\alpha}}K(t-s)\cb_{d+1}(t-s,x-y),\label{eq:bdcp21}
	\end{align}
	for some $C_\alpha\geq 1$ blowing up as $\alpha\rightarrow0^+$ or $p_\alpha\rightarrow (2/\alpha)^+$. As for $\cd_{2,2}$, since $r\geq (t+s)/2$ we combine $(r-s)^{-\delta/2}\leq 4(t-s)^{-\delta/2}$ with \eqref{eq:bdconvJ2} to get
	\begin{align*}
	&\cd_{2,2}(t,x;s,y) \\
	&\leq \frac{K(t-s)}{(\nu(t-s))^{\frac{\delta}{2}}}\int_{\frac{s+t}{2}}^{t}(\nu(t-r))^{\frac{\delta-1}{2}}\|\bb(r,\cdot)\|_{L^{\infty}}\intrd \cb_{d+1}(t-r,x-\sigma)\cb_{d+1}(r-s,\sigma-y)d\sigma dr\\
	&\quad +\frac{K(t-s)}{(\nu(t-s))^{\frac{\delta}{2}}}\cb_{d+1}(t-s,x-y)\int_{\frac{s+t}{2}}^{t}(\nu(t-r))^{\frac{\delta-1}{2}}\|\bb(r,\cdot)\|_{L^{\infty}}\intrd \cb_{d+1}(t-r,x-\sigma)d\sigma dr\\
	&\leq \frac{K(t-s)}{\nu(t-s)^{\frac{\delta}{2}}}\cb_{d+1}(t-s,x-y)\int_{\frac{s+t}{2}}^{t}(t-r)^{\frac{\delta-2}{2}}\|\bb(r,\cdot)\|_{L^{\infty}} dr.
	\end{align*}
	Choosing any $\delta\in(2/p_0,2\gamma)=(2/p_0,1-2/p_0)$ (which is non-empty since we assumed $p_0>4$), we therefore get a $C_0\geq1$ blowing up as $p_0\rightarrow 4^+$:
	\begin{equation}\label{eq:bdcp22}
	\cd_{2,2}(t,x;s,y)\leq  \frac{C_{0}\|\bb\|_{L_t^{p_0} L_x^\infty}K(t-s)}{\nu(t-s)^{\frac{1}{p_0}}}\cb_{d+1}(t-s,x-y).
	\end{equation}
	Combining \eqref{eq:bdcp1}, \eqref{eq:bdcp21}, and \eqref{eq:bdcp22}, we get a constant $C_{\alpha}$, blowing up as $p_0\rightarrow 4^+$, $\alpha \rightarrow 0^+$, or $p_\alpha\rightarrow(2/\alpha)^+$ such that:
	\[
	|\cd_\cm(t,x;s,y)|\leq C_{\alpha}\left[\frac{\|\bb\|_{L_t^{p_0}L_x^\infty}}{\nu(t-s)^{\frac{1}{p_0}}}+(\nu(t-s))^{\frac{\alpha}{2}}\frac{\|\bb\|_{L_t^{p_\alpha}\dot{C}_x^{0,\alpha}}}{\nu(t-s)^{\frac{1}{p_\alpha}}}\right]K(t-s)\cb_{d+1}(t-s,x-y),
	\]
	giving us the bound on $\cd_M$ in \eqref{eq:main2ndD}. The relationship $\partial_\tau\co=\nu\Delta\co$ tells us that one time derivative of $\co$ has the same bounds as two spatial derivatives of $\co$, modulo a factor of $\nu$, giving us the bound on $\ct_\cm$ in \eqref{eq:main2ndD}. The H\"older norms \eqref{eq:main2ndDhold} are also obtained analogously, except that we use the bound 
	\begin{align*}
	&\left|\partial_i\partial_j\co(t-r,x_0-\sigma)-\partial_i\partial_j\co(t-r,x_1-\sigma)\right|\\
	&\leq \frac{C_\theta|x_0-x_1|^\theta}{(\nu(t-r))^{\frac{\theta}{2}}} \left[\cb_{d+2}(t-r,x_0-\sigma)+\cb_{d+2}(t-r,x_1-\sigma)\right]
	\end{align*}
	to estimate the difference of the kernels in $\cd_i(t,x_0;s,y)-\cd_i(t,x_1;s,y)$ for $i\in\{1,2\}$ in order to absorb the time singularity after an appropriate splitting of the integrals to handle the endpoint singularities in time as well as an intermediate one when $\sqrt{\nu(t-r)}\approx |x_0-x_1|$: the details are left to the interested reader. In any case, we need to compensate for the extra H\"older regularity gained in space by increasing the singularity in time by a factor of $(\nu(t-s))^{-\theta/2}$, leading to the claimed estimates; one merely mimics the proof of \eqref{eq:maingradQholdxbd}.
\end{proof}
	
\textbf{\underline{Step 3 (Deriving the forward and backward PDEs):}} Having established existence and basic regularity of solutions to the integral version of the operator $\ml_{t,x}$ and its adjoint, we now proceed to show that the solution indeed satisfies the corresponding PDEs, and that the solution to the forward PDE does indeed satisfy the backward PDE in the ``frozen'' variables. The main technical challenge is proving differentiability in time, which has to be done carefully:
\begin{proof}[Proof of Theorem \ref{thm:mainTHM}]
	Notice that for fixed $(s,y)\in[0,T)\times\rd$, Duhamel's principle dictates that $\cm(\cdot,\cdot;s,y)$ solves \eqref{eq:FPDE} if and only if it solves the integral equation 
\[
\cm(t,x;s,y)=\Psi(t-s,x-y)\ci-\int_s^t\intrd [\Psi(t-r,x-\sigma)\ci]\mpp_\sigma^*[(\bb(r,\sigma)\cdot\nabla_\sigma)\cm^*(r,\sigma;s,y)] d\sigma dr.
\]
An application of \eqref{eq:leraymatrixibp} followed by an integration by parts tells us that 
\[
\cm(t,x;s,y)=\Psi(t-s,x-y)\ci+\int_s^t\intrd [(\bb(r,\sigma)\cdot\nabla_\sigma)\co(t-r,x-\sigma)]\cm(r,\sigma;s,y) d\sigma dr,
\]
which is nothing but the integral equation \eqref{eq:IEeq}. Thus, we will work backwards: we let $\ck_0$ be as defined in \eqref{eq:ck0} and let $\cm$ be the matrix from Theorem \ref{thm:exisIE} that takes the form
\begin{equation}\label{eq:defVmatrix}
\cm(t,x;s,y)=\Psi(t-s,x-y)\ci +\cv(t,x;s,y),\quad \cv(t,x;s,y)=\int_s^t\intrd\ck_0(t,x;r,\sigma)\cm(r,\sigma;s,y)d\sigma dr,
\end{equation}
and proceed to show that $\cm(\cdot,\cdot;s,y)$ has the required regularity and satisfies the forward PDE \eqref{eq:FPDE}. It is not too hard to see that the heat kernel obeys bounds analogous to those on the Oseen kernel established in Proposition \ref{prop:kernelbds}, and so since $\cm=\Psi\ci+\cv$ and $\cv$ obeys \eqref{eq:mainQbd}, we get \eqref{eq:maincmbd} upon utilizing \eqref{eq:bdPsiBd} and bounding the series in \eqref{eq:defK} via exploiting the decay of the coefficients at a rate of $A^n(n!)^{-\gamma}$: for any $r>0$ we have (since $\gamma<1$)
\[
\sum_{n=0}^{\infty}\frac{r^n}{(n!)^\gamma}=\sum_{n=0}^{\infty}\left(\left(\frac{3}{2}\right)^n\frac{r^{\frac{n}{\gamma}}}{n!}\right)^\gamma\left(\frac{3}{2}\right)^{-n\gamma}\leq \left(\sum_{n=0}^{\infty}\left(\frac{3}{2}\right)^n\frac{r^{\frac{n}{\gamma}}}{n!}\right)^{\gamma}\left(\sum_{n=0}^\infty\left(\frac{3}{2}\right)^{\frac{-n\gamma}{1-\gamma}}\right)^{1-\gamma}\leq C_\gamma\exp\left(C_\gamma r^{1/\gamma}\right).
\]
Since $\cv$ also obeys \eqref{eq:maingradQbd}-\eqref{eq:mainQholdtbd}, a similar argument, when coupled with the decomposition $\cm=\Psi\ci+\cv$, the bound $t_2-s\geq t_1-s$, and well-known heat kernel bounds analogous to those in Proposition \ref{prop:kernelbds}, leads to \eqref{eq:mainholdtcmbd}-\eqref{eq:mainholdgradtcmbd} and the first half (the bounds on $D_x\cm$) of \eqref{eq:maingradcmbd}-\eqref{eq:mainholdgradycmbd}. The second half (bounds on $D_y\cm$) will be postponed to later. Next, we may easily and rigorously justify integration by parts in \eqref{eq:defVmatrix} to get the  representation:
\begin{equation}\label{eq:neweqcv}
\cv(t,x;s,y)=-\int_s^t\intrd \co(t-r,x-\sigma)(\bb(r,\sigma)\cdot\nabla_\sigma) \cm(r,\sigma;s,y)d\sigma dr,
\end{equation}
so that if we define $\cd$ and $\ct$ as
\begin{align*}
	&\cd(t,x;s,y):=	-\int_{s}^t\intrd \partial_i\partial_j\co(t-r,x-\sigma)(\bb(r,\sigma)\cdot\nabla_\sigma) \cm(r,\sigma;s,y)d\sigma dr,\\
	&\ct(t,x;s,y):= -\int_{s}^t\intrd \partial_t\co(t-r,x-\sigma)(\bb(r,\sigma)\cdot\nabla_\sigma) \cm(r,\sigma;s,y)d\sigma dr,
\end{align*}
then \eqref{eq:weakbdsingpot} allows us to take two derivatives in space of $\cv$ from \eqref{eq:neweqcv} and conclude that $\partial_{x_i}\partial_{x_j}\cv(t,x;s,y)=\cd(t,x;s,y)$ and so $\partial_{x_i}\partial_{x_j}\cv(\cdot,\cdot;s,y)\in L_t^{p'}L_x^{q'}$. As for the time derivative, we have to work a bit harder: we claim that 
\begin{equation}\label{eq:hlimit}
\lim_{h\rightarrow 0^+}\frac{1}{h}\left[\cv(t+h,x;s,y)-\cv(t,x;s,y)\right]=\ct(t,x;s,y)-\mpp_x^*[(\bb(t,x)\cdot\nabla_x)\cm^*(t,x;s,y)],
\end{equation}
for every fixed $s<t<T$ in some $L^{q_0}_x$ sense, provided $\bb$ has the extra regularity $\bb\in L_x^{\infty}C_t^{0,\rho}\cap L_t^{\infty}C_x^{0,\alpha}$ for some $\rho,\alpha\in(0,1)$. Once we prove \eqref{eq:hlimit} for smooth $\bb$, we employ heat kernel gradient estimates with \eqref{eq:bdPsiBd}, \eqref{eq:maingradQbd}, and \eqref{eq:weakbdsingpot}, which require $\bb\in L_t^pL_x^q$, together with standard compactness arguments (approximate $\bb$ by a sequence of smooth functions, extract subsequences via utilizing the fact that the bounds depend only on the $L_t^pL_x^q$ norm of $\bb$) to show that $\cv$ has a time derivative in the space $L_t^{p'}L_x^{q'}$; such details are omitted. We therefore focus our efforts on proving \eqref{eq:hlimit} under the assumption of a smooth $\bb$. Even though $\co\notin L^1(\rd)$ and its integral over $\rd$ is not the identity matrix, we still have for any $(h,x)\in\mathbb{R}^+\times\rd$,
\begin{equation}\label{eq:revneq1}
\intrd[\co(t-r+h,x-\sigma)-\co(t-r,x-\sigma)]d\sigma=0.
\end{equation}
This is because for any $\tau_1\leq \tau_2$
\[
\intrd[\co(\tau_2,\mu)-\co(\tau_1,\mu)]d\mu=\intrd\int_{\tau_1}^{\tau_2}\partial_s\co(s,\mu)dsd\mu=\nu\intrd\int_{\tau_1}^{\tau_2}\Delta_\mu\co(s,\mu)dsd\mu=0,
\]
where we used $\partial_s\co=\nu\Delta\co$ from the fact that the Leray projection commutes with time derivatives and with the Laplacian in the whole space in the second equality and utilized the fast enough decay for two derivatives of $\co$ \eqref{eq:decayosn} (in fact, \eqref{eq:timdervoseenbase} gives Gaussian decay for $\Delta\co$) to apply Fubini-Tonelli and justify switching integrals before integrating by parts (again, the boundary term when integrating by parts over a ball of radius $R$ vanishes as $R$ goes to infinity due to the rapid decay of $\Delta \co$). Thus, if we set $\cj(r,\sigma;s,y):=\left(\bb(r,\sigma)\cdot\nabla_\sigma\right)\cm(r,\sigma;s,y)$, then \eqref{eq:revneq1} tells us
\begin{align*}
&A_{h,1}(t,x;s,y):=\int_s^{\frac{s+t}{2}}\intrd[\co(t-r+h,x-\sigma)-\co(t-r,x-\sigma)]\cj(r,\sigma;s,y)d\sigma dr,\\
&A_{h,2}(t,x;s,y):=\int_{\frac{s+t}{2}}^t\intrd[\co(t-r+h,x-\sigma)-\co(t-r,x-\sigma)][\cj(r,\sigma;s,y)-\cj(r,x;s,y)]d\sigma dr,
\end{align*}
and
\[
B_h(t,x;s,y):=\int_t^{t+h}\intrd \co(t-r+h,x-\sigma)\cj(r,\sigma;s,y)d\sigma dr.
\]
With there definitions, $\cv(t+h,x;s,y)-\cv(t,x;s,y)=-(A_{h,1}(t,x;s,y)+A_{h,2}(t,x;s,y))-B_h(t,x;s,y)$. From here, we claim that there exists an $N>0$ and a $\rho\in(0,1)$ such that for every fixed $(s,y)\in[0,t)\times\rd$, any $h>0$ small enough, and any $(t,x)\in(s,T)\times\rd$
\begin{align}
&\left|\frac{1}{h}[A_{h,1}(t,x;s,y)+A_{h,2}(t,x;s,y)]+\ct(t,x;s,y)\right|\leq  \frac{ N h^\rho}{(t-s)^\rho}\cb_{d+1}(t-s,x-y),\label{eq:hbound1}\\
& \left\|\frac{1}{h}B_h(t,\cdot;s,y)-\mpp_x^*\cj^*(t,\cdot;s,y)\right\|_{L^{q_0}_x}\leq \frac{Nh^{\rho}}{(t-s)^\eta},\quad \forall t\in(s,T),\label{eq:hbound2}
\end{align}
for any $q_0\in(1,\infty)$ and some $\eta>0$, which of course would immediately give us \eqref{eq:hlimit}. We start by noting that since $\partial_\tau\co=\nu\Delta\co$, by virtue of \eqref{eq:holdtosn} we have for any $\tau>0$ and $\mu\in\rd$,
\begin{equation}\label{eq:neweq121}
\left|\frac{\co(\tau+h,\mu)-\co(\tau,\mu)}{h}-\partial_t\co(\tau,\mu)\right|\leq\frac{\nu}{h}\int_\tau^{\tau+h}|\Delta\co(s,\mu)-\Delta\co(\tau,\mu)|ds\leq  C\frac{\nu h^\rho}{\tau^{\rho}} \cb_{d+2}(\tau,\mu).
\end{equation}
Furthermore, from \eqref{eq:bdgradcm} we have $|\cj(r,\sigma;s,y)|\leq |\bb(r,\sigma)|K(r-s)\cb_{d+1}(r-s,\sigma-y)$, and so by $\cb_{d+2}(\tau,\mu)\leq (\nu\tau)^{-1/2}\cb_{d+1}(\tau,\mu)$, $r\leq t$, and \eqref{eq:bdconvI}:
\begin{align}
&\left|\frac{A_{h,1}(t,x;s,y)}{h}-\int_{s}^{\frac{s+t}{2}}\intrd \partial_t\co(t-r,x-\sigma)\cj(r,\sigma;s,y)d\sigma dr\right|\nonumber\\
&\leq\int_s^{\frac{t+s}{2}}\intrd \left|\frac{\co(t-r+h,x-\sigma)-\co(t-r,x-\sigma)}{h}-\partial_t\co(t-r,x-\sigma)\right|\left|\cj(r,\sigma;s,y)\right|d\sigma dr\nonumber\\
&\leq Ch^\rho\sqrt{\nu} K(t-s)\int_s^{\frac{t+s}{2}}(t-r)^{-\frac{1}{2}-\rho}\intrd |\bb(r,\sigma)|\cb_{d+1}(t-r,x-\sigma)\cb_{d+1}(r-s,\sigma-y) d\sigma dr\nonumber\\
&\leq \frac{Ch^\rho\sqrt{\nu} K(t-s)}{(t-s)^{\rho+\frac{1}{2}}}  I_{0,0,d+1}(t,x;s,y)\leq C\|\bb\|_{L^\infty_tL^\infty_x}K(t-s)h^\rho (t-s)^{-\rho}\cb_{d+1}(t-s,x-y),\label{eq:neweq111}
\end{align}
where in the last inequality we used $\gamma=1/2$ since we may apply the $L_t^{\infty}L_x^{\infty}$ norm of $\bb$ for simplicity. As for $A_{h,2}$, we first set 
\[
\|\bb\|_{L_t^{\infty}C_x^{0,\alpha}}:=\|\bb\|_{L_t^{\infty}L^{\infty}_x}+(\nu T)^{\frac{\alpha}{2}}\sup_{r\in[0,T]}[\bb(r,\cdot)]_{\dot{C}_x^{0,\alpha}},
\]
then utilize \eqref{eq:bdgradcm} and \eqref{eq:holdbdgradcm} with $\delta=\alpha$ (possible since $\gamma=1/2$) to get 
\begin{equation}\label{eq:neqeq112}
	|\cj(r,\sigma;s,y)-\cj(r,x;s,y)|\leq \frac{\|\bb\|_{L_t^{\infty}C_x^{0,\alpha}}K(T)}{(\nu(r-s))^{\frac{\alpha}{2}}}|x-\sigma|^\alpha\left[\cb_{d+1}(r-s,\sigma-y)+\cb_{d+1}(r-s,x-y)\right].
\end{equation}
Choosing $\delta=\alpha$ while utilizing \eqref{eq:neweq121} and $|\mu|^\alpha\cb_{d+2}(\tau,\mu)\lesssim (\nu\tau)^{(\alpha-1)/2}\cb_{d+1}(\tau,\mu)$, as was proven in the paragraph right before \eqref{eq:bdcp21}, we therefore get 
\begin{align*}
&\left|\frac{A_{h,2}(t,x;s,y)}{h}-\int_{\frac{t+s}{2}}^t\intrd \partial_t\co(t-r,x-\sigma)[\cj(r,\sigma;s,y)-\cj(r,x;s,y)]d\sigma dr\right|\\
&\leq \frac{Nh^\rho}{(t-s)^{\frac{\alpha}{2}}}\int_{\frac{t+s}{2}}^t(t-r)^{-\left(\rho+\frac{1-\alpha}{2}\right)}\intrd \cb_{d+1}(t-r,x-\sigma)\cb_{d+1}(r-s,\sigma-y)d\sigma dr\\
&\quad +\frac{Nh^\rho}{(t-s)^{\frac{\alpha}{2}}}\cb_{d+1}(t-s,x-y) \int_{\frac{t+s}{2}}^t(t-r)^{-\left(\rho+\frac{1-\alpha}{2}\right)}\intrd \cb_{d+1}(t-r,x-\sigma)d\sigma dr.
\end{align*}
From $\|\cb_{d+1}(\tau,\cdot)\|_{L^1}\lesssim (\nu\tau)^{-1/2}$ and since $\rho\in(0,1)$ was arbitrary, we may choose it small enough in order to be able to apply \eqref{eq:bdconvI} and control the last two integrals. This, together with \eqref{eq:neweq111}, gives \eqref{eq:hbound1}. Moving on to $B_h$, notice that since $\co^*=\co=\mpp\Psi\ci$, we may consider $B_h^*$ instead and take advantage of \eqref{eq:lerayprodmat}  
\begin{align*}
B^*_h(t,x;s,y)=&\int_t^{t+h}\intrd \cj^*(r,\sigma;s,y)\co^*(t-r+h,x-\sigma)d\sigma dr\nonumber\\
=&\mpp_x \left(\int_t^{t+h}\intrd \cj^*(r,\sigma;s,y)\Psi(t-r+h,x-\sigma)d\sigma dr\right)\nonumber\\
=&\mpp_x\left( \int_t^{t+h}\intrd [\cj^*(r,\sigma;s,y)-\cj^*(r,x;s,y)]\Psi(t-r+h,x-\sigma)d\sigma dr\right)\nonumber\\
&\qquad +\int_t^{t+h}\mpp_x\cj^*(r,x;s,y)dr\nonumber
\end{align*}
Setting 
\[
E_h(t,x;s,y):=\int_t^{t+h}\intrd [\cj^*(r,\sigma;s,y)-\cj^*(r,x;s,y)]\Psi(t-r+h,x-\sigma)d\sigma dr,
\]
we see that 
\[
B^*_h(t,x;s,y)-h\mpp_x\cj^*(t,x;s,y)=\mpp_x E_h(t,x;s,y)+\int_t^{t+h}\mpp_x\left(\cj^*(r,x;s,y)-\cj^*(t,x;s,y)\right)dr.
\]
Observe that there exists a constant $C_{d,\alpha}\geq 1$ such that $(1+\lambda)^{d+1}\lambda^{\alpha}e^{-\lambda^2/4}\leq C_{d,\alpha}$ for every $\lambda\in[0,\infty)$, meaning $|\mu|^\alpha\Psi(\tau,\mu)\leq C_{d,\alpha}(\nu\tau)^{(\alpha+1)/2}\cb_{d+1}(\tau,\mu)$. Since the norm of a matrix is equivalent to the norm of its adjoint, we may therefore reuse \eqref{eq:neqeq112} to deduce 
\[
|E_h(t,x;s,y)|\leq \frac{N h^{(\alpha+1)/2}}{(t-s)^{\frac{\alpha}{2}}}\int_{t}^{t+h}\intrd \cb_{d+1}(t-r+h,x-\sigma)\left[\cb_{d+1}(r-s,\sigma-y)+\cb_{d+1}(r-s,x-y)\right]d\sigma dr.
\]
As $r\geq t$, for any $\tau>0$ we have
\[
\intrd \cb_{d+1}(\tau,x-\sigma)\cb_{d+1}(r-s,x-y)d\sigma=\cb_{d+1}(r-s,x-y)\|\cb_{d+1}(\tau,\cdot)\|_{L^1}\lesssim\frac{\cb_{d+1}(t-s,x-y)}{\sqrt{\nu\tau}},
\] 
and so this combined with \eqref{eq:bdconvJ2} gives
\begin{align*}
\frac{1}{h}|E_h(t,x;s,y)|\leq \frac{N h^{\alpha/2}}{(t-s)^{\alpha/2}}\cb_{d+1}(t-s,x-y).
\end{align*}
It follows that for any $q_1\in(1,\infty)$, boundedness of the Riesz transforms on $L^{q_1}$ gives us 
\begin{equation}\label{eq:bdeh}
	\frac{1}{h}\left\|\mpp_x[E_h(t,\cdot;s,y)]\right\|_{L^{q_1}_x}\leq \frac{Nh^{\alpha/2}}{(t-s)^{\frac{\alpha+1}{2}+\frac{d}{2}\left(1-\frac{1}{q_1}\right)}}.
\end{equation}
On the other hand, it is not too difficult to see that the heat kernel $\Psi$ obeys the H\"older continuity in time bound \eqref{eq:holdtosn}, using a bound analogous to \eqref{eq:bdPsiBd} if necessary, so that from $\cm=\Psi\ci+\cv$ when coupled with \eqref{eq:maingradQholdtbd}, we see that for any $\rho\in(0,\gamma)$
\[
|D_x\cm(r,x;s,y)-D_x\cm(t,x;s,y)|\leq N\left(\frac{r-t}{t-s}\right)^{\rho}\cb_{d+1}(t-s,x-y)
\]
whence utilizing $|\bb(r,x)-\bb(t,x)|\leq (r-t)^\rho \|\bb\|_{L_x^{\infty}C_t^{0,\rho}}$, heat kernel gradient estimates with \eqref{eq:bdPsiBd}, \eqref{eq:maingradQbd}, and $r\geq t$, we arrive at 
\[
|\cj^*(r,x;s,y)-\cj^*(t,x;s,y)|\leq \frac{N(r-t)^\rho}{(t-s)^\rho}\cb_{d+1}(t-s,x-y)
\]
which in turn implies that for any $q_0\in[1,\infty]$, 
\[
\|\cj^*(r,\cdot;s,y)-\cj^*(t,\cdot;s,y)\|_{L^{q_0}_x}\leq \frac{N(r-t)^\rho}{(t-s)^{\rho+\frac{1}{2}+\frac{d}{2}\left(1-\frac{1}{q_0}\right)}}.
\]
Since the Riesz transforms are bounded on $L^{q_0}$ spaces when $q_0\in(1,\infty)$, we get 
\begin{align*}
&\frac{1}{h}\left\|\int_t^{t+h}\mpp_x\left(\cj^*(r,\cdot;s,y)-\cj^*(t,\cdot;s,y)\right)dr\right\|_{L^{q_0}_x}\leq \frac{Nh^\rho}{(t-s)^{\rho+\frac{1}{2}+\frac{d}{2}\left(1-\frac{1}{q_0}\right)}}.
\end{align*}
This last bound together with \eqref{eq:bdeh} gives us \eqref{eq:hbound2}, which in turn when combined with \eqref{eq:hbound1} leads to the conclusion \eqref{eq:hlimit} under the smoothness assumption of $\bb\in L_x^\infty C_t^{0,\rho}\cap L_t^{\infty}C_x^{0,\alpha}$. As was explained earlier, bounds \eqref{eq:maingradQbd} and \eqref{eq:weakbdsingpot} depend only on the $L_t^pL_x^q$ norm of $\bb$. Thus, by approximating $\bb$ by a smooth function, $\bb_\epsilon$, and utilizing heat kernel gradient estimates with \eqref{eq:bdPsiBd} and $\cm=\Psi\ci+\cv$, we may get uniform in $\epsilon$ bounds on the associated volume potential $\cv_\epsilon$ together with its time derivative. Next, we apply a strategy similar to that described in the discussion before and after \eqref{eq:cmeps} in the proof of Theorem \ref{thm:exisIE} to pass to the zero $\epsilon$ limit. The difference here is that rather than approximating the Oseen kernel, we approximate the drift. We will omit such standard details for the sake of brevity. Furthermore, observe that owing to \eqref{eq:mainQbd} we have $\|\cv(t,\cdot;s,\cdot)\|_{L^{\infty}_yL^p_x}\rightarrow 0$ as $t\rightarrow s^{+}$ for $p$ close to 1. Thus, since $\co=\mpp[\Psi\ci]$, we see that $\partial_t\co -\nu\Delta\co=\mpp[\partial_t\Psi\ci-\nu \Delta\Psi\ci]=0$, and it becomes clear that $\cm$ solves 
\begin{align}
	&\partial_t\cm(t,x;s,y)-\nu\Delta_x\cm(t,x;s,y)+\mpp_x^*\left[(\bb(t,x)\cdot\nabla_x) \cm^*(t,x;s,y)\right]=0,\quad (t,x)\in(s,T]\times\rd,\label{eq:PDEforward}\\
	&\lim_{t\rightarrow s^+}\cm(t,x;s,y)=\delta(x-y)\ci\label{eq:PDEforwardIC},
\end{align}
with the initial condition made sense of as a distribution in the usual way. To construct a solution to the adjoint equation, 
\begin{align}
&-\partial_s\cn(s,y;t,x)-\nu\Delta_y\cn(s,y;t,x)-(\bb(s,y)\cdot\nabla_y) \left[\mpp_y\cn(s,y;t,x)\right]=0,\quad (s,y)\in[0, t)\times\rd,\label{eq:PDEbackward}\\
&\lim_{s\rightarrow t^-}\cn(s,y;t,x)=\delta(x-y)\ci\label{eq:PDEbackwardIC}.
\end{align}
where now the roles of the variables $(t,x)$ and $(s,y)$ are interchanged, i.e., $(t,x)$ are fixed and $(s,y)$ are the solution variables, we start by noting that Duhamel's principle and an integration by parts tell us $\cn$ solves \eqref{eq:PDEbackward}-\eqref{eq:PDEbackwardIC} if and only if  
 \[
 	 \cn(s,y;t,x)=\Psi(t-s,x-y)\ci-\int_s^t\intrd [\mpp_\sigma \cn(r,\sigma;t,x)][(\bb(r,\sigma)\cdot\nabla_\sigma)\Psi(r-s,\sigma-y)\ci] d\sigma dr.
 \]
It is therefore natural to study the existence of $\cn_\#(s,y;t,x):=\mpp_y[\cn(s,y;t,x)]$, which from \eqref{eq:PDEbackward} has to solve 
\begin{align}
&-\partial_s\cn_\#(s,y;t,x)-\nu\Delta_y\cn_\#(s,y;t,x)-\mpp_y(\bb(s,y)\cdot\nabla_y) \left[\cn_\#(s,y;t,x)\right]=0,\quad (s,y)\in[0, t)\times\rd,\label{eq:PDEbackward2}\\
&\lim_{s\rightarrow t^-}\cn_\#(s,y;t,x)=\mpp_y[\delta(x-y)\ci]\label{eq:PDEbackwardIC2}.
\end{align}
 Notice that the backward PDE \eqref{eq:PDEbackward2} is almost exactly the same as the forward one \eqref{eq:PDEforward}: the only difference is that we do not take the transpose of the matrix in the drift term and its Leray projection. That is, for fixed $(t,x)$, we may define $\cn_\#(s,y;t,x):=\cp^*(t-s,y;t,x)$ where $\cp$ solves 
 \begin{align}
&\partial_\tau\cp(\tau,z;t,x)-\nu\Delta_z\cp(\tau,z;t,x)-\mpp_z^*[(\bb(t-\tau,z)\cdot\nabla_z) \cp^*(\tau,z;t,x)]=0,\quad (\tau,z)\in(0, t]\times\rd,\label{eq:PDEbackward3}\\
&\lim_{\tau\rightarrow 0^+}\cp(\tau,z;t,x)=\mpp_z[\delta(x-z)\ci]\label{eq:PDEbackwardIC3}.
\end{align}
Comparing \eqref{eq:PDEbackward3}-\eqref{eq:PDEbackwardIC3} to \eqref{eq:PDEforward}-\eqref{eq:PDEforwardIC}, there are two main differences: the drift term and the initial condition. The new drift $-\bb(t-\tau,z)$ in \eqref{eq:PDEbackward3} is nothing but a time-reversal of the old drift with a negative sign, and so it obeys the exact same bounds. To handle the difference in the initial data, we seek $\cp$ of the form $\cp(\tau,z;t,x)=\co(\tau,z-x)+\ca(\tau,z;t,x)$, that is, we change the leading-order term (the ``parametrix'') to the Oseen kernel as opposed to the heat kernel. This introduces a minor technical challenge:  $\co$ doesn't decay fast enough in order to control the convolution
	\[
	\cc(\tau,z;t,x):=\int_0^\tau\intrd|\bb(t-r,\sigma)|\cb_{d+1}(\tau-r,z-\sigma)|\co(r,\sigma-x)|d\sigma dr
	\]
	by Lemma \ref{lem:convitbd}. Nonetheless, we claim:
	\begin{equation}\label{eq:bdcc}
		|\cc(\tau,z;t,x)|\leq C_0\tau^{\gamma} \nu^{-\left(\frac{d}{2q}+\frac{1}{2}\right)}\|\bb\|_{L_t^pL_x^q}\cb_d(\tau,z-x),
	\end{equation}
	where $q_1\in(d,\infty)$ is chosen such that 
	\[
	\frac{1}{q}+\frac{1}{q_1}<1,\quad \frac{1}{{l}}:=1-\frac{1}{q}-\frac{1}{q_1}<1.
	\] 
	Set $\alpha:=d/(d+1)$, write $\cb_{d+1}=\cb_{d+1}^{1-\alpha}\cb_{d+1}^{\alpha}=\cb_1\cb_{d}$, and use \eqref{eq:decayosn} together with H\"older's inequality with $1/q+1/q_1+1/{l}=1$ to get 
	\begin{align}\label{eq:calc0001}
	|\cc(\tau,z;t,x)|\leq &C_0\int_0^\tau \|\bb(t-r,\cdot)\|_{L^q}\|\cb_{1}(\tau-r,\cdot)\|_{L^{q_1}}\left(\intrd \cb_{d{l}}(\tau-r,z-\sigma)\cb_{d{l}}(r,\sigma-x) d\sigma\right)^{\frac{1}{{l}}}dr\nonumber \\
	\leq &C_0\int_0^\tau \frac{\|\bb(t-r,\cdot)\|_{L^q}}{(\nu(\tau-r))^{\frac{1}{2}\left(1-\frac{d}{q_1}\right)}}\left(\intrd \cb_{d{l}}(\tau-r,z-\sigma)\cb_{d{l}}(r,\sigma-x) d\sigma\right)^{\frac{1}{{l}}}dr.
	\end{align}
	From \eqref{eq:bdconvJ1} (with a relabelling of the variables) we have for every $r\in(0,\tau/2]$
	\[
		\intrd \cb_{d{l}}(\tau-r,z-\sigma)\cb_{d{l}}(r,\sigma-x)d\sigma\leq \frac{C\cb_{d{l}}(\tau,z-x)}{(\nu r)^{\frac{d{l}}{2}\left(1-\frac{1}{{l}}\right)}},
	\]
	while for every $r\in[\tau/2,\tau)$ we may use \eqref{eq:bdconvJ2}
	\[
		\intrd \cb_{d{l}}(\tau-r,z-\sigma)\cb_{d{l}}(r,\sigma-x)d\sigma\leq \frac{C\cb_{d{l}}(\tau,z-x)}{(\nu(\tau-r))^{\frac{d{l}}{2}\left(1-\frac{1}{{l}}\right)}},
	\]
	so that upon plugging into \eqref{eq:calc0001}, we get \eqref{eq:bdcc} after a straightforward application of H\"older's inequality. From here, we clearly see that in decomposing $\cp=\co+\ca$, $\ca$ plays the role of $\cv$ in the forward equation (where $\cm=\Psi\ci+\cv$), and so it obeys bounds analogous to those in Theorem \ref{thm:exisIE}: the difference is that the decay rate in \eqref{eq:mainQbd} and \eqref{eq:mainQholdtbd} is $\cb_d$ as opposed to $\sqrt{\nu(t-s)}\cb_{d+1}(t-s,x-y)$ due to \eqref{eq:bdcc}, and the roles of the variables are changed (solution variables are $(r,z)$ and $(t,x)$ is what is being held as constant). As $\cn_\#(s,y;t,x):=\cp^*(t-s,y;t,x)$, we see that $\cn_\#$ is differentiable in the $y$ variable and so  
	\begin{equation}\label{eq:defQmatrix}
		\cq(s,y;t,x):=\int_s^t\intrd \Psi(r-s,\sigma-y)(\bb(r,\sigma)\cdot\nabla_\sigma)\cn_\#(r,\sigma;t,x)d\sigma dr
	\end{equation}
	is also at the same regularity level of $\cv$ in the forward equation, with the roles of the variables $(t,x)$ and $(s,y)$ interchanged. That is, $\cq$ obeys all the bounds in Theorem \ref{thm:exisIE} after switching $(t,x)$ with $(s,y)$: for every $x,x_0,y,y_0,y_1\in\rd$
	\begin{align}
	&|\cq(s,y;t,x)|\leq  C_{\nu,\bb}(t-s)^\gamma K(t-s)\sqrt{\nu(t-s)}\cb_{d+1}(t-s,x-y),\label{eq:mainQbd22}\\
	&|D_y\cq(s,y;t,x)|\leq C_{\nu,\bb}(t-s)^{\gamma}K(t-s)\cb_{d+1}(t-s,x-y),\label{eq:maingradQbd22}\\
	&|D_y\cq(s,y_0;t,x)-D_y\cq(s,y_1;t,x)| \nonumber\\
	&\quad \leq \frac{C_{\alpha}|y_0-y_1|^\alpha}{(\nu(t-s))^{\alpha/2}}C_{\nu,\bb} (t-s)^{\gamma}K(t-s)\left[\cb_{d+1}(t-s,x-y_0)+\cb_{d+1}(t-s,x-y_1)\right],\label{eq:maingradQholdxbd22}\\
	&|D_y\cq(s,y;t,x)-D_y\cq(s,y;t,x_0)| \nonumber\\
		&\quad \leq \frac{C_{\alpha}|x-x_0|^\alpha}{(\nu(t-s))^{\alpha/2}}C_{\nu,\bb} (t-s)^{\gamma}K(t-s)\left[\cb_{d+1}(t-s,x-y)+\cb_{d+1}(t-s,x_0-y)\right],\label{eq:maingradQholdybd22}
	\end{align}
	while for every $0\leq s_1\leq s_2<t$ we have 
	\begin{align*}
	&|D_y\cq(s_2,y;t,x)-D_y\cq(s_1,y;t,x)|\leq  C_\rho C_{\nu,\bb}(t-s_1)^{\gamma}\left(\frac{s_2-s_1}{t-s_1}\right)^{\rho}K(t-s_1)\cb_{d+1}(t-s_2,x-y)\\
	&|\cq(s_2,y;t,x)-\cq(s_1,y;t,x)|\nonumber \\
	&\quad \leq C_\rho C_{\nu,\bb}(t-s_1)^{\gamma}\left(\frac{s_2-s_1}{t-s_1}\right)^{\rho}K(t-s_1)\sqrt{\nu(t-s_1)}\cb_{d+1}(t-s_2,x-y).	
	\end{align*}
As before, we work backwards: we let $\cp$ be the solution to \eqref{eq:PDEbackward3}-\eqref{eq:PDEbackwardIC3} constructed in the same way as $\cm$, the solution to \eqref{eq:PDEforward}-\eqref{eq:PDEforwardIC} (except with the modified decay rate $\cb_d$ as opposed to $\cb_{d+1}$, taking advantage of \eqref{eq:bdcc} when needed). In particular,
\[
\cp(\tau,z;t,x)=\co(\tau,x-z)-\int_0^\tau\intrd (\bb(t-r,\sigma)\cdot\nabla_\sigma)\co(\tau-r,z-\sigma)\cp(r,\sigma;t,x)d\sigma dr
\]
From here, we see that first-order (spatial) derivatives of $\cp$ decay like $\cb_{d+1}$, so that if we let $\cn_\#(s,y;t,x):=\cp^*(t-s,y;t,x)$, then first-order spatial derivatives of $\cn_\#$ decay as $\cb_{d+1}$ and after a change in integration variables, together with the fact that $\co=\co^*$, we get 
\begin{equation}\label{eq:cnhash}
\cn_\#(s,y;t,x)=\co(t-s,x-y)-\int_s^t\intrd \cn_\#(r,\sigma;t,x)[(\bb(r,\sigma)\cdot\nabla_\sigma)\co(r-s,y-\sigma)]d\sigma dr.
\end{equation}
Next, define $\cq$ by \eqref{eq:defQmatrix}, and observe that it has the same decay rate as $\cv$, with the roles of the variables interchanged. In order to show that $\cn(s,y;t,x):=\Psi(t-s,x-y)\ci+\cq(s,y;t,x)$ is a solution to \eqref{eq:PDEbackward}-\eqref{eq:PDEbackwardIC}, we would need to establish that $\mpp_y\cn=\cn_\#$. To do so, use $\co=\mpp[\Psi\ci]$, write 
\[
\cq(s,y;t,x)=-\int_s^t\intrd \cn_\#(r,\sigma;t,x)(\bb(r,\sigma)\cdot\nabla_\sigma)\Psi(r-s,\sigma-y)\ci d\sigma dr
\] 
and utilize \eqref{eq:lerayprodmat}, together with the fact that the Leray projection commutes with derivatives, to get 
\[
\mpp_y[\cn(s,y;t,x)]=\co(t-s,x-y)-\int_s^t\intrd \cn_\#(r,\sigma;t,x)[(\bb(r,\sigma)\cdot\nabla_\sigma)\co(r-s,y-\sigma)]d\sigma dr.
\]
Comparing to \eqref{eq:cnhash} we see that $R:=\mpp_y\cn-\cn_\#$ satisfies
\[
R(s,y;t,x)=-\int_s^t\intrd R(r,\sigma;t,x)[(\bb(r,\sigma)\cdot\nabla_\sigma)\co(r-s,y-\sigma)]d\sigma dr.
\]
The established bounds on $\cq$ (and hence on $\cn_\#$ and $\cn$) allow us to apply Gronwall inequality after taking the $L^{\infty}_xL^{1+\epsilon}_y$ norm, for some $\epsilon>0$ small enough, norm and using boundedness of Leray projections on such spaces to conclude that $R$ must be the zero matrix almost everywhere.

Having derived the forward and backward PDEs satisfied by $\cm$ and $\cn$, we now proceed to proving their equality, thereby proving that $\cm(t,x;\cdot,\cdot)$ satisfies the backward equation for fixed $(t,x)$. From \eqref{eq:PDEforward} and \eqref{eq:PDEbackward} we have $\cn(r,z;t,x)\ml_{r,z}\cm(r,z;s,y)=0$ for almost every $(r,z)\in(s,t)\times\rd$ and almost every $(x,y)\in \rd\times\rd$ (note that the dummy/solution variables have been changed to $(r,z)$ in both arguments). Thus, for any small enough $\epsilon>0$
	\begin{align*}
	0&=\int_{s+\epsilon}^{t-\epsilon}\intrd \cn(r,z;t,x)\ml_{r,z}\cm(r,z;s,y)dzdr\\
	&=\int_{s+\epsilon}^{t-\epsilon}\intrd \cn(r,z;t,x)[\partial_r\cm(r,z;s,y)-\nu\Delta_z\cm(r,z;s,y)+\mpp_z^*[(\bb(r,z)\cdot\nabla_z)\cm^*(r,z;s,y)]]dzdr.
	\end{align*}
	An integration by parts:
	\begin{align*}
	&\int_{s+\epsilon}^{t-\epsilon}\intrd \cn(r,z;t,x)[\partial_r-\nu\Delta_z]\cm(r,z;s,y)dzdr\\
	=&\intrd[\cn(t-\epsilon,z;t,x)\cm(t-\epsilon,z;s,y)-\cn(s+\epsilon,z;t,x)\cm(s+\epsilon,z;s,y)]dz\\
	&+\int_{s+\epsilon}^{t-\epsilon}\intrd [-\partial_r\cn(r,z;t,x)-\nu\Delta_z\cn(r,z;t,x)]\cm(r,z;s,y)dzdr.
	\end{align*}
	Using the identity \eqref{eq:leraymatrixibp} followed by an integration by parts we get 
	\begin{align*}
	&\int_{s+\epsilon}^{t-\epsilon}\intrd \cn(r,z;t,x)\mpp_z^*[(\bb(r,z)\cdot\nabla_z)\cm^*(r,z;s,y)]dzdr\\
	=&\int_{s+\epsilon}^{t-\epsilon}\intrd \mpp_z[\cn(r,z;t,x)](\bb(r,z)\cdot\nabla_z)\cm(r,z;s,y)dzdr\\
	=&-\int_{s+\epsilon}^{t-\epsilon}\intrd [(\bb(r,z)\cdot\nabla_z)\mpp_z[\cn(r,z;t,x)]]\cm(r,z;s,y)dzdr,
	\end{align*}
	so that 
	\begin{align*}
	&0=\int_{s+\epsilon}^{t-\epsilon}\intrd \cn(r,z;t,x)[\partial_r\cm(r,z;s,y)-\nu\Delta_z\cm(r,z;s,y)+\mpp_z^*[(\bb(r,z)\cdot\nabla_z)\cm^*(r,z;s,y)]]dzdr\\
	&=\intrd[\cn(t-\epsilon,z;t,x)\cm(t-\epsilon,z;s,y)-\cn(s+\epsilon,z;t,x)\cm(s+\epsilon,z;s,y)]dz\\
	&+\int_{s+\epsilon}^{t-\epsilon}\intrd [\underbrace{-\partial_r\cn(r,z;t,x)-\nu\Delta_z\cn(r,z;t,x)-(\bb(r,z)\cdot\nabla_z)\mpp_z[\cn(r,z;t,x)]}_{=0}]\cm(r,z;s,y)dzdr	\\
	&=\intrd[\cn(t-\epsilon,z;t,x)\cm(t-\epsilon,z;s,y)-\cn(s+\epsilon,z;t,x)\cm(s+\epsilon,z;s,y)]dz,
	\end{align*}
whence
	\[
	\intrd\underbrace{\cn(t-\epsilon,z;t,x)}_{\approx\Psi(\epsilon,x-z)\ci}\cm(t-\epsilon,z;s,y)dz=\intrd\cn(s+\epsilon,z;t,x)\underbrace{\cm(s+\epsilon,z;s,y)}_{\approx\Psi(\epsilon,z-y)\ci}dz.
	\]
	If $\cv$ is as defined in \eqref{eq:defVmatrix} and $\cq$ is as defined in \eqref{eq:defQmatrix} then $\cm=\Psi\ci+\cv$ and $\cn=\Psi\ci+\cq$, whence:
	\begin{align*}
	&\intrd \cn(t-\epsilon,z;t,x)\cm(t,z;s,y)dz=\intrd\Psi(\epsilon,x-z)\cm(t,z;s,y)dz+\intrd \cq(t-\epsilon,z;t,x)\cm(t,z;s,y)dz\\
	&=\intrd\Psi(\epsilon,x-z)\Psi(t-s,z-y)\ci dz+\intrd\Psi(\epsilon,z-x)\cv(t,z;s,y)dz+\intrd \cq(t-\epsilon,z;t,x)\cm(t,z;s,y)dz\\
	&=\Psi(t-s+\epsilon,x-y)\ci+\underbrace{\intrd\Psi(\epsilon,z-x)\cv(t,z;s,y)dz}_{I_\epsilon(t,x;s,y)}+\underbrace{\intrd \cq(t-\epsilon,z;t,x)\cm(t,z;s,y)dz}_{R_\epsilon(t,x;s,y)},
	\end{align*}
	making 
	\begin{align*}
	\intrd\cn(t-\epsilon,z;t,x)\cm(t-\epsilon,z;s,y)dz=&\Psi(t-s+\epsilon,x-y)\ci+I_\epsilon(t,x;s,y)+R_\epsilon(t,x;s,y)\\
	&+\intrd\cn(t-\epsilon,z;t,x)[\cm(t-\epsilon,z;s,y)-\cm(t,z;s,y)]dz
	\end{align*}
	It should be clear from \eqref{eq:maingradQbd} and the approximate-identity property of the heat kernel that $I_\epsilon$ converges to $\cv(t,x;s,y)$ as $\epsilon$ goes to $0^+$: indeed, \eqref{eq:maingradQbd} implies $\|D_x \cv(t,\cdot;s,\cdot)\|_{L^{\infty}}\leq C_{\nu,\bb}\nu^{-(d+1)/2}(t-s)^{\gamma-(d+1)/2}K(t-s)$ and so
	\begin{align*}
	|I_\epsilon(t,x;s,y)-\cv(t,x;s,y)|&\leq \intrd \Psi(\epsilon,z-x)|\cv(t,z;s,y)-\cv(t,x;s,y)|dz\\
	&\leq C_{\nu,\bb}\nu^{-\frac{d+1}{2}}(t-s)^{\gamma-\frac{d+1}{2}}K(t-s)\intrd |x-z|\Psi(\epsilon,x-z)dz\leq \epsilon^{1/2}E(t-s),
	\end{align*}
	for some $E$. On the other hand, utilizing \eqref{eq:mainQbd22}, $|\cq(s,y;t,x)|\lesssim C_{\nu,\bb}(t-s)^\gamma K(t-s)\sqrt{\nu(t-s)}\cb_{d+1}(t-s,x-y)$, we get upon using \eqref{eq:maincmbd} $|\cm(t,x;s,y)|\lesssim K(t-s) \sqrt{\nu(t-s)}\cb_{d+1}(t-s,x-y)$ together with $\|\cb_{d+1}(\tau,\cdot)\|_{L^1}\leq C_d(\nu\tau)^{-1/2}$:
	\begin{align*}
	|R_\epsilon(t,x;s,y)|\leq &\sqrt{\nu}C_{\nu,\bb}\epsilon^{\gamma+\frac{1}{2}}K(\epsilon)\intrd \cb_{d+1}(\epsilon,z-x)|\cm(t,z;s,y)|dz\leq \epsilon^{\gamma}E(t-s),
	\end{align*}
	and taking advantage of \eqref{eq:mainholdtcmbd} with, say, $\rho=\gamma/2$ together with \eqref{eq:mainQbd22} gives
	\[
	\left|\intrd\cn(t-\epsilon,z;t,x)[\cm(t-\epsilon,z;s,y)-\cm(t,z;s,y)]dz\right|\leq \epsilon^{\gamma/2}E(t-s)
	\]
	for some potentially different $E$. This allows us to conclude that for every $0\leq s<t\leq T$ and every $x,y\in\rd$ we have
	\begin{equation}\label{eq:upperEndpoint}
		\lim_{\epsilon\rightarrow 0^+}\intrd \cn(t-\epsilon,z;t,x)\cm(t-\epsilon,z;s,y)dz=\Psi(t-s,x-y)\ci+\cv(t,x;s,y)=\cm(t,x;s,y).
	\end{equation}
	In an entirely analogous fashion, we can prove 
	\begin{equation}\label{eq:lowerEndpoint}
	\lim_{\epsilon\rightarrow 0^+}\intrd\cn(s+\epsilon,z;t,x)\cm(s+\epsilon,z;s,y)dz=\Psi(t-s,x-y)\ci+\cq(s,y;t,x)=\cn(s,y;t,x),
	\end{equation}
	which means that $\cm(t,x;s,y)=\cn(s,y;t,x)$, and so for fixed $(t,x)$, $\cm$ satisfies the backward (adjoint) equation \eqref{eq:PDEbackward} in the $(s,y)$ variables. Moreover, we get the second half of \eqref{eq:maingradcmbd}-\eqref{eq:mainholdgradycmbd} involving continuity estimates on derivatives with respect to the $y$ variable via \eqref{eq:maingradQbd22}-\eqref{eq:maingradQholdybd22}.

	Before proving the self-generating (semigroup) property \eqref{eq:semigroup}, we address Remark \ref{rmk:rmk2}. Assuming $\cf$ is smooth enough, we can show that 
	\begin{align*}
	&\frac{\partial}{\partial_t}\left[\int_s^t\intrd\cm(t,x;r,\sigma)\cf(r,\sigma)d\sigma dr\right]=\cf(t,x)+\int_s^t\intrd \partial_t\cm(t,x;r,\sigma)\cf(r,\sigma)d\sigma dr,
	\end{align*}
	where the volume potential is understood as in the proof of Theorem \ref{thm:exisIE} (it is well-defined if, for example, $\cf$ is H\"older continuous, or has sufficiently high Lebesgue regularity in order to apply parabolic Calder\'{o}n--Zygmund theory \cite{FR1966,Jones1964} and/or maximal parabolic regularity \cite{LSUbook1968, Krylov2001}). Thus, if $\cu$ is as defined in \eqref{eq:matrixusol} and $\cu^*$ is the transpose, then 
	\begin{align*}
	\partial_t\cu^*(t,x)-\nu\Delta\cu^*(t,x)=&\intrd \cu_0^*(\sigma)[\partial_t-\nu\Delta_x]\cm^*(t,x;s,\sigma)d\sigma+\cf^*(t,x)\\
	&+\int_s^t\intrd \cf^*(r,\sigma)[\partial_t-\nu\Delta_x]\cm^*(t,x;r,\sigma)d\sigma dr.
	\end{align*}
	Using \eqref{eq:PDEforward} and \eqref{eq:lerayprodmat}, we observe that 
	\begin{align*}
	&\intrd \cu_0^*(\sigma)[\partial_t-\nu\Delta_x]\cm^*(t,x;s,\sigma)d\sigma=-\intrd \cu_0^*(\sigma)\mpp_x[(\bb(t,x)\cdot\nabla _x)\cm^*(t,x;s,\sigma)]d\sigma\\
	&=-\mpp_x\left[(\bb(t,x)\cdot\nabla_x)\intrd \cu_0^*(\sigma)\cm^*(t,x;s,\sigma)d\sigma\right],
	\end{align*}
	and analogously 
	\[
	\int_s^t\intrd \cf^*(r,\sigma)[\partial_t-\nu\Delta_x]\cm^*(t,x;r,\sigma)d\sigma dr=-\mpp_x\left[(\bb(t,x)\cdot\nabla_x)\int_s^t\intrd \cf^*(r,\sigma)\cm^*(t,x;r,\sigma)d\sigma dr\right],
	\]
	which means $\partial_t\cu^*(t,x)-\nu\Delta \cu^*(t,x)+\mpp\left[(\bb(t,x)\cdot\nabla)\cu^*(t,x) \right]=\cf^*(t,x)$, and hence taking the transpose while keeping in mind $\mpp^*M^*\neq \mpp M$, we see that $\cu$ solves \eqref{eq:pdeusol}. The fact that $\cm=\Psi\ci+\cv$, with $\cv\rightarrow0$ as $t\rightarrow s^+$ in some Lebesgue norm, tells us that $\cu(t,\cdot)$ converges to $\cu_0$ (in the same Lebesgue norm) as $t\rightarrow s^+$, whence \eqref{eq:ICusol}. An analogous argument gives \eqref{eq:pdewsol}-\eqref{eq:ICwsol}, except we need not to consider $\cu^*$ in this case as multiplication is done from the left, \eqref{eq:matrixwsol}, so we may apply \eqref{eq:lerayprodmat} directly. As for \eqref{eq:defustatement}, we observe that using \eqref{eq:lerayproductvect}
	\[
	\intrd\mpp_x^*\left[(\bb(t,x)\cdot\nabla_x)\cm^*(t,x;s,y)\right]\bu_0(y)dy=\mpp_x\left[(\bb(t,x)\cdot\nabla_x)\intrd\cm(t,x;s,y)\bu_0(y)dy\right],
	\]
	and the same argument for the volume potential involving $\bff$ in \eqref{eq:defustatement} giving us \eqref{eq:defpmainthm} and \eqref{eq:pdemainthm}. Convergence to the initial data \eqref{eq:icdatamainthm} follows through from the bound \eqref{eq:mainQbd}, the assumption $\bu_0\in L^{q_0}$ where $\gamma>d/(2q_0)$, and heat kernel properties. If instead of $\cu_0$ and $\cf$ being matrices we have vector fields $\bu_0$ and $\bff$, we apply an analogous argument except we utilize \eqref{eq:lerayproductvect}, leading to \eqref{eq:defpmainthm}-\eqref{eq:icdatamainthm}. Finally, to prove \eqref{eq:semigroup}, we let $s$ and $r$ be chosen such that $0\leq s<r<T$, and define
	\[
	\widetilde{\cm}(t,x;s,y):=\intrd \cm(t,x;r,\sigma)\cm(r,\sigma;s,y)d\sigma,\quad \forall(t,x)\in(r,T]\times\rd.
	\]
	By what was just proven (Remark \ref{rmk:rmk2}) and continuity properties of $\cm$, $\widetilde{\cm}$ solves 
	\begin{align*}
	&\partial_t\widetilde{\cm}(t,x;s,y)-\nu\Delta_x\widetilde{\cm}(t,x;s,y)+\mpp_x^*\left[(\bb(t,x)\cdot\nabla_x) \widetilde{\cm}^*(t,x;s,y)\right]=0,\quad (t,x)\in(r,T]\times\rd,\\
	&\lim_{t\rightarrow r^+}\widetilde{\cm}(t,x;s,y)=\cm(r,x;s,y),
	\end{align*}
with the convergence being justified by a similar proof of \eqref{eq:upperEndpoint}-\eqref{eq:lowerEndpoint}. This means that if we let $\bw:\rd\rightarrow\rd$ be any smooth compactly supported vector field, and let $\ba:(r,T]\times\rd\rightarrow\rd$ be defined by 
\[
\ba(t,x):=\intrd \widetilde{\cm}(t,x;s,y)\bw(y)dy-\intrd \cm(t,x;s,y)\bw(y)dy
\] 
then $\displaystyle{\lim_{t\rightarrow r^+}\ba(t,x)=0}$ (strongly in $L^q$ provided $q$ is sufficiently large) and 
	\begin{align*}
	&\partial_t\ba(t,x)-\nu\Delta\ba(t,x)+\mpp[(\bb(t,x)\cdot\nabla)\ba(t,x)]=0.
	\end{align*}
	If $\bb\in X_\alpha$, with $X_\alpha$ as in \eqref{eq:extraregb}, then the PDE holds true almost everywhere, and moreover, each term in the PDE is at least $L^2$ in space for almost every $t$. This means we can rigorously show that the divergence of $\ba$ solves the heat equation with homogeneous data, so that $\ba$ is always divergence-free, and consequently, we may rigorously justify taking inner products in $L^2$ to get $\|\ba(t,\cdot)\|_{L^2}=0$ for every $t\in[r,T]$. As such, for any $s,r$ chosen such that $0\leq s<r<T$, we have
	\[
	\intrd \widetilde{\cm}(t,x;s,y)\bw(y)dy=\intrd \cm(t,x;s,y)\bw (y)dy, \quad \forall (t,x)\in[r,T]\times\rd,
	\]
for every smooth, compactly supported vector field $\bw$. From here, standard analysis arguments tell us that $\widetilde{\cm}(t,x;s,y)=\cm(t,x;s,y)$, whence \eqref{eq:semigroup}, under the additional assumption $\bb\in X_\alpha$, with $X_\alpha$ as in \eqref{eq:extraregb}. In the general case when $\bb\in L_t^pL_x^q$, we first approximate $\bb$ by a smooth function $\bb_\epsilon$, prove the identity \eqref{eq:semigroup} under such an assumption, and then pass to the limit via a strategy similar to the one described in the proof of Theorem \ref{thm:exisIE} (see discussion before and after \eqref{eq:cmeps}). A different proof was suggested upon asking generative AI software to audit this manuscript: inspired by the calculations used to show that $\cm$ obeys the backward equation \eqref{eq:PDEbackward}, GPT-6.2 Astra observed that if 
\[
I(r):=\intrd \cm(t,x;r,z)\cm(r,z;s,y)dz,\quad r\in (s,t),
\] 
then we may repeat the calculations done a few pages back (where one of the $\cm$ factors was in fact $\cn$) to show that $I'(r)=0$. It follows that $I(r)$ is a constant regardless of the value of $r\in(s,t)$. In particular,
\[
\forall r\in(s,t),\quad I(r)=\lim_{\delta\rightarrow s^+}\intrd \cm(t,x;\delta,z)\cm(\delta,z;s,y)dz=\cm(t,x;s,y),
\]
where the calculations used for justifying \eqref{eq:upperEndpoint}-\eqref{eq:lowerEndpoint} also justify this last equality.
\end{proof}

\subsection{Bounding the Fundamental Solutions}
Let us now turn our attention to the classical drift-diffusion problem,
\begin{align*}
&\partial_t \bu -\nu\Delta \bu+(\bb(t,x)\cdot\nabla)\bu(t,x)=\bff(t,x),\\
&\bu(0,x)=\bu_0(x).
\end{align*}
The existence of a fundamental solution $Z=Z(t,x;s,y)=\Psi(t-s,x-y)+V(t,x;s,y)$ that satisfies 
\begin{align*}
&\partial_tZ(t,x;s,y)-\nu\Delta_xZ(t,x;s,y)+(\bb(t,x)\cdot\nabla_x)Z(t,x;s,y)=0,\\
&-\partial_s Z(t,x;s,y)-\nu \Delta_yZ(t,x;s,y)-\text{div}(\bb(s,y)) Z(t,x;s,y)-\bb(s,y)\cdot\nabla_yZ(t,x;s,y)=0,\\
&\lim_{t\rightarrow s^+}Z(t,x;s,y)=\lim_{s\rightarrow t^-}Z(t,x;s,y)=\delta(x-y),
\end{align*}
 in this case is classical under the assumption that the drift is sufficiently smooth, see \cite{Friedmanbook1964,IKO1962,LSUbook1968}. We show that the fundamental solution obeys a priori H\"older bounds depending only on supercritical LPS norms of the drift. This will be done by a duality argument: observe that for each fixed $(t,x)\in(0,T]\times\rd$, the volume potential $V(t,x;\cdot,\cdot)$ satisfies 
 \[
-\partial_sV(t,x;s,y)-\nu\Delta_y V
(t,x;s,y)-\divv_y\left(\bb(s,y)V(t,x;s,y)\right)=\divv_y\left(\bb(s,y)\Psi(t-s,x-y)\right),\ (s,y)\in[0,t)\times\rd.
 \] 
 In particular, the difference $V(t,x+h;s,y)-V(t,x;s,y)$ satisfies the exact same PDE, except that the right-hand side becomes a finite difference in $x$ involving the heat kernel. From here, we simply measure the evolution of the $L^{q^*}$ norm (in the $y$ variable) of this difference by standard techniques. This requires the forcing term itself to be in $L^{q^*}_y$, and since the forcing term involves finite differences of the heat kernel, we quickly realize that we cannot have $q^*$ be too large. 
 
From the decomposition $Z=\Psi+V$, where $V$ is the corrective volume potential, we see that (assuming $f=0$ for simplicity)
\[
u(t,x):=\intrd Z(t,x;0,y)u_0(y)dy=\intrd \Psi(t,x-y)u_0(y)dy+\intrd V(t,x;0,y)u_0(y)dy
\] 
solves the drift-diffusion equation. Consequently, if $u_0\in L^{q_0}(\rd)$ with a sufficiently large $q_0$ (making its conjugate $q^*$ close to 1), then the solution would experience parabolic regularity: it belongs to the space $L_t^{p'}C_x^{0,\beta}$ for certain values of $p'$ and $\beta$ provided the drift $\bb\in L_t^pL_x^{q}$: it belongs in the supercritical regime. This is now made rigorous.
\begin{thm}\label{thm:DDmainest}
Let $d\geq 2$, let $\beta\in[0,1)$, $q_d\in(d/2,\infty]$, $q\in(d,\infty]$, and $q_0\in(d,\infty]$ be chosen such that 
\[
\alpha_0:=\frac{d}{2}\left(\frac{1}{q_0}+\frac{1}{q_d}\right)+\frac{\beta}{2}<1,\quad \alpha_1:=\frac{d}{2}\left(\frac{1}{q_0}+\frac{1}{q}\right)+\frac{\beta+1}{2}<1,
\]
and let $\bb:[0,T]\times\rd\rightarrow\rd$ be a given smooth vector field that is bounded with bounded H\"older norms such that $\bb(t,\cdot)\in L^q(\rd)$ and $\nabla\cdot \bb(t,\cdot)\in L^{q_d}(\rd)$. Let $L_{t,x}:=\partial_t-\nu\Delta+\bb\cdot\nabla$ be the associated transport-diffusion operator, let $Z(t,x;s,y)=\Psi(t-s,x-y)+V(t,x;s,y)$ be the associated fundamental solution, and define
\[
G(s,t):=\int_s^t\left[(\nu(t-r))^{-\alpha_0}\|\nabla\cdot \bb(r,\cdot)\|_{L^{q_d}}+(\nu(t-r))^{-\alpha_1}\|\bb(r,\cdot)\|_{L^{q}}\right]dr,\quad 0\leq s<t\leq T.
\]
It follows that there exists a positive constant $C=C(d,\beta,q_0,q,q_d)$ depending only on $d$, $\beta$, $q$, $q_d$, and $q_0$ such that for any $0\leq s<t\leq T$ and any $x_0,x_1\in\rd$ we have 
\begin{align}
	&\|V(t,x_0;s,\cdot)-V(t,x_1;s,\cdot)\|_{L^{q^*}}\leq C|x_0-x_1|^{\beta}G(s,t)\exp\left(\frac{1}{q_0}\int_s^t\|\nabla\cdot \bb(r,\cdot)\|_{L^{\infty}}dr\right),
\end{align}
where $q^*$ is the H\"older conjugate to $q_0$.
\end{thm}
\begin{proof}
Assuming $\bb$ is smooth and bounded with bounded H\"older norms, recall that $V(t,x;s,y)$ takes the form of a volume potential \cite{LSUbook1968}:
\begin{equation}\label{FSdensity}
	V(t,x;s,y)=\int_s^t\intrd \Psi(t-r,x-\mu)P(r,\mu;s,y)d\mu dr,\quad |P(r,\mu;s,y)|\leq \frac{C_B\exp\left(-\frac{c_B|\mu-y|^2}{r-s}\right)}{(r-s)^{\frac{d+1}{2}}}.
\end{equation}
The constants $c_B$ and $C_B$ in \eqref{FSdensity} depend on subcritical norms of the drift, so we avoid using that bound to control $V$. However, a straightforward calculation utilizing \eqref{FSdensity} reveals that $\|V(t,x;s,\cdot)\|_{L^{q^*}}\lesssim (t-s)^{\frac{1}{2}-\frac{d}{2}\left(1-\frac{1}{q^*}\right)}$, from which we have $\|V(t,x;t^-,\cdot)\|_{L^{q^*}}=0$ (understood as a limit as $s$ increases to $t$) provided $q^*\in[1,d/(d-1))$, which will be the case provided $q_0>d$ (as $q^*$ is its H\"older conjugate). Recall that for fixed $(t,x)\in(0,T]\times\rd$, $Z(t,x;\cdot,\cdot)$ satisfies the adjoint PDE backwards in time on $(r,y)\in[0,t)\times\rd$, and thus $V$ solves:
\begin{align*}
	&-\partial_rV(t,x;r,y)-\nu\Delta_y V(t,x;r,y)-\text{div}_y\left(\bb(r,y)V(t,x;r,y)\right)=\text{div}_y\left(\bb(r,y)\Psi(t-r,x-y)\right),\nonumber\\
	&\lim_{r\rightarrow t^-}\intrd |V(t,x;r,y)|^{q^*}dy=0,\quad \forall q^*\in[1,d/(d-1)),\ x\in\rd,\label{ncpf3.2}
\end{align*}
so that given $x_0\neq x_1$, if we set $\cw(t;r,y):=V(t,x_0;r,y)-V(t,x_1;r,y)$ we see that $\cw$ solves 
\[
-\partial_r\cw(t;r,y)-\nu\Delta_y \cw(t;r,y)-\text{div}_y\left(\bb(r,y)\cw(t;r,y)\right)=\text{div}_y\left[\bb(r,y)(\Psi(t-r,x_0-y)-\Psi(t-r,x_1-y))\right].
\]
Approximating the function $\phi(\rho):=|\rho|^{{q^*}}$, $\rho\in\rone$, by a convex smooth function if necessary (possible since $q^*\geq 1$), we see that if $f(r):=\|\cw(t;r,\cdot)\|_{L^{q^*}}^{q^*}$, we get upon integration by parts: 
\begin{align*}
&f'(r)+(q^*-1)\|\nabla\cdot \bb(r,\cdot)\|_{L^{\infty}}	f(r)\\
&\geq -q^*\intrd |\nabla \cdot \bb(r,y)||\Psi(t-r,x_0-y)-\Psi(t-r,x_1-y)||\cw(t;r,y)|^{q^*-1}dy\\
&\quad -q^*\intrd |\bb(r,y)||\nabla_y \Psi(t-r,x_0-y)-\nabla_y\Psi(t-r,x_1-y)||\cw(t;r,y)|^{q^*-1}dy
\end{align*}
Notice that by assumption we have 
\[
\frac{1}{q_0}+\frac{1}{q_d}<1,\quad \frac{1}{q_0}+\frac{1}{q}<1,\implies \frac{1}{q_d}<\frac{1}{q^*},\quad \frac{1}{q}<\frac{1}{q^*}
\]
so that if we choose $q_1$ and $q_2$ such that  $1/q_1=1/q^*-1/q_d$ and $1/q_2=1/q^*-1/q$, H\"older's inequality renders
\begin{align*}
&f'(r)+(q^*-1)\|\nabla\cdot \bb(r,\cdot)\|_{L^{\infty}}	f(r)\\
&\geq -q^*\|\nabla\cdot \bb(r,\cdot)\|_{L^{q_d}}\|\Psi(t-r,x_0-\cdot)-\Psi(t-r,x_1-\cdot)\|_{L^{q_1}}f^{\frac{q^*-1}{q^*}}(r)\\
&-q^*\|\bb(r,\cdot)\|_{L^{q}}\|\nabla\Psi(t-r,x_0-\cdot)-\nabla \Psi(t-r,x_1-\cdot)\|_{L^{q_2}}f^{\frac{q^*-1}{q^*}}(r),
\end{align*}
Recall that for the heat kernel we have estimates analogous to \eqref{eq:holdxosn}, except with Gaussian decay and a fixed dilation $B>1$:
\[
|\partial^m_x\Psi(\tau,y_0)-\partial^m_x\Psi(\tau,y_1)|\leq \frac{C|y_0-y_1|^\alpha}{(\nu\tau)^{\frac{|m|+\alpha}{2}}}\left[\Psi(B\tau,y_0)+\Psi(B\tau,y_1)\right]
\]
giving us
\begin{align*}
	&\|\Psi(t-r,x_0-\cdot)-\Psi(t-r,x_1-\cdot)\|_{L^{q_1}}\leq \frac{C|x_0-x_1|^{\beta}}{(\nu(t-r))^{\frac{\beta}{2}+\frac{d}{2}\left(1-\frac{1}{q_1}\right)}}=C|x_0-x_1|^{\beta}(\nu(t-r))^{-\alpha_0}\\
	&\|\nabla \Psi(t-r,x_0-\cdot)-\nabla\Psi(t-r,x_1-\cdot)\|_{L^{q_2}}\leq \frac{C|x_0-x_1|^{\beta}}{(\nu(t-r))^{\frac{\beta+1}{2}+\frac{d}{2}\left(1-\frac{1}{q_2}\right)}}=C|x_0-x_1|^{\beta}(\nu(t-r))^{-\alpha_1},
\end{align*}
whence integrating the following inequality from $r=s$ to $r=t$ yields the claimed bound:
\begin{align*}
&f'(r)+(q^*-1)\|\nabla\cdot \bb(r,\cdot)\|_{L^{\infty}}f(r)\\
&\geq-C|x_0-x_1|^{\beta}\left[(\nu(t-r))^{-\alpha_0}\|\nabla\cdot \bb(r,\cdot)\|_{L^{q_d}}+(\nu(t-r))^{-\alpha_1}\|\bb(r,\cdot)\|_{L^{q}}\right]f^{\frac{q^*-1}{q^*}}(r).
\end{align*}
\end{proof}

Let us try doing something similar for the fundamental solution $\cm$ associated with the operator $\ml_{t,x}:=\partial_t-\nu\Delta_x+\mpp^*[(\bb(t,x)\cdot\nabla_x)^*]$ (whose adjoint is $\ca_{s,y}:=-\partial_s-\nu\Delta_y-(\bb(s,y)\cdot\nabla_y)\mpp_y$). Using the decomposition $\cm=\Psi\ci+\cv$, we see that $d_h(t,x;s,y):=\cv(t,x+h;s,y)-\cv(t,x;s,y)$ solves
\[
-\partial_s d_h-\nu\Delta_y d_h-(\bb(s,y)\cdot\nabla_y)(\mpp_y d_h)=(\bb(s,y)\cdot\nabla_y)[\co(t-s,x+h-y)-\co(t-s,x-y)].
\]
The singularity in the forcing term is of the same order as that associated with the classical drift-diffusion problem. As such, we can only afford doing energy estimates in $L^{q^*}$ where 
\[
\frac{d}{2}\left(1-\frac{1}{q^*}\right)+\frac{d}{2q}+\frac{\beta+1}{2}<1.
\]
Even though the forcing term can be handled in pretty much the same way as before, the challenge comes from the nonlocality of the Leray projection. One could, as a first step, try controlling $\mpp_y d_h$, that is, apply $\mpp_y$ to the PDE that $d_h$ obeys, and then try to bound $\|\mpp_y d_h\|_{L^{q^*}_y}$. Unless $q^*=2$, this is a highly non-trivial task. The singularity in the forcing term is too strong when $q^*=2$, and so we run into a roadblock. The only thing we are able to do is obtain estimates by duality and a straightforward application of Duhamel's principle, as described in the introduction.
\begin{thm}\label{thm:NSEmainest}
Let $d\in\{2,3\}$, $\bb:[0,T]\times\rd\rightarrow\rd$ be a given vector field satisfying the hypotheses of Theorem \ref{thm:mainTHM} and let $\cm=\cm(t,x;s,y)$ be the fundamental solution associated with $\ml_{t,x}$, decomposed as $\cm=\Psi\ci+\cv$ given by Theorem \ref{thm:mainTHM}. Let $q_0\in(d,\infty)$, $q_1>2d/(4-d)$, and $\beta\in(0,1)$ be chosen such that 
\begin{equation}\label{eq:param}
\alpha_0:=\frac{d}{2}\left(\frac{1}{q_0}+\frac{1}{q_1}\right)+\frac{\beta+1}{2}<1,\quad \alpha_1:=\frac{d}{2}\left(\frac{1}{2}+\frac{1}{q_1}\right)+\frac{\beta}{2}<1,
\end{equation}
and assume further that $\bb\in L_t^\infty L_x^2\cap L_t^2 L_x^{q_1}$. It follows that there exists a constant $C>0$ depending only on $d$, $q_0$, $q_1$, and $\beta$ (but is otherwise independent of $\nu$, $\bb$, and $T$) such that for any fixed $s\in[0,T]$ and any vector field $\bw(t;s,\cdot)\in L^{q_0}(\mathbb{R}^d)\cap L^2(\rd)$, we may find a $\Gamma_\bw(\cdot,s):[s,T]\rightarrow [0,\infty)$ such that 
\[
\int_s^r\Gamma_\bw^2(\tau,s)d\tau\leq C\nu^{-\frac{d}{q_0}-2}\|\bb\|_{L^{\infty}_tL_x^2}^2(r-s)^{1-\frac{d}{q_0}}\|\bw(t;s,\cdot)\|_{L^{q_0}}^2, \quad \forall r\in[s,t],
\]
and for which the following bound holds true for every $0\leq s<t\leq T$ and every $x,h\in\mathbb{R}^d$
\begin{align}
	&\left|\int_{\rd}\left[\cv(t,x+h;s,y)-\cv(t,x;s,y)\right]\bw(t;s,y)dy\right|\nonumber\\
	&\leq C|h|^\beta\int_s^t\left[\|\bw(t;s,\cdot)\|_{L^{q_0}}(\nu(t-r))^{-\alpha_0}+(\nu(t-r))^{-\alpha_1}\Gamma_{\bw}(r,s)\right]\|\bb(r,\cdot)\|_{L^{q_1}}dr.
\end{align}
In particular, for any $1\leq p<\min\{1/\alpha_0,1/\alpha_1\}$ there exists $C_p>0$ such that for any fixed $s\in[0,T)$, given any vector field that is independent of $t$, $\bw(s,\cdot)\in L^{q_0}(\rd)\cap L^2(\rd)$, if  
\[
\bv(t,x;s):=\intrd \cv(t,x;s,y)\bw(s,y)dy,\quad (t,x)\in(s,T]\times\rd,
\] 
then 
\begin{equation}
	[\bv(\cdot,\cdot;s)]_{L_t^p\dot{C}_x^{0,\beta}}\leq C_p(T-s)^{\frac{1}{p}-\alpha_0} \left[\nu^{-\alpha_0}\|\bb\|_{L^1_tL^{q_1}_x}+\frac{(T-s)^{1-\frac{d}{4}}}{\nu^{\alpha_1+1+\frac{d}{2q_0}}}\|\bb\|_{L^{\infty}_tL^2_x}\|\bb\|_{L^2_tL^{q_1}_x}\right]\|\bw(s,\cdot)\|_{L^{q_0}}.
\end{equation}
\end{thm}
\begin{proof}
Recall that for fixed $(s,y)$, 
\begin{align*}
&\partial_t\cv-\nu\Delta_x\cv+\mpp_x^*[(\bb(t,x)\cdot\nabla_x )\cv^*]=-\mpp_x^*[(\bb(t,x)\cdot\nabla_x )\Psi(t-s,x-y)\ci^*],\quad (t,x)\in(s,T]\times\rd\\
&\cv(s,x;s,y)=0,
\end{align*}
and analogously for every fixed $(t,x)$, we have 
\begin{align*}
&-\partial_s\cv-\nu\Delta_y\cv-(\bb(s,y)\cdot\nabla_y)\mpp_y\cv=(\bb(s,y)\cdot\nabla_y) \co(t-s,x-y),\quad (s,y)\in[0,t)\times\rd\\
&\cv(t,x;t,y)=0.
\end{align*}
Fix $t\in(0,T]$ and $s\in [0,t)$, let $\bw(t;s,\cdot)\in L^{q_0}\cap L^2$ with $q_0>d$, define $\bmm_{\bw}:[s,t]\times\rd\rightarrow\rd$ by 
\[
\bmm_{\bw}(r,x;s):=\int_{\rd}\cv(r,x;s,y)\bw(t;s,y)dy,\quad (r,x)\in(s,t]\times\rd,
\] 
and notice that $\bmm_{\bw}(s,x;s)=0$, and that by virtue of \eqref{eq:lerayproductvect} $\bmm_{\bw}$ solves 
\[
\partial_r\bmm_{\bw}-\nu\Delta_x\bmm_{\bw}+\mathbb{P}_x[(\bb(r,x)\cdot\nabla)\bmm_{\bw}]=-\mathbb{P}_x\left[(\bb(r,x)\cdot\nabla_x)\int_{\rd}\Psi(r-s,x-y)\bw(t;s,y)dy \right],
\]
for $(r,x)\in(s,t]\times\rd$. Observe that the divergence of $\bmm_{\bw}$ evolves according to the heat equation, with homogeneous initial data and zero forcing. Thus, $\bmm_{\bw}$ is divergence free, \emph{regardless of whether $\bw$ is divergence free or not}, and so upon taking inner products with $\bmm_{\bw}$, integrating, and using $\mpp_x[\bmm_{\bw}]=\bmm_{\bw}$:
\[
\frac{1}{2}\frac{d}{dr}\|\bmm_{\bw}(r,\cdot;s)\|_{L^2}^2+\nu\|\nabla_x\bmm_{\bw}(r,\cdot;s)\|_{L^2}^2=-\int_{\rd}(\bb(r,x)\cdot\nabla_x)\left[\int_{\rd}\Psi(r-s,x-y) \bw(t;s,y)dy\right]\cdot \bmm_{\bw}(r,x;s)dx
\]
In what follows, $C>0$ will always denote a dimensionless constant depending only on the parameters in \eqref{eq:param}. An application of H\"older's inequality with $q^*$ being determined by $1/q^*:=1-1/q_0$ renders:
\begin{align*}
&-\int_{\rd}(\bb(r,x)\cdot\nabla_x)\left[\int_{\rd}\Psi(r-s,x-y) \bw(t;s,y)dy\right]\cdot \bmm_{\bw}(r,x;s)dx\\
&\leq C\|\bw(t;s,\cdot)\|_{L^{q_0}}(\nu(r-s))^{-\frac{d}{2}\left(1-\frac{1}{q^*}\right)-\frac{1}{2}}\int_{\rd}|\bb(r,x)||\bmm_{\bw}(r,x;s)|dx\\
&\leq C\|\bw(t;s,\cdot)\|_{L^{q_0}}(\nu(r-s))^{-\frac{d}{2q_0}-\frac{1}{2}}\|\bb(r,\cdot)\|_{L^2}\|\bmm_{\bw}(r,\cdot;s)\|_{L^2}.
\end{align*}
Setting $f(r):=\|\bmm_\bw(r,\cdot;s)\|_{L^2}^2$ we get 
\begin{equation}\label{eq:calcmw}
f'(r)+\nu\|\nabla_x \bmm_{\bw}(r,\cdot;s)\|_{L^2}^2\leq C\|\bw(t;s,\cdot)\|_{L^{q_0}}\|\bb\|_{L^{\infty}_tL_x^2}(\nu(r-s))^{-\frac{d}{2q_0}-\frac{1}{2}}f^{1/2}(r),
\end{equation}
for some $C>0$, whence upon dropping the $\|\nabla_x\bmm_{\bw}(r,\cdot;s)\|_{L^2}$ term and integrating we get 
\[
\|\bmm_{\bw}(\tau,\cdot;s)\|_{L^2}\leq C\nu^{-\frac{d}{2q_0}-\frac{1}{2}}\|\bw(t;s,\cdot)\|_{L^{q_0}}\|\bb\|_{L^{\infty}_tL_x^2}(\tau-s)^{\frac{1}{2}-\frac{d}{2q_0}},\quad \forall \tau\in[s,t],
\]
and substituting this bound back into \eqref{eq:calcmw} we obtain
\[
f'(\tau)+\nu\|\nabla_x \bmm_{\bw}(\tau,\cdot;s)\|_{L^2}^2\leq C\nu^{-\frac{d}{q_0}-1}\|\bw(t;s,\cdot)\|_{L^{q_0}}^2\|\bb\|_{L^{\infty}_tL_x^2}^2(\tau-s)^{-\frac{d}{q_0}},\quad \tau\in(s,r),
\]
so that integrating one more time yields 
\[
\nu\int_s^r\|\nabla_x \bmm_{\bw}(\tau,\cdot;s)\|_{L^2}^2d\tau\leq C\nu^{-\frac{d}{q_0}-1}\|\bw(t;s,\cdot)\|_{L^{q_0}}^2\|\bb\|_{L^{\infty}_tL_x^2}^2(r-s)^{1-\frac{d}{q_0}}.
\]
Next, notice that since $\cm$ is the fundamental solution, we have the representation 
\begin{align*}
\cv(t,x;s,y)&=\int_s^t\int_{\rd}(\bb(r,\lambda)\cdot\nabla_\lambda)\co(t-r,x-\lambda)\cm(r,\lambda;s,y)d\lambda dr\\
&=\int_s^t\int_{\rd}(\bb(r,\lambda)\cdot\nabla_\lambda)\co(t-r,x-\lambda)\left[\Psi(r-s,\lambda-y)\ci+\cv(r,\lambda;s,y)\right]d\lambda dr,
\end{align*}
valid for any $s\in[0,t)$, $t\in(s,T]$, and any $(x,y)\in\mathbb{R}^d\times\rd$. Fixing $h\in\mathbb{R}^d$ and defining 
\[
\mathcal{F}_h(t,x;r,\lambda):=(\bb(r,\lambda)\cdot\nabla_\lambda)\left[\co(t-r,x+h-\lambda)-\co(t-r,x-\lambda)\right],
\]
we see that if we multiply the difference matrix $\cv(t,x+h;s,y)-\cv(t,x;s,y)$ by the vector field $\bw(t;s,\cdot)\in L^{q_0}(\rd)$ and define
\begin{align*}
&I_1(t,x;s):=\int_{\rd}\int_s^t\int_{\rd}\mathcal{F}_h(t,x;r,\lambda)\Psi(r-s,\lambda-y) d\lambda dr\ \bw(t;s,y)dy,\\
&I_2(t,x;s)=\int_{\rd}\int_s^t\int_{\rd}\mathcal{F}_h(t,x;r,\lambda)\cv(r,\lambda;s,y) d\lambda dr\ \bw(t;s,y)dy,
\end{align*}
then we need to control $\|I_j(t,\cdot;s)\|_{L^{\infty}_x}$. For the first one, we apply H\"older's inequality (with $q^*$ being the conjugate of $q_0$) followed by Young's convolution inequality:
\begin{align*}
|I_1(t,x;s)|\leq \int_s^t\|\Psi(r-s,\cdot)*\mathcal{F}_h(t,x;r,\cdot)\|_{L^{q^*}}dr\|\bw(t;s,\cdot)\|_{L^{q_0}}\leq \|\bw(t;s,\cdot)\|_{L^{q_0}}\int_s^t\|\mathcal{F}_h(t,x;r,\cdot)\|_{L^{q^*}}dr.
\end{align*}
Observe that for any $q_1\geq q^*$, if $1/q':=1-q^*/q_1$ we get
\[
\|\mathcal{F}_h(t,x;r,\cdot)\|_{L^{q^*}}\leq \|\bb(r,\cdot)\|_{L^{q_1}}\|\nabla\co(t-r,\cdot+h)-\nabla\co(t-r,\cdot)\|_{L^{q^{*}q'}}\leq C_q|h|^\beta\|\bb(r,\cdot)\|_{L^{q_1}}(\nu(t-r))^{-\alpha_0},
\]
and as the right-hand side is independent of $x$,
\[
\|I_1(t,\cdot;s)\|_{L^{\infty}_x}\leq C\|\bw(t;s,\cdot)\|_{L^{q_0}}|h|^\beta\int_s^t\|\bb(r,\cdot)\|_{L^{q_1}}(\nu(t-r))^{-\alpha_0}dr.
\]
As for $I_2$, an integration by parts followed by an application of Fubini-Tonelli yields
\begin{align*}
&I_2(t,x;s)=-\intrd\int_s^t\int_{\rd}\left[\co(t-r,x+h-\lambda)-\co(t-r,x-\lambda)\right](\bb(r,\lambda)\cdot\nabla_\lambda)\cv(r,\lambda;s,y) d\lambda dr\ \bw(t;s,y)dy\\
&=-\int_s^t\int_{\rd}\left[\co(t-r,x+h-\lambda)-\co(t-r,x-\lambda)\right](\bb(r,\lambda)\cdot\nabla_\lambda)\left[\intrd \cv(r,\lambda;s,y)\bw(t;s,y)dy \right]d\lambda dr\\
&=-\int_s^t\int_{\rd}\left[\co(t-r,x+h-\lambda)-\co(t-r,x-\lambda)\right](\bb(r,\lambda)\cdot\nabla_\lambda)\bmm_{\bw}(r,\lambda;s)d\lambda dr
\end{align*}
where $\bmm_{\bw}$ is as defined before (with $x$ being replaced by $\lambda$). Given $q_1$, choosing $q_1^*\in[1,\infty]$ such that
\[
\frac{1}{q_1^*}+\frac{1}{q_1}+\frac{1}{2}=1
\]
and applying H\"older's inequality we therefore get 
\begin{align*}
&\left|\int_{\rd}\left[\co(t-r,x+h-\lambda)-\co(t-r,x-\lambda)\right](\bb(r,\lambda)\cdot\nabla_\lambda)\bmm_{\bw}(r,\lambda;s)d\lambda \right|\\
&\leq \|\co(t-r,\cdot+h)-\co(t-r,\cdot)\|_{L^{q_1^*}}\|\bb(r,\cdot)\|_{L^{q_1}}\|\nabla_\lambda\bmm_{\bw}(r,\cdot;s)\|_{L^2}\\
&\leq C|h|^\beta (\nu(t-r))^{-\frac{d}{2}\left(1-\frac{1}{q_1^*}\right)-\frac{\beta}{2}}\|\bb(r,\cdot)\|_{L^{q_1}}\|\nabla_\lambda\bmm_{\bw}(r,\cdot;s)\|_{L^2}=C|h|^\beta\|\bb(r,\cdot)\|_{L^{q_1}} (\nu(t-r))^{-\alpha_1}\|\nabla_\lambda\bmm_{\bw}(r,\cdot;s)\|_{L^2},
\end{align*}
and as the right-hand side is independent of $x$, we see that if we set $\Gamma_\bw(r,s):=\|\nabla_\lambda\bmm_{\bw}(r,\cdot;s)\|_{L^2}$,
\[
\|I_2(t,\cdot;s)\|_{L^{\infty}_x}\leq C|h|^\beta \int_s^t(\nu(t-r))^{-\alpha_1}\|\bb(r,\cdot)\|_{L^{q_1}} \|\nabla_\lambda\bmm_{\bw}(r,\cdot;s)\|_{L^2}dr.
\]
The claimed bounds then follow immediately from this, provided $p$ is chosen small enough.
\end{proof}

\titleformat{\section}{\normalfont\Large\bfseries}{\appendixname~\thesection:}{1em}{}

\bibliographystyle{abbrv}
\bibliography{mybib.bib}

@article {ABC2022,
    AUTHOR = {Albritton, Dallas and Bru\'e, Elia and Colombo, Maria},
     TITLE = {Non-uniqueness of {L}eray solutions of the forced
              {N}avier-{S}tokes equations},
   JOURNAL = {Ann. of Math. (2)},
  FJOURNAL = {Annals of Mathematics. Second Series},
    VOLUME = {196},
      YEAR = {2022},
    NUMBER = {1},
     PAGES = {415--455},
      ISSN = {0003-486X,1939-8980},
   MRCLASS = {35Q30 (35B30 35Q35 76D03)},
  MRNUMBER = {4429263},
MRREVIEWER = {Zhaoyang\ Shang},
       DOI = {10.4007/annals.2022.196.1.3},
       URL = {https://doi.org/10.4007/annals.2022.196.1.3},
}

@article {AH2025,
    AUTHOR = {Asami, Yosuke and Hishida, Toshiaki},
     TITLE = {Regularity properties of a generalized {O}seen evolution
              operator in exterior domains, with applications to the
              {N}avier-{S}tokes initial value problem},
   JOURNAL = {J. Math. Fluid Mech.},
  FJOURNAL = {Journal of Mathematical Fluid Mechanics},
    VOLUME = {27},
      YEAR = {2025},
    NUMBER = {2},
     PAGES = {Paper No. 21, 42},
      ISSN = {1422-6928,1422-6952},
   MRCLASS = {76D05 (35Q30)},
  MRNUMBER = {4865976},
MRREVIEWER = {Benedetta\ Ferrario},
       DOI = {10.1007/s00021-025-00926-2},
       URL = {https://doi.org/10.1007/s00021-025-00926-2},
}

@article {Aronson1967,
    AUTHOR = {Aronson, D. G.},
     TITLE = {Bounds for the fundamental solution of a parabolic equation},
   JOURNAL = {Bull. Amer. Math. Soc.},
  FJOURNAL = {Bulletin of the American Mathematical Society},
    VOLUME = {73},
      YEAR = {1967},
     PAGES = {890--896},
      ISSN = {0002-9904},
   MRCLASS = {35.63},
  MRNUMBER = {217444},
MRREVIEWER = {T.\ St\'{y}s},
       DOI = {10.1090/S0002-9904-1967-11830-5},
       URL = {https://doi.org/10.1090/S0002-9904-1967-11830-5},
}

@article {Aronson1968,
    AUTHOR = {Aronson, D. G.},
     TITLE = {Non-negative solutions of linear parabolic equations},
   JOURNAL = {Ann. Scuola Norm. Sup. Pisa Cl. Sci. (3)},
  FJOURNAL = {Annali della Scuola Normale Superiore di Pisa. Classe di
              Scienze. Serie III},
    VOLUME = {22},
      YEAR = {1968},
     PAGES = {607--694},
      ISSN = {0391-173X},
   MRCLASS = {35K20},
  MRNUMBER = {435594},
MRREVIEWER = {J.\ Chabrowski},
}

@article {BP2008,
    AUTHOR = {Bourgain, Jean and Pavlovi\'c, Nata\vsa},
     TITLE = {Ill-posedness of the {N}avier-{S}tokes equations in a critical
              space in 3{D}},
   JOURNAL = {J. Funct. Anal.},
  FJOURNAL = {Journal of Functional Analysis},
    VOLUME = {255},
      YEAR = {2008},
    NUMBER = {9},
     PAGES = {2233--2247},
      ISSN = {0022-1236,1096-0783},
   MRCLASS = {35Q30 (35B35 76D05)},
  MRNUMBER = {2473255},
MRREVIEWER = {Christopher\ C.\ Hallstrom},
       DOI = {10.1016/j.jfa.2008.07.008},
       URL = {https://doi.org/10.1016/j.jfa.2008.07.008},
}

@article{BV2019,
 AUTHOR = {Buckmaster, Tristan and Vicol, Vlad},
     TITLE = {Nonuniqueness of weak solutions to the {N}avier-{S}tokes
              equation},
   JOURNAL = {Ann. of Math. (2)},
  FJOURNAL = {Annals of Mathematics. Second Series},
    VOLUME = {189},
      YEAR = {2019},
    NUMBER = {1},
     PAGES = {101--144},
      ISSN = {0003-486X},
   MRCLASS = {35Q30 (35Q31 35Q35 76D05 76F02)},
  MRNUMBER = {3898708},
MRREVIEWER = {Isabelle Gruais},
       DOI = {10.4007/annals.2019.189.1.3},
       URL = {https://doi.org/10.4007/annals.2019.189.1.3},
}

@article {Cannone1997,
    AUTHOR = {Cannone, Marco},
     TITLE = {A generalization of a theorem by {K}ato on {N}avier-{S}tokes
              equations},
   JOURNAL = {Rev. Mat. Iberoamericana},
  FJOURNAL = {Revista Matem\'atica Iberoamericana},
    VOLUME = {13},
      YEAR = {1997},
    NUMBER = {3},
     PAGES = {515--541},
      ISSN = {0213-2230},
   MRCLASS = {35Q30 (76D05)},
  MRNUMBER = {1617394},
MRREVIEWER = {Alexander\ Yurjevich\ Chebotarev},
       DOI = {10.4171/RMI/229},
       URL = {https://doi.org/10.4171/RMI/229},
}

@article {CI2008,
    AUTHOR = {Constantin, Peter and Iyer, Gautam},
     TITLE = {A stochastic {L}agrangian representation of the
              three-dimensional incompressible {N}avier-{S}tokes equations},
   JOURNAL = {Comm. Pure Appl. Math.},
  FJOURNAL = {Communications on Pure and Applied Mathematics},
    VOLUME = {61},
      YEAR = {2008},
    NUMBER = {3},
     PAGES = {330--345},
      ISSN = {0010-3640},
   MRCLASS = {35Q30 (60H30 76D05 76M35)},
  MRNUMBER = {2376844},
MRREVIEWER = {Marek Capi\'{n}ski},
       DOI = {10.1002/cpa.20192},
       URL = {https://doi.org/10.1002/cpa.20192},
}

@article {CP2026,
    AUTHOR = {Coiculescu, Matei P. and Palasek, Stan},
     TITLE = {Non-uniqueness of smooth solutions of the {N}avier-{S}tokes
              equations from critical data},
   JOURNAL = {Invent. Math.},
  FJOURNAL = {Inventiones Mathematicae},
    VOLUME = {244},
      YEAR = {2026},
    NUMBER = {1},
     PAGES = {165--219},
      ISSN = {0020-9910,1432-1297},
   MRCLASS = {35Q30 (35A01)},
  MRNUMBER = {5008166},
       DOI = {10.1007/s00222-025-01396-z},
       URL = {https://doi.org/10.1007/s00222-025-01396-z},
}

@incollection{Deuring2010,
    AUTHOR = {Deuring, Paul},
     TITLE = {A potential-theoretic approach to the time-dependent {O}seen system},
 BOOKTITLE = {Advances in mathematical fluid mechanics},
     PAGES = {191--214},
 PUBLISHER = {Springer},
   ADDRESS = {Berlin},
      YEAR = {2010},
       DOI = {10.1007/978-3-642-04068-9_12},
       URL = {https://doi.org/10.1007/978-3-642-04068-9_12},
}

@article {Deuring2009,
    AUTHOR = {Deuring, Paul},
     TITLE = {Spatial decay of time-dependent {O}seen flows},
   JOURNAL = {SIAM J. Math. Anal.},
  FJOURNAL = {SIAM Journal on Mathematical Analysis},
    VOLUME = {41},
      YEAR = {2009},
    NUMBER = {3},
     PAGES = {886--922},
      ISSN = {0036-1410,1095-7154},
   MRCLASS = {35Q35 (35B45 76D05)},
  MRNUMBER = {2529951},
MRREVIEWER = {Paolo\ Maremonti},
       DOI = {10.1137/080723831},
       URL = {https://doi.org/10.1137/080723831},
}

@article {Deuring2013,
    AUTHOR = {Deuring, Paul},
     TITLE = {Pointwise spatial decay of time-dependent {O}seen flows: the
              case of data with noncompact support},
   JOURNAL = {Discrete Contin. Dyn. Syst.},
  FJOURNAL = {Discrete and Continuous Dynamical Systems},
    VOLUME = {33},
      YEAR = {2013},
    NUMBER = {7},
     PAGES = {2757--2776},
      ISSN = {1078-0947,1553-5231},
   MRCLASS = {35Q35 (35B40 65N30 76D07)},
  MRNUMBER = {3007725},
MRREVIEWER = {Lijia\ Han},
       DOI = {10.3934/dcds.2013.33.2757},
       URL = {https://doi.org/10.3934/dcds.2013.33.2757},
}

@article {DeGiorgi1957,
    AUTHOR = {De Giorgi, Ennio},
     TITLE = {Sulla differenziabilit\`a e l'analiticit\`a delle estremali degli
              integrali multipli regolari},
   JOURNAL = {Mem. Accad. Sci. Torino. Cl. Sci. Fis. Mat. Nat. (3)},
    VOLUME = {3},
      YEAR = {1957},
     PAGES = {25--43},
   MRCLASS = {35.00 (49.00)},
  MRNUMBER = {0093649},
MRREVIEWER = {C. B. Morrey, Jr.},
}

@article {ESS2003,
    AUTHOR = {Escauriaza, L. and Seregin, G. A. and \v{S}ver\'ak, V.},
     TITLE = {{$L_{3,\infty}$}-solutions of {N}avier-{S}tokes equations and
              backward uniqueness},
   JOURNAL = {Uspekhi Mat. Nauk},
  FJOURNAL = {Uspekhi Matematicheskikh Nauk},
    VOLUME = {58},
      YEAR = {2003},
    NUMBER = {2(350)},
     PAGES = {3--44},
      ISSN = {0042-1316},
   MRCLASS = {35Q30 (76D03 76D05)},
  MRNUMBER = {1992563},
MRREVIEWER = {Grzegorz Karch},
       DOI = {10.1070/RM2003v058n02ABEH000609},
       URL = {https://doi.org/10.1070/RM2003v058n02ABEH000609},
}

@article{FJR1972,
    AUTHOR = {Fabes, E. B. and Jones, B. F. and Rivi{\`e}re, N. M.},
     TITLE = {The initial value problem for the {N}avier--{S}tokes equations
              with data in {$L^p$}},
   JOURNAL = {Arch. Rational Mech. Anal.},
  FJOURNAL = {Archive for Rational Mechanics and Analysis},
    VOLUME = {45},
      YEAR = {1972},
     PAGES = {222--240},
       DOI = {10.1007/BF00281533},
       URL = {https://doi.org/10.1007/BF00281533},
}

@article {FR1966,
    AUTHOR = {Fabes, E. B. and Rivi\`ere, N. M.},
     TITLE = {Singular integrals with mixed homogeneity},
   JOURNAL = {Studia Math.},
  FJOURNAL = {Polska Akademia Nauk. Instytut Matematyczny. Studia
              Mathematica},
    VOLUME = {27},
      YEAR = {1966},
     PAGES = {19--38},
      ISSN = {0039-3223,1730-6337},
   MRCLASS = {45.15},
  MRNUMBER = {209787},
MRREVIEWER = {B.\ Frank\ Jones, Jr.},
       DOI = {10.4064/sm-27-1-19-38},
       URL = {https://doi.org/10.4064/sm-27-1-19-38},
}

@article{FK1964,
 AUTHOR = {Fujita, Hiroshi and Kato, Tosio},
     TITLE = {On the {N}avier-{S}tokes initial value problem. {I}},
   JOURNAL = {Arch. Rational Mech. Anal.},
  FJOURNAL = {Archive for Rational Mechanics and Analysis},
    VOLUME = {16},
      YEAR = {1964},
     PAGES = {269--315},
      ISSN = {0003-9527},
   MRCLASS = {35.79},
  MRNUMBER = {166499},
MRREVIEWER = {P. C. Fife},
       DOI = {10.1007/BF00276188},
       URL = {https://doi.org/10.1007/BF00276188},
}

@book {Friedmanbook1964,
    AUTHOR = {Friedman, Avner},
     TITLE = {Partial differential equations of parabolic type},
 PUBLISHER = {Prentice-Hall, Inc., Englewood Cliffs, N.J.},
      YEAR = {1964},
     PAGES = {xiv+347},
   MRCLASS = {35.00 (35.62)},
  MRNUMBER = {0181836},
MRREVIEWER = {B. Frank Jones, Jr.},
}

@article {Giga1986,
    AUTHOR = {Giga, Yoshikazu},
     TITLE = {Solutions for semilinear parabolic equations in {$L^p$} and
              regularity of weak solutions of the {N}avier-{S}tokes system},
   JOURNAL = {J. Differential Equations},
  FJOURNAL = {Journal of Differential Equations},
    VOLUME = {62},
      YEAR = {1986},
    NUMBER = {2},
     PAGES = {186--212},
      ISSN = {0022-0396,1090-2732},
   MRCLASS = {35K55 (35Q10 76D05)},
  MRNUMBER = {833416},
MRREVIEWER = {Ky\^uya\ Masuda},
       DOI = {10.1016/0022-0396(86)90096-3},
       URL = {https://doi.org/10.1016/0022-0396(86)90096-3},
}

@book {Grafakos2008,
    AUTHOR = {Grafakos, Loukas},
     TITLE = {Classical {F}ourier analysis},
    SERIES = {Graduate Texts in Mathematics},
    VOLUME = {249},
   EDITION = {Second},
 PUBLISHER = {Springer, New York},
      YEAR = {2008},
     PAGES = {xvi+489},
      ISBN = {978-0-387-09431-1},
   MRCLASS = {42-01 (42Bxx)},
  MRNUMBER = {2445437},
MRREVIEWER = {Andreas\ Seeger},
}

@article{GT2007,
    AUTHOR = {Guenther, Ronald B. and Thomann, Enrique A.},
     TITLE = {Fundamental solutions of {S}tokes and {O}seen problem in
              two spatial dimensions},
   JOURNAL = {J. Math. Fluid Mech.},
  FJOURNAL = {Journal of Mathematical Fluid Mechanics},
    VOLUME = {9},
      YEAR = {2007},
    NUMBER = {4},
     PAGES = {489--505},
       DOI = {10.1007/s00021-005-0209-z},
       URL = {https://doi.org/10.1007/s00021-005-0209-z},
}

@article {Hishida2018,
    AUTHOR = {Hishida, Toshiaki},
     TITLE = {Large time behavior of a generalized {O}seen evolution
              operator, with applications to the {N}avier-{S}tokes flow past
              a rotating obstacle},
   JOURNAL = {Math. Ann.},
  FJOURNAL = {Mathematische Annalen},
    VOLUME = {372},
      YEAR = {2018},
    NUMBER = {3-4},
     PAGES = {915--949},
      ISSN = {0025-5831,1432-1807},
   MRCLASS = {35Q30 (35B40 76D07)},
  MRNUMBER = {3880287},
MRREVIEWER = {Michael\ J.\ Carley},
       DOI = {10.1007/s00208-018-1649-0},
       URL = {https://doi.org/10.1007/s00208-018-1649-0},
}

@article {Hishida2020,
    AUTHOR = {Hishida, Toshiaki},
     TITLE = {Decay estimates of gradient of a generalized {O}seen evolution
              operator arising from time-dependent rigid motions in exterior
              domains},
   JOURNAL = {Arch. Ration. Mech. Anal.},
  FJOURNAL = {Archive for Rational Mechanics and Analysis},
    VOLUME = {238},
      YEAR = {2020},
    NUMBER = {1},
     PAGES = {215--254},
      ISSN = {0003-9527,1432-0673},
   MRCLASS = {76D05 (35B45 35B65 35Q35)},
  MRNUMBER = {4121132},
MRREVIEWER = {Koji\ Ohkitani},
       DOI = {10.1007/s00205-020-01541-3},
       URL = {https://doi.org/10.1007/s00205-020-01541-3},
}

@article {HR2014,
    AUTHOR = {Hansel, Tobias and Rhandi, Abdelaziz},
     TITLE = {The {O}seen-{N}avier-{S}tokes flow in the exterior of a
              rotating obstacle: the non-autonomous case},
   JOURNAL = {J. Reine Angew. Math.},
  FJOURNAL = {Journal f\"ur die Reine und Angewandte Mathematik. [Crelle's
              Journal]},
    VOLUME = {694},
      YEAR = {2014},
     PAGES = {1--26},
      ISSN = {0075-4102,1435-5345},
   MRCLASS = {35Q35 (76D05 76U05)},
  MRNUMBER = {3259037},
       DOI = {10.1515/crelle-2012-0113},
       URL = {https://doi.org/10.1515/crelle-2012-0113},
}

@article {Ibdah2022,
    AUTHOR = {Ibdah, Hussain},
     TITLE = {Lipschitz continuity of solutions to drift-diffusion equations
              in the presence of nonlocal terms},
   JOURNAL = {J. Math. Fluid Mech.},
  FJOURNAL = {Journal of Mathematical Fluid Mechanics},
    VOLUME = {24},
      YEAR = {2022},
    NUMBER = {1},
     PAGES = {Paper No. 19, 35},
      ISSN = {1422-6928},
   MRCLASS = {35Q30 (35B50 35B65 76D05 76Rxx)},
  MRNUMBER = {4373453},
       DOI = {10.1007/s00021-022-00658-7},
       URL = {https://doi.org/10.1007/s00021-022-00658-7},
}

@article {IKO1962,
    AUTHOR = {Il'in, A. M. and Kala\v{s}nikov, A. S. and Ole\u{\i}nik, O. A.},
     TITLE = {Second-order linear equations of parabolic type},
   JOURNAL = {Uspehi Mat. Nauk},
  FJOURNAL = {Akademiya Nauk SSSR i Moskovskoe Matematicheskoe Obshchestvo.
              Uspekhi Matematicheskikh Nauk},
    VOLUME = {17},
      YEAR = {1962},
    NUMBER = {3 (105)},
     PAGES = {3--146},
      ISSN = {0042-1316},
   MRCLASS = {35.62},
  MRNUMBER = {0138888},
MRREVIEWER = {B. Frank Jones, Jr.},
}

@article {JS2015,
    AUTHOR = {Jia, Hao and \v{S}ver\'ak, Vladimir},
     TITLE = {Are the incompressible 3d {N}avier-{S}tokes equations locally
              ill-posed in the natural energy space?},
   JOURNAL = {J. Funct. Anal.},
  FJOURNAL = {Journal of Functional Analysis},
    VOLUME = {268},
      YEAR = {2015},
    NUMBER = {12},
     PAGES = {3734--3766},
      ISSN = {0022-1236,1096-0783},
   MRCLASS = {35Q30 (35B30)},
  MRNUMBER = {3341963},
MRREVIEWER = {Joel\ David\ Avrin},
       DOI = {10.1016/j.jfa.2015.04.006},
       URL = {https://doi.org/10.1016/j.jfa.2015.04.006},
}

@article {Jones1964,
    AUTHOR = {Jones, Jr., B. Frank},
     TITLE = {A class of singular integrals},
   JOURNAL = {Amer. J. Math.},
  FJOURNAL = {American Journal of Mathematics},
    VOLUME = {86},
      YEAR = {1964},
     PAGES = {441--462},
      ISSN = {0002-9327,1080-6377},
   MRCLASS = {42.40 (44.00)},
  MRNUMBER = {161099},
MRREVIEWER = {A.\ C.\ Zaanen},
       DOI = {10.2307/2373175},
       URL = {https://doi.org/10.2307/2373175},
}

@article{KLLT2023,
    AUTHOR = {Kang, Kyungkeun and Lai, Baishun and Lai, Chen-Chih and
              Tsai, Tai-Peng},
     TITLE = {The {G}reen tensor of the nonstationary {S}tokes system in
              the half space},
   JOURNAL = {Comm. Math. Phys.},
  FJOURNAL = {Communications in Mathematical Physics},
    VOLUME = {399},
      YEAR = {2023},
    NUMBER = {2},
     PAGES = {1291--1372},
       DOI = {10.1007/s00220-022-04623-3},
       URL = {https://doi.org/10.1007/s00220-022-04623-3},
}

@article {Kato1984,
    AUTHOR = {Kato, Tosio},
     TITLE = {Strong {$L\sp{p}$}-solutions of the {N}avier-{S}tokes equation
              in {${\bf R}\sp{m}$}, with applications to weak solutions},
   JOURNAL = {Math. Z.},
  FJOURNAL = {Mathematische Zeitschrift},
    VOLUME = {187},
      YEAR = {1984},
    NUMBER = {4},
     PAGES = {471--480},
      ISSN = {0025-5874,1432-1823},
   MRCLASS = {35Q10 (76D05)},
  MRNUMBER = {760047},
MRREVIEWER = {Yoshikazu\ Giga},
       DOI = {10.1007/BF01174182},
       URL = {https://doi.org/10.1007/BF01174182},
}

@article {KT2001,
    AUTHOR = {Koch, Herbert and Tataru, Daniel},
     TITLE = {Well-posedness for the {N}avier-{S}tokes equations},
   JOURNAL = {Adv. Math.},
  FJOURNAL = {Advances in Mathematics},
    VOLUME = {157},
      YEAR = {2001},
    NUMBER = {1},
     PAGES = {22--35},
      ISSN = {0001-8708,1090-2082},
   MRCLASS = {35Q30},
  MRNUMBER = {1808843},
MRREVIEWER = {Radjesvarane\ Alexandre},
       DOI = {10.1006/aima.2000.1937},
       URL = {https://doi.org/10.1006/aima.2000.1937},
}

@article {Krylov2001,
    AUTHOR = {Krylov, N. V.},
     TITLE = {The heat equation in {$L_q((0,T),L_p)$}-spaces with weights},
   JOURNAL = {SIAM J. Math. Anal.},
  FJOURNAL = {SIAM Journal on Mathematical Analysis},
    VOLUME = {32},
      YEAR = {2001},
    NUMBER = {5},
     PAGES = {1117--1141},
      ISSN = {0036-1410,1095-7154},
   MRCLASS = {35K20},
  MRNUMBER = {1828321},
MRREVIEWER = {Vitaly\ A.\ Volpert},
       DOI = {10.1137/S0036141000372039},
       URL = {https://doi.org/10.1137/S0036141000372039},
}

@article{Ladyzhenskaya1967,
author={Lady\v{z}\'enskaja, O. A.},
title={On the uniqueness and on the smoothness of weak solutions of the {N}avier–{S}tokes equations},
journal={Zap. Nauchn. Sem. LOMI.},
year={1967},
volume={5},
pages={169--185},
}

@incollection {Lerner2009,
    AUTHOR = {Lerner, Nicolas},
     TITLE = {A note on the {O}seen kernels},
 BOOKTITLE = {Advances in phase space analysis of partial differential
              equations},
    SERIES = {Progr. Nonlinear Differential Equations Appl.},
    VOLUME = {78},
     PAGES = {161--170},
 PUBLISHER = {Birkh\"auser Boston, Boston, MA},
      YEAR = {2009},
      ISBN = {978-0-8176-4860-2},
   MRCLASS = {35Q35 (33C15)},
  MRNUMBER = {2664610},
       DOI = {10.1007/978-0-8176-4861-9\_10},
       URL = {https://doi.org/10.1007/978-0-8176-4861-9_10},
}

@article{Levi1969,
AUTHOR = {Levi, Eugenio Elia},
     TITLE = {Sulle equazioni lineari totalmente ellittiche alle derivate parziali},
   JOURNAL = {Rend. Circ. Matem. Palermo},
  FJOURNAL = {Rendiconti del Circolo Matematico di Palermo Series },
    VOLUME = {24},
      YEAR = {1907},
     PAGES = {275--317},
       DOI = {10.1007/BF03015067},
       URL = {https://doi.org/10.1007/BF03015067},
}

@article{Lorentz1896,
    AUTHOR = {Lorentz, H. A.},
     TITLE = {Eene algemeene stelling omtrent de beweging eener vloeistof met
              wrijving en eenige daaruit afgeleide gevolgen},
   JOURNAL = {Versl. Kon. Akad. Wetensch. Amsterdam},
    VOLUME = {5},
      YEAR = {1896},
     PAGES = {168--175},
}

@book {LSUbook1968,
    AUTHOR = {Lady\v{z}\'enskaja, O. A. and Solonnikov, V. A. and Ural{$'$}ceva, N.
              N.},
     TITLE = {Linear and quasilinear equations of parabolic type},
    SERIES = {Translated from the Russian by S. Smith. Translations of
              Mathematical Monographs, Vol. 23},
 PUBLISHER = {American Mathematical Society, Providence, R.I.},
      YEAR = {1968},
     PAGES = {xi+648},
   MRCLASS = {35.62},
  MRNUMBER = {0241822},
MRREVIEWER = {B. Frank Jones, Jr.},
}

@article {Moser1960,
    AUTHOR = {Moser, J\"{u}rgen},
     TITLE = {A new proof of {D}e {G}iorgi's theorem concerning the
              regularity problem for elliptic differential equations},
   JOURNAL = {Comm. Pure Appl. Math.},
  FJOURNAL = {Communications on Pure and Applied Mathematics},
    VOLUME = {13},
      YEAR = {1960},
     PAGES = {457--468},
      ISSN = {0010-3640},
   MRCLASS = {35.42},
  MRNUMBER = {170091},
MRREVIEWER = {G. L. Tautz},
       DOI = {10.1002/cpa.3160130308},
       URL = {https://doi.org/10.1002/cpa.3160130308},
}

@article {Nash1958,
    AUTHOR = {Nash, J.},
     TITLE = {Continuity of solutions of parabolic and elliptic equations},
   JOURNAL = {Amer. J. Math.},
  FJOURNAL = {American Journal of Mathematics},
    VOLUME = {80},
      YEAR = {1958},
     PAGES = {931--954},
      ISSN = {0002-9327},
   MRCLASS = {35.00},
  MRNUMBER = {100158},
MRREVIEWER = {C. B. Morrey, Jr.},
       DOI = {10.2307/2372841},
       URL = {https://doi.org/10.2307/2372841},
}

@article{Oseen1911,
    AUTHOR = {Oseen, C. W.},
     TITLE = {Sur les formules de {G}reen g{\'e}n{\'e}ralis{\'e}es qui se
              pr{\'e}sentent dans l'hydrodynamique et sur quelques-unes de
              leurs applications},
   JOURNAL = {Acta Math.},
  FJOURNAL = {Acta Mathematica},
    VOLUME = {34},
      YEAR = {1911},
     PAGES = {205--284},
       DOI = {10.1007/BF02393128},
       URL = {https://doi.org/10.1007/BF02393128},
}

@book{Oseen1927c,
    AUTHOR = {Oseen, C. W.},
     TITLE = {Neuere {M}ethoden und {E}rgebnisse in der {H}ydrodynamik},
    SERIES = {Mathematik und ihre Anwendungen in Monographien und Lehrb{\"u}chern},
    VOLUME = {1},
 PUBLISHER = {Akademische Verlagsgesellschaft},
   ADDRESS = {Leipzig},
      YEAR = {1927},
     PAGES = {xxiv+337},
}

@article {Planchon1998,
    AUTHOR = {Planchon, Fabrice},
     TITLE = {Asymptotic behavior of global solutions to the
              {N}avier-{S}tokes equations in {${\bf R}^3$}},
   JOURNAL = {Rev. Mat. Iberoamericana},
  FJOURNAL = {Revista Matem\'atica Iberoamericana},
    VOLUME = {14},
      YEAR = {1998},
    NUMBER = {1},
     PAGES = {71--93},
      ISSN = {0213-2230},
   MRCLASS = {35Q30 (35B40 76D05)},
  MRNUMBER = {1639283},
MRREVIEWER = {Zhi\ Min\ Chen},
       DOI = {10.4171/RMI/235},
       URL = {https://doi.org/10.4171/RMI/235},
}

@article{Prodi1959,
AUTHOR = {Prodi, Giovanni},
     TITLE = {Un teorema di unicit\`a per le equazioni di {N}avier-{S}tokes},
   JOURNAL = {Ann. Mat. Pura Appl. (4)},
  FJOURNAL = {Annali di Matematica Pura ed Applicata. Serie Quarta},
    VOLUME = {48},
      YEAR = {1959},
     PAGES = {173--182},
      ISSN = {0003-4622},
   MRCLASS = {35.79},
  MRNUMBER = {126088},
MRREVIEWER = {J. L. Lions},
       DOI = {10.1007/BF02410664},
       URL = {https://doi.org/10.1007/BF02410664},
}

@article {SS2009,
    AUTHOR = {Seregin, G. and \v{S}ver\'ak, V.},
     TITLE = {On type {I} singularities of the local axi-symmetric solutions
              of the {N}avier-{S}tokes equations},
   JOURNAL = {Comm. Partial Differential Equations},
  FJOURNAL = {Communications in Partial Differential Equations},
    VOLUME = {34},
      YEAR = {2009},
    NUMBER = {1-3},
     PAGES = {171--201},
      ISSN = {0360-5302,1532-4133},
   MRCLASS = {35Q30 (35B45 35B65 76D03 76D05)},
  MRNUMBER = {2512858},
MRREVIEWER = {Xinyu\ He},
       DOI = {10.1080/03605300802683687},
       URL = {https://doi.org/10.1080/03605300802683687},
}

@article {KNSS2009,
    AUTHOR = {Koch, Gabriel and Nadirashvili, Nikolai and Seregin, Gregory
              A. and \v Sver\'ak, Vladimir},
     TITLE = {Liouville theorems for the {N}avier-{S}tokes equations and
              applications},
   JOURNAL = {Acta Math.},
  FJOURNAL = {Acta Mathematica},
    VOLUME = {203},
      YEAR = {2009},
    NUMBER = {1},
     PAGES = {83--105},
      ISSN = {0001-5962,1871-2509},
   MRCLASS = {35Q30 (35B53 76D05)},
  MRNUMBER = {2545826},
MRREVIEWER = {Maria\ Specovius-Neugebauer},
       DOI = {10.1007/s11511-009-0039-6},
       URL = {https://doi.org/10.1007/s11511-009-0039-6},
}

@inproceedings{Serrin1963,
    AUTHOR = {Serrin, James},
     TITLE = {The initial value problem for the {N}avier-{S}tokes equations},
 BOOKTITLE = {Nonlinear {P}roblems ({P}roc. {S}ympos., {M}adison, {W}is.,
              1962)},
     PAGES = {69--98},
 PUBLISHER = {Univ. of Wisconsin Press, Madison, Wis.},
      YEAR = {1963},
   MRCLASS = {35.79},
  MRNUMBER = {0150444},
MRREVIEWER = {G. Prodi},
}

@article {Serrin1962,
    AUTHOR = {Serrin, James},
     TITLE = {On the interior regularity of weak solutions of the
              {N}avier-{S}tokes equations},
   JOURNAL = {Arch. Rational Mech. Anal.},
  FJOURNAL = {Archive for Rational Mechanics and Analysis},
    VOLUME = {9},
      YEAR = {1962},
     PAGES = {187--195},
      ISSN = {0003-9527},
   MRCLASS = {35.24 (35.79)},
  MRNUMBER = {136885},
MRREVIEWER = {G.\ Prodi},
       DOI = {10.1007/BF00253344},
       URL = {https://doi.org/10.1007/BF00253344},
}

@article{Solonnikov1964,
    AUTHOR = {Solonnikov, V. A.},
     TITLE = {Estimates for solutions of a non-stationary linearized system
              of {N}avier--{S}tokes equations},
   JOURNAL = {Trudy Mat. Inst. Steklov.},
    VOLUME = {70},
      YEAR = {1964},
     PAGES = {213--317},
      NOTE = {Russian; English translation in Amer. Math. Soc. Transl. (2)
              75 (1968), 1--116},
       URL = {https://www.mathnet.ru/eng/tm/v70/p213},
}

@article {Solonnikov1973,
    AUTHOR = {Solonnikov, V. A.},
     TITLE = {Estimates of the solutions of the nonstationary
              {N}avier-{S}tokes system},
   JOURNAL = {Zap. Nau\v{c}n. Sem. Leningrad. Otdel. Mat. Inst. Steklov.
              (LOMI)},
  FJOURNAL = {Zapiski Nau\v{c}nyh Seminarov Leningradskogo Otdelenija
              Matemati\v{c}eskogo Instituta im. V. A. Steklova Akademii Nauk
              SSSR (LOMI)},
    VOLUME = {38},
      YEAR = {1973},
     PAGES = {153--231},
   MRCLASS = {35Q10},
  MRNUMBER = {415097},
MRREVIEWER = {P.\ C.\ Fife},
}

@article {Solonnikov1976,
    AUTHOR = {Solonnikov, V. A.},
     TITLE = {Estimates of the solution of a certain initial-boundary value
              problem for a linear nonstationary system of {N}avier-{S}tokes
              equations},
   JOURNAL = {Zap. Nau\v{c}n. Sem. Leningrad. Otdel. Mat. Inst. Steklov.
              (LOMI)},
  FJOURNAL = {Zapiski Nau\v{c}nyh Seminarov Leningradskogo Otdelenija
              Matemati\v{c}eskogo Instituta im. V. A. Steklova Akademii Nauk
              SSSR (LOMI)},
    VOLUME = {59},
      YEAR = {1976},
     PAGES = {178--254, 257},
   MRCLASS = {35Q10 (76.35)},
  MRNUMBER = {460931},
MRREVIEWER = {V.\ Ju.\ Ljapidevski\u{\i}},
}

@article{Solonnikov2003a,
    AUTHOR = {Solonnikov, V. A.},
     TITLE = {On estimates of solutions of the non-stationary
              {S}tokes problem in anisotropic {S}obolev spaces
              and on estimates for the resolvent of the
              {S}tokes operator},
   JOURNAL = {Russian Math. Surveys},
  FJOURNAL = {Russian Mathematical Surveys},
    VOLUME = {58},
      YEAR = {2003},
    NUMBER = {2},
     PAGES = {331--365},
  MRNUMBER = {1992567},
       DOI = {10.1070/RM2003v058n02ABEH000613},
       URL = {https://doi.org/10.1070/RM2003v058n02ABEH000613},
}

@article {Solonnikov2003b,
    AUTHOR = {Solonnikov, V. A.},
     TITLE = {On nonstationary {S}tokes problem and {N}avier-{S}tokes
              problem in a half-space with initial data nondecreasing at
              infinity},
      NOTE = {Function theory and applications},
   JOURNAL = {J. Math. Sci. (N.Y.)},
  FJOURNAL = {Journal of Mathematical Sciences (New York)},
    VOLUME = {114},
      YEAR = {2003},
    NUMBER = {5},
     PAGES = {1726--1740},
      ISSN = {1072-3374},
   MRCLASS = {35Q30 (76D03 76D05)},
  MRNUMBER = {1981302},
MRREVIEWER = {Toshiaki\ Hishida},
       DOI = {10.1023/A:1022317029111},
       URL = {https://doi.org/10.1023/A:1022317029111},
}

@article {SS2017,
    AUTHOR = {Seregin, G. and \v{S}ver\'{a}k, V.},
     TITLE = {On global weak solutions to the {C}auchy problem for the
              {N}avier-{S}tokes equations with large {$L_3$}-initial data},
   JOURNAL = {Nonlinear Anal.},
  FJOURNAL = {Nonlinear Analysis. Theory, Methods \& Applications. An
              International Multidisciplinary Journal},
    VOLUME = {154},
      YEAR = {2017},
     PAGES = {269--296},
      ISSN = {0362-546X,1873-5215},
   MRCLASS = {35Q30 (35A01 35A02 35D30)},
  MRNUMBER = {3614655},
MRREVIEWER = {Boris\ Muha},
       DOI = {10.1016/j.na.2016.01.018},
       URL = {https://doi.org/10.1016/j.na.2016.01.018},
}

@article {SSSZ2012,
    AUTHOR = {Seregin, Gregory and Silvestre, Luis and \v{S}ver\'{a}k, Vladim\'{\i}r and Zlato\v{s}, Andrej},
     TITLE = {On divergence-free drifts},
   JOURNAL = {J. Differential Equations},
  FJOURNAL = {Journal of Differential Equations},
    VOLUME = {252},
      YEAR = {2012},
    NUMBER = {1},
     PAGES = {505--540},
      ISSN = {0022-0396},
   MRCLASS = {35Q35 (35A09 35B45 35B53 35B65 35J15 35K10)},
  MRNUMBER = {2852216},
MRREVIEWER = {Alain Brillard},
       DOI = {10.1016/j.jde.2011.08.039},
       URL = {https://doi.org/10.1016/j.jde.2011.08.039},
}

@article{SV2012,
AUTHOR = {Silvestre, Luis and Vicol, Vlad},
     TITLE = {H\"{o}lder continuity for a drift-diffusion equation with
              pressure},
   JOURNAL = {Ann. Inst. H. Poincar\'{e} Anal. Non Lin\'{e}aire},
  FJOURNAL = {Annales de l'Institut Henri Poincar\'{e}. Analyse Non Lin\'{e}aire},
    VOLUME = {29},
      YEAR = {2012},
    NUMBER = {4},
     PAGES = {637--652},
      ISSN = {0294-1449},
   MRCLASS = {35Q35 (35B65 35D30)},
  MRNUMBER = {2948291},
MRREVIEWER = {Reinhard Farwig},
       DOI = {10.1016/j.anihpc.2012.02.003},
       URL = {https://doi.org/10.1016/j.anihpc.2012.02.003},
}

@article {SVZ2013,
    AUTHOR = {Silvestre, Luis and Vicol, Vlad and Zlato\v{s}, Andrej},
     TITLE = {On the loss of continuity for super-critical drift-diffusion
              equations},
   JOURNAL = {Arch. Ration. Mech. Anal.},
  FJOURNAL = {Archive for Rational Mechanics and Analysis},
    VOLUME = {207},
      YEAR = {2013},
    NUMBER = {3},
     PAGES = {845--877},
      ISSN = {0003-9527},
   MRCLASS = {35R11 (35B65)},
  MRNUMBER = {3017289},
MRREVIEWER = {Nuri \"{O}zalp},
       DOI = {10.1007/s00205-012-0579-3},
       URL = {https://doi.org/10.1007/s00205-012-0579-3},
}

@article {Wu2024,
    AUTHOR = {Wu, Bian},
     TITLE = {On supercritical divergence-free drifts},
   JOURNAL = {J. Differential Equations},
  FJOURNAL = {Journal of Differential Equations},
    VOLUME = {407},
      YEAR = {2024},
     PAGES = {459--482},
      ISSN = {0022-0396,1090-2732},
   MRCLASS = {35B65 (35K55 35Q35 35R60)},
  MRNUMBER = {4778227},
MRREVIEWER = {Lijia\ Han},
       DOI = {10.1016/j.jde.2024.07.027},
       URL = {https://doi.org/10.1016/j.jde.2024.07.027},
}

@article {Zhang2004,
    AUTHOR = {Zhang, Qi S.},
     TITLE = {Global solutions of {N}avier-{S}tokes equations with large
              {$L^2$} norms in a new function space},
   JOURNAL = {Adv. Differential Equations},
  FJOURNAL = {Advances in Differential Equations},
    VOLUME = {9},
      YEAR = {2004},
    NUMBER = {5-6},
     PAGES = {587--624},
      ISSN = {1079-9389},
   MRCLASS = {35Q30 (35A08 76D03 76D05)},
  MRNUMBER = {2099973},
MRREVIEWER = {B.\ Szafirski},
}

@misc {Zhang2026,
     title={On partial type {I} solutions to the Axially symmetric {N}avier-{S}tokes equations}, 
      author={Qi S. Zhang},
      year={2026},
      eprint={2604.07785},
      archivePrefix={arXiv},
      primaryClass={math.AP},
      url={https://arxiv.org/abs/2604.07785},
}

@article {Ukai1987,
    AUTHOR = {Ukai, Seiji},
     TITLE = {A solution formula for the {S}tokes equation in {${\bf
              R}^n_+$}},
   JOURNAL = {Comm. Pure Appl. Math.},
  FJOURNAL = {Communications on Pure and Applied Mathematics},
    VOLUME = {40},
      YEAR = {1987},
    NUMBER = {5},
     PAGES = {611--621},
      ISSN = {0010-3640,1097-0312},
   MRCLASS = {35Q10 (76D07)},
  MRNUMBER = {896770},
MRREVIEWER = {Howard\ Swann},
       DOI = {10.1002/cpa.3160400506},
       URL = {https://doi.org/10.1002/cpa.3160400506},
}
\end{document}